\documentclass[11pt]{amsart}   
\usepackage[english]{babel}
\usepackage{mathtools}
\usepackage{amssymb,amscd, graphics,color,latexsym,cancel}   
\usepackage[linktoc=all, pagebackref, hyperindex]{hyperref}%
\hypersetup{colorlinks,  citecolor=blue,  filecolor=blue,  linkcolor=blue,  urlcolor=black}

\usepackage{tikz-cd} 
\usepackage{extpfeil}

\usepackage{tikz}
\usetikzlibrary{matrix,calc}
\usepackage{mathrsfs}
\usepackage[all]{xy}
\usepackage{comment}
\usepackage{amsfonts}
\usepackage[normalem]{ulem}

\usepackage{euscript}
\usepackage{amsmath}
\usepackage{ifpdf}
\usepackage{cleveref}
\let\ConeNativeNe\ne
\let\ConeNativeLog\log
\let\ConeNativePhi\phi
\let\ConeNativeKer\ker
\let\ConeNativeQed\qed
\let\ConeNativeSquare\square

\LARGE\textwidth=6in
\newtheorem{Theorem}{Theorem}[section]
\newtheorem{Lemma}[Theorem]{Lemma}
\newtheorem{Corollary}[Theorem]{Corollary}
\newtheorem{Proposition}[Theorem]{Proposition}

\theoremstyle{definition}
\newtheorem{Remark}[Theorem]{Remark}
\newtheorem{Example}[Theorem]{Example}

\def\sqr#1#2{{\vcenter{\hrule height.#2pt
			\hbox{\vrule width.#2pt height#1pt \kern#1pt
				\vrule width.#2pt}
			\hrule height.#2pt}}}
\def\phi{\varphi}

\def\square{\mathchoice\sqr64\sqr64\sqr{4}3\sqr{3}3}
\def\qed{\hspace*{\fill} $\square$}

\def\VaVa{{\mathcal V}\kern-5pt {\mathcal V}}
\def\gr#1#2{{\rm gr}\, _{#1}(#2)}
\def\gr{{\rm gr}\,}
\def\hht{{\rm ht}\,}
\def\depth{{\rm depth}\,}

\def\Min{{\rm Min}\,}
\def\codim{{\rm codim}\,}

\def\ker{{\rm ker}\,}
\def\grade{{\rm grade}\,}
\def\rk{\rm rank}

\def\syz{\mbox{\rm Syz}}

\def\T#1#2#3{{\rm Tor}\,^{#1}_{\bullet}({#2},{#3})}

\def\Ext#1#2#3#4{{\rm Ext}\,^{#1}_{#2}({#3},{#4})}

\def\supp#1{{\rm Supp}\, (#1)}

\def\ne{{\mathbb E}}

\def\ini{\mbox{\rm in}}

\def\Rees{{\mathcal R}}

\def\cl#1{{\mathcal #1}}

\def\Rees{\mathcal{R}}

\def\square{\mathchoice\sqr64\sqr64\sqr{4}3\sqr{3}3}
\def\qed{\hspace*{\fill} $\square$}

\def\phi{\varphi}
\def\Rees{{\cal R}}
\def\hht{{\rm ht}\,}
\def\grade{{\rm grade}\,}

\def\bb{{\bf b}}

\def\uu{{\mathbf{u}}}

\def\fa{{\mathfrak a}}

\def\fm{{\mathfrak m}}

\def\fp{{\mathfrak p}}

\def\fm{{\mathfrak m}}

\def\cl#1{{\cal #1}}
\def\rk{\rm rank}

\newcommand{\excise}[1]{}

\def\NZQ{\mathbb}               

\def\PP{{\NZQ P}}

\def\G{{\mathcal G}}

\def\U{{\mathcal U}}

\def\ab{{\mathbf a}}
\def\bb{{\mathbf b}}

\def\opn#1#2{\def#1{\operatorname{#2}}} 
\opn\chara{char} \opn\length{\ell} \opn\pd{pd} \opn\rk{rk}
\opn\projdim{proj\,dim} \opn\injdim{inj\,dim} \opn\rank{rank}
\opn\depth{depth} \opn\grade{grade} \opn\height{height}
\opn\embdim{emb\,dim} \opn\codim{codim}

\opn\Tr{Tr} \opn\bigrank{big\,rank}
\opn\superheight{superheight}\opn\lcm{lcm}
\opn\trdeg{tr\,deg}
	\opn\reg{reg} \opn\lreg{lreg} \opn\ini{in} \opn\lpd{lpd}
	\opn\size{size} \opn\sdepth{sdepth}
	\opn\link{link}\opn\fdepth{fdepth}\opn\lex{lex}
	\opn\tr{tr}
	\opn\type{type}
	\opn\div{div} \opn\Div{Div} \opn\cl{cl} \opn\Cl{Cl}
	\opn\Spec{Spec} \opn\Supp{Supp} \opn\supp{supp} \opn\Sing{Sing}
	\opn\Ass{Ass} \opn\Min{Min}\opn\Mon{Mon}
	\opn\Ho{H}
	\opn\Ann{Ann} \opn\Rad{Rad} \opn\Soc{Soc}
	\opn\ann{ann}
	\opn\Im{Im} \opn\Ker{Ker} \opn\Coker{Coker} \opn\Am{Am}
	\opn\Hom{Hom} \opn\Tor{Tor} \opn\Ext{Ext} \opn\End{End}
	\opn\Aut{Aut} \opn\id{id}
	
	\opn\nat{nat}
	\opn\pff{pf}
	\opn\Pf{Pf} \opn\GL{GL} \opn\SL{SL} \opn\mod{mod} \opn\ord{ord}
	\opn\Gin{Gin} \opn\Hilb{Hilb}\opn\sort{sort}
	\opn\PF{PF}\opn\Ap{Ap}\opn\HF{HF}\opn\indeg{indeg}
	\opn\aff{aff} \opn
	\con{conv} \opn\relint{relint} \opn\st{st}
	\opn\lk{lk} \opn\cn{cn} \opn\core{core} \opn\vol{vol}  \opn\inp{inp} \opn\nilpot{nilpot}
	\opn\link{link} \opn\star{star}\opn\lex{lex}\opn\set{set}
	\opn\width{wd}
	\opn\Fr{F}
	\opn\QF{QF}
	\opn\G{G}
	\opn\type{type}\opn\res{res}
	\opn\log{Log}   \opn\Der{Der}
	\opn\gr{gr}
	\def\Rees{{\mathcal R}}
	\def\pot#1#2{#1[\kern-0.28ex[#2]\kern-0.28ex]}

	\opn\dirlim{\underrightarrow{\lim}}
	\opn\inivlim{\underleftarrow{\lim}}
\usepackage{needspace}
\allowdisplaybreaks[2]
\let\ne\ConeNativeNe
\let\log\ConeNativeLog
\let\phi\ConeNativePhi
\let\ker\ConeNativeKer
\let\qed\ConeNativeQed
\let\square\ConeNativeSquare
\def\T{\mathcal T}
\def\tr{^{\mathsf T}}
\opn\hht{ht}\opn\syz{Syz}\opn\HS{HS}\opn\im{im}\opn\content{c}

\newcommand{\diag}{\operatorname{diag}}
\newcommand{\sat}{\mathrm{sat}}

\newcommand{\pair}[2]{\langle #1,#2\rangle}
\hypersetup{pdftitle={Cone ideals, the weak Lefschetz property and Bo Ilic's conjecture},
 pdfauthor={Giovanna Ilardi, Abbas Nasrollah Nejad, Saeed Tafazolian}}

\usepackage{microtype}
\usepackage{etoolbox}
\makeatletter
\apptocmd{\@adjustvertspacing}{%
  \abovedisplayskip=3pt plus 1pt minus 1pt\relax
  \belowdisplayskip=\abovedisplayskip
  \abovedisplayshortskip=0pt plus 1pt\relax
  \belowdisplayshortskip=2pt plus 1pt minus 1pt\relax
  \jot=1.5pt\relax
}{}{\PackageError{compact}{Cannot patch display spacing}{}}
\renewcommand{\thm@space@setup}{%
  \thm@preskip=3pt plus 1pt minus 1pt\relax
  \thm@postskip=\thm@preskip
}
\renewenvironment{proof}[1][\proofname]{\par
  \pushQED{\qed}%
  \normalfont \topsep=3pt plus 1pt minus 1pt\relax
  \trivlist
  \item[\hskip\labelsep\itshape #1\@addpunct{.}]\ignorespaces
}{\popQED\endtrivlist\@endpefalse}
\makeatother

\begin{document}
\title[Cone ideals and the weak Lefschetz property]{Cone ideals, the weak Lefschetz property and Bo Ilic's conjecture}
\author{Giovanna Ilardi}
\address{Dipartimento di Matematica e Applicazioni R.~Caccioppoli,
Universit\`a degli Studi di Napoli Federico II,
Complesso Universitario di Monte Sant'Angelo, Via Cintia,
80126 Napoli, Italia}
\email{giovanna.ilardi@unina.it}
\author{Abbas Nasrollah Nejad}
		\address{Department of Mathematics, Institute for Advanced Studies in Basic Sciences (IASBS), Zanjan 45137-66731, Iran \newline \indent
        Instituto de Ciência e Tecnologia, Universidade Federal de S\~ao Paulo (UNIFESP),
        S\~ao Jos\'e dos Campos, SP, Brazil
        }
		\email{annejad@unifesp.br}
\author{Saeed Tafazolian}
\address{Universidade Estadual de Campinas (UNICAMP) \\
Instituto de Matem\'atica, Estat\'{\i}stica e Computa\c{c}\~ao Cient\'{\i}fica (IMECC) \\
Departamento de Matem\'atica \\
Rua S\'ergio Buarque de Holanda, 651\\
13083-970 Campinas-SP, Brazil}
\email{saeed@unicamp.br}




\begin{abstract}
We study the failure of the weak Lefschetz property upon adding
a homogeneous generator to the ideal of powers of the defining
forms of an essential line arrangement in characteristic zero,
all generators having degree equal to the number of lines.
Apolarity reduces the computation of the dimension of the space
of such generators, modulo the original ones, to that of the span
of cone polynomials over the dual points. For general configurations,
this is precisely Bo Ilic's conjecture, which we prove using Dickson
and Jacobi polynomials and a deformation of a cyclic configuration.
We settle the generic case of the conjecture of Di Gennaro, Ilardi
and Vall\`es and construct counterexamples without triple points.
We determine the integral closures of all powers of cone ideals
and give a determinantal description. Studying the difference
between a cone ideal and its integral closure in higher degrees,
we prove Cho's conjecture on saturation degree and determine
generic graded free resolutions. Finally, we characterize the
projective normality of the surface of cones in terms of the weak
Lefschetz property and establish its higher-order self-duality.
\end{abstract}
\maketitle

\section{Introduction}\label{sec:intro}
Let $k$ be a field of characteristic zero. A standard graded Artinian
$k$-algebra $A$ has the weak Lefschetz property (WLP) in degree $j\geq0$
if, for a general linear form $\ell\in A_1$, the multiplication map
$A_j\stackrel{\cdot\ell}{\longrightarrow}A_{j+1}$ has maximal rank.
We say that $A$ has the WLP if it has the WLP in every degree.
The WLP imposes restrictions on the Hilbert function and graded Betti
numbers of $A$ (see \cite{HMNW,MN}) and is closely related to Laplace
equations, osculating spaces and unexpected hypersurfaces
(see \cite{AAG,Hol,MMO}), as well as to non-Lefschetz loci (see \cite{BLN}).
Determining whether an Artinian Gorenstein algebra has the WLP is
still a difficult problem in codimension three (see \cite{MR25}).
Schenck and Seceleanu \cite{SS} proved that if $I$ is an Artinian
ideal of $R=k[x,y,z]$ generated by powers of linear forms, then $R/I$
has the WLP.

Adding a homogeneous generator may destroy the WLP. Brenner and Kaid \cite[Example~3.1]{BK}
studied the WLP of $R/(x^3,y^3,z^3,f)$, where $f\in R_3$.
The case $f=xyz$ corresponds to the classical example of Togliatti.
Its generalization to odd degrees by Vall\`es \cite[Theorem~3.1]{Valles}
was interpreted in terms of the WLP in \cite[Example~3.6]{MMO}.
In this paper, we study the space of additional generators
causing failure of the WLP and relate it to the algebraic
invariants of cone ideals and the geometry of the
corresponding surfaces.

Let $\mathcal A=\{L_1,\ldots,L_d\}$ be an essential arrangement of
$d\geq3$ distinct lines in $\PP_k^2$, where $L_i=V(\ell_i)$ and
$\langle\ell_1,\ldots,\ell_d\rangle_k=R_1$. Let
$I=(\ell_1^d,\ldots,\ell_d^d)$ and $Q=\ell_1\cdots\ell_d$.
For odd $d$, Di Gennaro, Ilardi and Vall\`es
\cite[Proposition~3.2]{DIV} showed over $\mathbb C$ that if
$Q\notin I_d$, then $R/(I,Q)$ fails the WLP in degree $d-1$.
Their conjecture \cite[p.~197]{DIV}, in the case of a nonredundant
additional generator $f\in R_d\setminus I_d$, asserts that
\begin{equation}\label{eq:DIV-intro}
 R/(I,f)\text{ fails the WLP in degree }d-1
 \quad\Longleftrightarrow\quad f\in(I,Q)_d.
\end{equation}
We refer to \eqref{eq:DIV-intro} as the DIV conjecture.

Our approach is based on the family of cones over the dual points
of $\mathcal A$. For the study of cone ideals we allow any arrangement
of $d\geq2$ distinct lines, retaining essentiality for assertions
about the WLP of the Artinian quotients. Write
$\ell_i=b_{i1}x+b_{i2}y+b_{i3}z$, $\bb_i=(b_{i1},b_{i2},b_{i3})$ and
$Z=\{[\bb_1],\ldots,[\bb_d]\}$. Let $S=k[a_1,a_2,a_3]$, with
$\fm=(a_1,a_2,a_3)$, and consider the polynomial
\[
 G_Q(\uu,\ab)=\prod_{i=1}^d\det\begin{pmatrix}\uu\\\bb_i\\\ab\end{pmatrix}
 =\sum_{|\alpha|=d}\uu^\alpha g_\alpha(\ab),
\]
where $\uu=(u_1,u_2,u_3)$ and $\ab=(a_1,a_2,a_3)$.
For $[\uu]\notin Z$, this polynomial defines the cone over $Z$ with
centre $[\uu]$, counting repeated lines with multiplicity. The cone ideal
$\fa_Q=(g_\alpha:|\alpha|=d)\subseteq S$ has degree-$d$ component spanned
by the cone polynomials. This space was studied by Fu and Nie \cite{FN},
and the saturation of $\fa_Q$ by Cho \cite{Cho}.

The connection with the WLP is given by the apolar map
(cf.\ \cite{EI})
\[
 B_Q:R_d\longrightarrow S_d,\qquad
 B_Q(f)=\sum_{|\alpha|=d}\frac{f_\alpha g_\alpha}{\binom d\alpha},
\]
where $f_\alpha$ is the coefficient of $x^{\alpha_1}y^{\alpha_2}z^{\alpha_3}$
in $f$ and $\binom d\alpha$ is the multinomial coefficient.
Set $\T(Q)=\ker B_Q$ and $N=\binom{d+1}{2}$. Independence of the $d$th powers gives
$\dim_k(R/(I,f))_{d-1}=\dim_k(R/(I,f))_d=N$ for $f\in R_d\setminus I_d$. By Proposition~\ref{prop:WLP} and
Lemma~\ref{lem:restriction}, multiplication by a general linear form
between these components is an isomorphism unless $B_Q(f)=0$, in
which case its kernel and cokernel have dimension one. For essential $\mathcal A$, the WLP fails precisely when $f\in\T(Q)$.
We have $I_d\subseteq\T(Q)$ and $Q\in\T(Q)$ for odd $d$.

Let $A_Q$ be the coefficient matrix of $(-1)^dG_Q$ in the degree-$d$
monomial bases in $\uu$ and $\ab$, taken in the same order. Since
$G_Q(\ab,\uu)=(-1)^dG_Q(\uu,\ab)$, the matrix is symmetric for even $d$
and alternating for odd $d$. Let $I_Z$ be the homogeneous ideal of $Z$.
As $B_Q(R_d)=(\fa_Q)_d\subseteq(I_Z)_d$ and $\dim_k(I_Z)_d=N+1$, we define
the defect of $\mathcal A$ by
\[
 D(Q)=\dim_k(\T(Q)/I_d)=N+1-\rk A_Q
 =\dim_k((I_Z)_d/(\fa_Q)_d).
\]
For an essential arrangement, the locus of additional generators
causing failure of the WLP is $\mathcal L_Q=\PP(\T(Q)/I_d)$
(Corollary~\ref{cor:locus}), of dimension $D(Q)-1$ when nonempty.
Unlike the non-Lefschetz locus in \cite{BLN}, this locus parametrizes
additional generators, not multiplication forms of a fixed algebra.
It is also the intersection of the general osculating hyperplanes of
order $d-1$ of the projected Veronese surface associated with $I$
(Proposition~\ref{prop:osculation}).

The formula for $D(Q)$ reduces the problem of computing the
dimension of $\T(Q)/I_d$, the space of additional generators
causing failure of the WLP modulo $I_d$, to that of computing
the dimension of the span of cone polynomials. For general
configurations, the latter is precisely Bo Ilic's conjecture,
based on computations in the mid-1990s and recorded by Fu
and Nie \cite{FN} in 2015; see also \cite[Conjecture~3.2.1]{Cho}.
In their notation, if $V(2,d)$ is the space of cone polynomials of
$d\geq2$ general points, then the conjecture asserts that
\begin{equation}\label{eq:ilic-original}
 \dim_k V(2,d)=N+1-\epsilon_d,\qquad
 \epsilon_d=\begin{cases}
 0,&d\text{ even},\\
 1,&d\equiv3\pmod4,\\
 2,&d\equiv1\pmod4.
 \end{cases}
\end{equation}
Fu and Nie proved the upper bounds in odd degree
(\cite[Theorems~2.3 and~3.1]{FN}). We prove Ilic's conjecture
(Theorem~\ref{thm:ilic}); equivalently, $D(Q)=\epsilon_d$ for general
points. Here general means on a nonempty Zariski open subset of the
space of ordered distinct points, for each fixed $d$.
For general arrangements with $d\geq3$ we consequently have
\[
 \mathcal L_Q=\begin{cases}
 \varnothing,&d\text{ even},\\
 \{[Q]\},&d\equiv3\pmod4,\\
 \text{a projective line containing }[Q],&d\equiv1\pmod4.
 \end{cases}
\]
Thus the DIV conjecture holds generically for odd $d$ precisely when
$d\equiv3\pmod4$. For $d\equiv1\pmod4$, the bound $D(Q)\geq2$
(Proposition~\ref{prop:bound}) and $\dim_k((I,Q)_d/I_d)\leq1$ refute it
for every essential arrangement. For every essential five-line arrangement
we also prove $Q\notin I_5$ (Proposition~\ref{prop:allfive}).

Since $D(Q)\geq\epsilon_d$ for every configuration, lower semicontinuity
of rank reduces the proof to finding one configuration with
$D(Q)=\epsilon_d$ for each $d$. Our strategy is to use cyclic symmetry
and deform the configuration when necessary. We first work over an extension of $k$ containing the $d$th roots of
unity (denoted again by $k$) and consider
$Q_d=\prod_{\zeta^d=1}(x+\zeta y+\zeta^2z)$. Its symmetry gives a decomposition of $A_{Q_d}$
into weight blocks. A Dickson polynomial identity expresses the defining
polynomial as a Dickson term and two pure powers. Jacobi polynomials
diagonalize the weight blocks of the Dickson term; restriction to the
conic containing the dual points then gives the rank of $A_{Q_d}$
(see \cite{LMT,DLMF}). We obtain $D(Q_d)=0$ for even $d$ and $D(Q_d)=m$
for $d=2m+1$, with
\[
 \T(Q_d)=I_d\oplus E,\qquad
 E=\langle x^iy^{d-2i}z^i:1\leq i\leq m\rangle_k
\]
in odd degree (Corollary~\ref{even:cor:cyclic-kernel}), where $I$ denotes
the ideal for this configuration. This settles the even-degree case
and the cases $d=3,5$. The dual points lie on a smooth conic, so the
cyclic arrangements also give counterexamples to the DIV conjecture
without triple points for every odd $d\geq7$.

For $d=2m+1\geq7$, the explicit kernel shows which part of the radical
must be reduced. We consider the deformation
\[
 Q_d(\varepsilon)=\prod_{\zeta^d=1}
 ((1+\varepsilon\zeta^3)x+(\zeta+\varepsilon\zeta^{-2})y+\zeta^2z).
\]
Giving the variables weights $0,1,2$, all monomials spanning $E$ have
weight $d$. The exponents in the deformation ensure that the first-order
terms pair $E$ only with the weight classes $3$ and $-3$ modulo $d$. Interchanging the first and third coordinates in both
triples shows that the block pairing weight $d$ with weight $d$
vanishes in odd degree. Thus the deformed alternating form vanishes
on $E\times E$. Its pairing with a nonsingular complement of the
original radical is of order at least one in $\varepsilon$, so the
first possible increase of rank on $E$ comes from the second-order
term of the Schur complement. Orthogonality and connection formulas for Jacobi polynomials give,
up to scalar, an alternating matrix $(S_{ij})$ of size $m$ for this term, with
\[
 S_{ij}=0\text{ if }|i-j|>2,\qquad S_{i,i+2}\ne0\quad(1\leq i\leq m-2).
\]
Its submatrix on rows $1,\ldots,m-2$ and columns $3,\ldots,m$ is lower
triangular and nonsingular. Hence its rank is at least $m-2$, and at
least $m-1$ when $m$ is odd, by alternation. Over the field of formal
Laurent series in $\varepsilon$ this gives
\[
 \rk A_{Q_d(\varepsilon)}\geq N+1-m+\rk(S_{ij})\geq N+1-\epsilon_d.
\]
The opposite bound and lower semicontinuity prove the conjecture
(Section~\ref{sec:ilic}).
We also study several additional generators and other numbers of powers
of linear forms (Proposition~\ref{prop:multiple}).

To study the defect in higher degrees, let $\fp_i$ be the homogeneous
ideal of $[\bb_i]$ and set $J=\prod_i\fp_i$. We have
$\fa_Q\subseteq J=(I_Z)_{\geq d}=I_Z\cap\fm^d$ and
$\fa_Q^{\sat}=I_Z$ (cf.\ \cite[Propositions~2.1.9 and~3.3.2]{Cho}).
Both ideals are generated in degree $d$. We determine the integral
closure of every power of $\fa_Q$ (Theorem~\ref{thm:ideal}): for every
arrangement of $d\geq2$ distinct lines and every $n\geq1$,
\[
 \overline{\fa_Q^{\,n}}=J^n=I_Z^{(n)}\cap\fm^{nd},\qquad
 I_Z^{(n)}=\bigcap_i\fp_i^n.
\]
In particular, $\fa_Q$ is a reduction of $J$, every $J^n$ has a linear
resolution, and $\overline{\Rees_S(\fa_Q)}=\Rees_S(J)$.
The proof uses the additivity of the minimum valuation of the
coefficients under products of polynomials, and the results of
Conca and Herzog \cite{CH} on products of ideals of linear forms.
The module $C_Q=J/\fa_Q$ has finite length, is generated in degree $d$,
and admits a natural duality (Corollary~\ref{cor:duality})
\begin{equation}\label{eq:intro-duality}
 \T(Q)/I_d\cong ((C_Q)_d)^*.
\end{equation}
Thus $D(Q)=\mu(C_Q)=\mu(J)-\mu(\fa_Q)$, where $\mu$ denotes the minimal
number of homogeneous generators.

The Lefschetz problem also gives a determinantal description of
$\fa_Q$. Multiplication by $L=a_1x+a_2y+a_3z$ induces an injective
map $\Phi_Q:R_{d-1}\otimes_k S(-1)\longrightarrow(R_d/I_d)\otimes_k S$.
For $f\in R_d\setminus I_d$, the relevant multiplication map fails
maximal rank if and only if $\det(\Phi_Q\mid v_f)=0$ in $S$, where
$v_f$ represents $f+I_d$. Let $M_Q=\Coker\Phi_Q$ and $\U_Q$ be its torsion
submodule. We prove (Theorem~\ref{thm:minors} and Proposition~\ref{prop:torsion})
that
\[
 I_N(\Phi_Q)=\Delta_Q\fa_Q,\qquad
 0\longrightarrow\U_Q\longrightarrow M_Q\longrightarrow\fa_Q(d)
 \longrightarrow0,
\]
where $\Delta_Q=\prod_{i<j}\det\begin{pmatrix}\bb_i\\\bb_j\\\ab\end{pmatrix}$.
Up to a nonzero scalar, $\Delta_Q=\prod_p\lambda_p^{\binom{r_p}{2}}$,
where $p$ runs over the intersection points of $\mathcal A$, $r_p$ is the
number of lines through $p$ and $\lambda_p$ defines its dual line.
The determinantal formula follows from the homogeneous Vandermonde
identity on a general line. Thus $\fa_Q$ is recovered by removing the
greatest common divisor of the maximal minors of $\Phi_Q$. The module $\U_Q$ is Cohen--Macaulay of
dimension two and $(\U_Q)_0\cong\T(Q)/I_d$. Its local structure in
codimension one records the multiplicities of the intersection points
of $\mathcal A$; we also compute its annihilator and zeroth Fitting ideal,
and obtain $e(\U_Q)=\binom d2$
(Propositions~\ref{prop:torsion} and~\ref{prop:ann}).
For an essential arrangement, the WLP for all $R/(I,f)$ with
$f\in R_d\setminus I_d$ is equivalent to $D(Q)=0$, to $\fa_Q=J$,
to $\fa_Q$ being integrally closed, and to all its powers being
integrally closed.

The study of $C_Q$ in higher degrees leads to Cho's conjecture. Recall
that $\operatorname{satdeg}(\fa_Q)$ is the least integer $e$ such that
$(\fa_Q)_j=(I_Z)_j$ for every $j\geq e$. Cho
\cite[Conjecture~5.1.4]{Cho} conjectured that for general points this
degree is $d$ for even $d$ and $d+1$ for odd $d$. Together,
Ilic's and Cho's conjectures are equivalent to $C_Q\cong k(-d)^{\epsilon_d}$.
For even $d$ this follows from Ilic's conjecture, whereas for odd $d$
it remains to prove $(C_Q)_{d+1}=0$. Since multiplication in $S$
corresponds to differentiation in $R$, set $T=\T(Q)$ and use the
prolongations (cf.\ \cite{SidSul})
\[
 T^{(h)}=\{F\in R_{d+h}:\partial^\alpha F\in T\text{ for all }|\alpha|=h\},
 \qquad P_e=\langle\ell_1^e,\ldots,\ell_d^e\rangle_k.
\]
For every configuration, $((C_Q)_{d+h})^*\cong
T^{(h)}/P_{d+h}$ for every $h\geq0$, and $\operatorname{satdeg}(\fa_Q)=\reg\fa_Q=\reg\U_Q+d-1$
(Lemma~\ref{lem:prolong} and Proposition~\ref{prop:Jres}). We prove
Cho's conjecture in Theorem~\ref{thm:cho}. For the cyclic configuration
in odd degree, the weight decomposition gives a direct sum of the three
derivative spaces of $E$ modulo $P_{d-1}$, each of dimension $m$.
By upper semicontinuity of the dimension of a suitable solution space,
the map $(T/P_d)^3\to R_{d-1}/P_{d-1}$, given by
$([f],[g],[h])\mapsto[f_x+g_y+h_z]$, is injective for general points.
Equality of mixed partial derivatives then gives
$T^{(1)}=P_{d+1}$, hence $(C_Q)_{d+1}=0$, independently of the generic
rank formula of Ilic's conjecture (Proposition~\ref{prop:genericqe}
and Remark~\ref{rem:genericqe-cho}). When $(C_Q)_{d+1}=0$, we express
the graded Betti numbers of $\fa_Q$ and $\U_Q$ in terms of $D(Q)$ and
two further invariants defined by first derivatives and linear multiples.
For general points we determine their minimal graded free resolutions;
in particular, $\fa_Q$ has a linear resolution in even degree and its
first syzygy module is generated in degree $d+1$ in both parities
(Theorem~\ref{thm:betti} and Corollary~\ref{cor:genericreg}).

For special configurations, the saturation degree can be much larger.
For a pencil of $d-1$ lines and a transversal, we prove $\operatorname{satdeg}(\fa_Q)=\reg\fa_Q=2d-4$ for every $d\geq6$,
answering the question of Cho \cite[Trial~5.1.7 and Remarks~5.1.8, 5.4.2]{Cho}.
For cyclic pencils we also determine the Hilbert function of $C_Q$
(Proposition~\ref{prop:cyclicprolong}). For a pencil of four lines and
a transversal, the answer depends on the cross-ratio $\lambda$ of the
four concurrent lines over an algebraic closure of $k$:
\[
 (\HS_{C_Q}(t),\reg\fa_Q)=\begin{cases}
 (4t^5+t^6,7),&\lambda^2-\lambda+1=0,\\
 (2t^5,6),&\text{otherwise}.
 \end{cases}
\]
Thus the equianharmonic case is an exception to the formula suggested
by Cho (Theorem~\ref{thm:pencil-sat}). Over an algebraically closed field,
these arrangements have the same intersection lattice but different
defects, numbers of minimal generators, Hilbert functions of $C_Q$,
saturation degrees and regularities. Thus these invariants are not
determined by the intersection lattice. For general points
on a fixed smooth conic over an algebraically closed field we obtain
$C_Q\cong k(-d)^{D(Q)}$ and determine the resolutions of $\fa_Q$ and
$\U_Q$ in terms of $D(Q)$ (Proposition~\ref{prop:conic-sat}), without
determining the exact generic value of $D(Q)$ on a conic in odd degree
$d\geq7$.

To interpret the defect geometrically, assume that $Z$ is not
collinear and let
$Y=\operatorname{Bl}_Z\PP_k^2$, with $H$ the pullback of a line,
$E_i$ the exceptional curves and $\mathcal D=dH-\sum_iE_i$.
The special fibers are the standard graded algebras
\[
 A=\mathcal F(\fa_Q)=\bigoplus_{n\geq0}(\fa_Q^n)_{nd},\qquad
 B=\mathcal F(J)=\bigoplus_{n\geq0}(J^n)_{nd}.
\]
The inclusion $A\subseteq B$ corresponds to a subsystem of
$|\mathcal D|$ of codimension $D(Q)$. The rational map $[\uu]\mapsto[G_Q(\uu,\ab)]$ extends to a closed immersion
of $Y$ into $\PP((\fa_Q)_d)$ (Theorem~\ref{thm:cone-fiber}): its linear
factors determine the centre, and over $Z$ the varying factor determines
the point on the exceptional curve. First-order variations give
injectivity of the differential. The image, called the surface of cones, is a smooth
rational surface of degree $d(d-1)$ and sectional genus $(d-1)(d-2)/2$.
Its homogeneous coordinate ring is $A$, and $B$ is the integral closure
of $A$ in its field of fractions and is Cohen--Macaulay. Moreover,
$B/A$ has finite length, so $\fa_Q^n=J^n$ for $n\gg0$, and, writing $A_+=\bigoplus_{n>0}A_n$,
\[
 H^1_{A_+}(A)\cong B/A,\qquad \dim_k H^1_{A_+}(A)_1=D(Q).
\]
In particular, $D(Q)=0$ if and only if $A$ is normal, or equivalently
Cohen--Macaulay. For general configurations of $d\geq3$ points the surface
is embedded in $\PP^{N-\epsilon_d}$; its coordinate ring is normal and
Cohen--Macaulay in even degree and has depth one in odd degree
(Corollary~\ref{cor:cone-fiber-general}). Thus failure of the WLP
for some additional generator corresponds to failure of projective
normality, not to a singularity of the surface.

There is also an osculating interpretation of the defect. Set
$V=R_d/I_d$, $K=\T(Q)/I_d$, and let $X_Q\subset\PP(V)$ be the embedding
of $Y$ by the complete linear system of $\mathcal D$. For a nonzero
subspace $W\subset V$ such that projection from $\PP(W)$ has
two-dimensional image on $X_Q$, the projected surface has a generic
osculating defect of order $d-1$ if and only if $W\subseteq K$.
In that case the defect is one and the projection is an embedding.
Moreover, the apolar form associated with $B_Q$ induces a nondegenerate
bilinear form on $V/K$. Its orthogonal hyperplane to a general point
of the surface of cones is the osculating hyperplane of order $d-1$.
Thus the surface is projectively equivalent to the closure of its
general osculating hyperplanes of order $d-1$ in the dual projective
space (Proposition~\ref{prop:cone-osc-duality}). This is higher-order
self-duality, not ordinary projective duality. For $d=3$, we recover
the classical Togliatti surface (cf.\ \cite{DP}).

For an essential arrangement, the preceding results
give the following expressions for the defect:
\[
 \begin{aligned}
 D(Q)&=\dim_k(\T(Q)/I_d)=N+1-\rk A_Q\\
     &=\dim_k(C_Q)_d=\mu(J)-\mu(\fa_Q)\\
     &=\dim_k(\U_Q)_0=\dim_k H^1_{A_+}(A)_1.
 \end{aligned}
\]
Its vanishing is equivalent to the WLP for every
additional generator $f\in R_d\setminus I_d$,
to the integral closedness of the cone ideal,
and to the projective normality of the surface
of cones.


\section{The weak Lefschetz property and apolarity}
\label{sec:pair}

Let $k$ be a field of characteristic zero and set $R=k[x,y,z]$.
Let $\mathcal A=\{L_1,\ldots,L_d\}$ be an arrangement of
$d\geq2$ distinct lines in $\PP_k^2$, where $L_i=V(\ell_i)$
for $\ell_i\in R_1$. Set
\[
 Q=\ell_1\cdots\ell_d,\qquad I=(\ell_1^d,\ldots,\ell_d^d),
 \qquad N=\binom{d+1}{2}.
\]
When studying the WLP, we assume that $\mathcal A$ is essential,
that is, $\langle\ell_1,\ldots,\ell_d\rangle_k=R_1$, so that
$R/I$ is Artinian. For a nonzero linear form $\ell\in R_1$, set
$B=R/(\ell)$ and denote by $\bar f$ the image of $f\in R$ in $B$.

\begin{Remark}\label{lem:powers}
Let $P$ be a standard graded polynomial ring over $k$.
If $\ell_1,\ldots,\ell_r\in P_1$ are pairwise nonproportional
nonzero linear forms and $e\geq r-1$, then their $e$-th powers
are linearly independent (see \cite[Theorem 1.3]{KS}).
Indeed, suppose that $\sum_{i=1}^r c_i\ell_i^e=0$ with $c_i\in k$.
Fix $i$. For each $j\ne i$, choose a $k$-derivation $\delta_j$
of $P$ with $\delta_j(P_1)\subseteq k$, $\delta_j(\ell_j)=0$
and $\delta_j(\ell_i)=1$. Since these derivations commute,
applying $\prod_{j\ne i}\delta_j$ to the relation gives
$c_i\frac{e!}{(e-r+1)!}\ell_i^{e-r+1}=0$. Hence $c_i=0$.
\end{Remark}

Choose a basis $\{s,t\}$ of $B_1$, so that $B=k[s,t]$.
For $e\geq0$, consider the apolar pairing
$[-,-]_e:B_e\times B_e\longrightarrow k$ defined by
\[
 [F,G]_e=\sum_{j=0}^e\frac{(-1)^j F_jG_{e-j}}{\binom ej},
\]
where $F=\sum_{j=0}^e F_js^{e-j}t^j$ and
$G=\sum_{j=0}^e G_js^{e-j}t^j$.
Its matrix in the monomial basis is antidiagonal with nonzero
entries, so the pairing is nondegenerate. Moreover,
$[F,G]_e=(-1)^e[G,F]_e$. For $p,q\in k$, we have
\begin{equation}\label{eq:binary-eval}
 [(ps+qt)^e,G]_e=G(-q,p).
\end{equation}
In particular, $[(ps+qt)^e,(rs+wt)^e]_e=(pw-qr)^e$.
Since the $e$-th powers of linear forms span $B_e$ by
Remark~\ref{lem:powers}, a change of basis multiplies the
pairing by a nonzero scalar.

If $m_1,\ldots,m_b\in B_1$ are pairwise nonproportional
nonzero linear forms and $b\leq d$, then
\begin{equation}\label{eq:binary-orthogonal}
 \langle m_1^d,\ldots,m_b^d\rangle_k^\perp
 =(m_1\cdots m_b)B_{d-b}.
\end{equation}
Indeed, by \eqref{eq:binary-eval}, $[m_i^d,h]_d=0$
if and only if $m_i$ divides $h$.

The following proposition relates the WLP to the apolar
pairing (see \cite{MMO,DIV}).

\begin{Proposition}\label{prop:WLP}
Let $f\in R_d\setminus I_d$ and let $\ell\in R_1$ be general.
The multiplication map
\[
 \mu_\ell:(R/(I,f))_{d-1}
 \stackrel{\cdot\ell}{\longrightarrow}(R/(I,f))_d
\]
is not an isomorphism if and only if $[\bar f,\bar Q]_d=0$.
In this case, $\dim_k\ker\mu_\ell=\dim_k\operatorname{coker}\mu_\ell=1$.
If $\mathcal A$ is essential, then $R/(I,f)$ has the WLP
if and only if $\mu_\ell$ is an isomorphism.
\end{Proposition}

\begin{proof}
Set $A=R/(I,f)$. For a general $\ell$, the images
$\bar\ell_1,\ldots,\bar\ell_d$ are nonzero and pairwise
nonproportional. By \eqref{eq:binary-orthogonal} and
nondegeneracy of the pairing,
\[
 \langle\bar\ell_1^d,\ldots,\bar\ell_d^d\rangle_k
 =\{g\in B_d:[g,\bar Q]_d=0\}.
\]
By Remark~\ref{lem:powers}, $\dim_k I_d=d$, so that
$\dim_k A_d=\binom{d+2}{2}-d-1=N=\dim_k A_{d-1}$.
Since
\[
 \operatorname{coker}\mu_\ell\cong
 B_d/\langle\bar\ell_1^d,\ldots,\bar\ell_d^d,\bar f\rangle_k,
\]
the first two assertions follow.

For any quotient $C$ of $R$ by an ideal generated in degree $d$,
multiplication by a nonzero $\ell$ is injective in degrees less than
$d-1$. Since $C/\ell C$ is standard graded, $(C/\ell C)_d=0$
implies $(C/\ell C)_j=0$ for all $j\geq d$.
Thus, if $C$ is Artinian and $\dim_k C_d\leq\dim_k C_{d-1}$,
it has the WLP if and only if multiplication from degree $d-1$
to degree $d$ is surjective for a general $\ell$. Applying this
observation to $A$ proves the last assertion.
\end{proof}

\begin{Remark}
Suppose that $\mathcal A$ is essential, $d$ is odd and
$Q\notin I_d$. Since $[\bar Q,\bar Q]_d=0$,
Proposition~\ref{prop:WLP} recovers the failure of the WLP
for $R/(I,Q)$ established in \cite[Proposition 3.2]{DIV}
(see also \cite[Theorem 3.1]{Valles}).
\end{Remark}

Set $S=k[a_1,a_2,a_3]$ and write
$\ab=(a_1,a_2,a_3)$, $\uu=(u_1,u_2,u_3)$ and
$\bb_i=(b_{i1},b_{i2},b_{i3})$, where
$\ell_i=b_{i1}x+b_{i2}y+b_{i3}z$.
Following \cite{FN}, consider the polynomial
\begin{equation}\label{eq:G}
 G_Q(\uu,\ab)=\prod_{i=1}^d\det\begin{pmatrix}
 \uu\\ \bb_i\\ \ab
 \end{pmatrix}
 =\sum_{|\alpha|=d}\uu^\alpha g_\alpha(\ab),
 \qquad g_\alpha\in S_d.
\end{equation}

For $e\geq0$, consider the normalized apolar pairing
$\pair{-}{-}_e:R_e\times S_e\longrightarrow k$ given by
\[
 \pair{f}{h}_e=\frac{1}{e!}f(\partial_{a_1},\partial_{a_2},
 \partial_{a_3})h
 =\sum_{|\alpha|=e}\frac{f_\alpha h_\alpha}{\binom e\alpha},
\]
where $f_\alpha,h_\alpha$ are the coefficients in the respective
monomial bases and $\binom e\alpha=e!/(\alpha_1!\alpha_2!\alpha_3!)$.
The pairing is nondegenerate and satisfies
\[
 \pair{(b_1x+b_2y+b_3z)^e}{h}_e=h(b_1,b_2,b_3).
\]
Since $k$ is infinite, the orthogonal complement of the span of
the $e$-th powers of linear forms is zero. Hence these powers span $R_e$.

Consider the $k$-linear map $B_Q:R_d\longrightarrow S_d$ defined by
\[
 B_Q(f)=\frac{1}{d!}f(\partial_{u_1},\partial_{u_2},\partial_{u_3})G_Q
 =\sum_{|\alpha|=d}\frac{f_\alpha}{\binom d\alpha}g_\alpha,
\]
and set $\T(Q)=\ker B_Q$. In the notation of \cite[Equation (2)]{PT},
we have $J_d(Q,f)=(-1)^d d!B_Q(f)$.

For $H\in R_d$, let $A_H$ denote the coefficient matrix of
\[
 H(u_2a_3-u_3a_2,\,u_3a_1-u_1a_3,\,u_1a_2-u_2a_1),
\]
with rows and columns indexed by the monomials of degree $d$
in $\uu$ and $\ab$, respectively, in the same order.
Interchanging $\uu$ and $\ab$ gives $A_H\tr=(-1)^dA_H$.
Thus $A_H$ is symmetric for even $d$ and alternating for odd $d$.
For $H=Q$, the above polynomial is $(-1)^dG_Q$.
By the definition of $B_Q$ and the identity
$A_Q\tr=(-1)^dA_Q$, the matrix of $B_Q$ in the
monomial bases is
\[
 (-1)^dA_Q\tr
 \diag\left(\frac{1}{\binom d\alpha}\right)_{|\alpha|=d}
 =
 A_Q\diag\left(\frac{1}{\binom d\alpha}\right)_{|\alpha|=d}.
\]
In particular, $\rk B_Q=\rk A_Q$, and $f\in\T(Q)$ if and only
if the column vector $(f_\alpha/\binom d\alpha)_\alpha$ belongs
to $\ker A_Q$. For $f=\ell_i^d$, this vector is $(\bb_i^\alpha)_\alpha$.

\begin{Lemma}\label{lem:restriction}
For $f\in R$, set $\bar f=f(x,y,-(a_1x+a_2y)/a_3)$.
Then, for $f\in R_d$, the following identity holds in $S_{a_3}$:
\[
 B_Q(f)=a_3^d[\bar f,\bar Q]_d,
\]
where the binary apolar pairing in $x,y$ is extended to $S_{a_3}$.
Moreover, for $f,g\in R_d$,
\[
 \pair{f}{B_Q(g)}_d=(-1)^d\pair{g}{B_Q(f)}_d.
\]
\end{Lemma}

\begin{proof}
Let $v=v_1x+v_2y+v_3z$ and write $\bar v=px+qy$, where
$p=v_1-a_1v_3/a_3$ and $q=v_2-a_2v_3/a_3$.
A direct computation gives
\[
 a_3\bar\ell_i(-q,p)=\det\begin{pmatrix}
 v_1&v_2&v_3\\ b_{i1}&b_{i2}&b_{i3}\\ a_1&a_2&a_3
 \end{pmatrix}.
\]
By \eqref{eq:binary-eval}, we obtain
$a_3^d[\bar v^d,\bar Q]_d=G_Q(\mathbf v,\ab)=B_Q(v^d)$,
where $\mathbf v=(v_1,v_2,v_3)$.
The first identity follows by linearity, since the $d$-th
powers of linear forms span $R_d$.
For the second, it suffices to take $f=v^d$ and $g=w^d$,
where $v,w\in R_1$. We have
\[
 \pair{v^d}{B_Q(w^d)}_d=G_Q(\mathbf w,\mathbf v)
 =(-1)^dG_Q(\mathbf v,\mathbf w)
 =(-1)^d\pair{w^d}{B_Q(v^d)}_d.
\]
\end{proof}

Since $B_Q(\ell_i^d)=G_Q(\bb_i,\ab)=0$, we have $I_d\subseteq\T(Q)$.
Moreover, if $d$ is odd, Lemma~\ref{lem:restriction} gives
$Q\in\T(Q)$. Set
\begin{equation}\label{eq:defect}
 D(Q)=\dim_k(\T(Q)/I_d)=N+1-\rk A_Q.
\end{equation}

\begin{Corollary}\label{cor:locus}
Suppose that $\mathcal A$ is essential. The locus of classes
$[f]\in\PP(R_d/I_d)$ such that $R/(I,f)$ fails the WLP is
\[
 \mathcal L_Q=\PP(\T(Q)/I_d).
\]
In particular, $\mathcal L_Q$ is empty if $D(Q)=0$ and
$\dim\mathcal L_Q=D(Q)-1$ otherwise.
\end{Corollary}

\begin{proof}
By Proposition~\ref{prop:WLP} and Lemma~\ref{lem:restriction},
$R/(I,f)$ fails the WLP if and only if $B_Q(f)=0$.
The assertion follows from $I_d\subseteq\T(Q)=\ker B_Q$.
\end{proof}

We next consider several additional generators of the same degree.

\begin{Proposition}\label{prop:multiple}
Let $\ell_1,\ldots,\ell_b\in R_1$ be pairwise nonproportional
nonzero linear forms, set $J=(\ell_1^d,\ldots,\ell_b^d)$,
and let $f_1,\ldots,f_t\in R_d$ have linearly independent classes
modulo $J_d$. Set $A=R/(J,f_1,\ldots,f_t)$ and let
$\mu_\ell:A_{d-1}\stackrel{\cdot\ell}{\longrightarrow}A_d$
be the multiplication map for a general $\ell\in R_1$.
If $b\leq d$, let $e$ be the dimension of the span of the classes
of $\bar f_1,\ldots,\bar f_t$ in
$B_d/\langle\bar\ell_1^d,\ldots,\bar\ell_b^d\rangle_k$. Then
\[
 \dim_k\ker\mu_\ell=t-e,\qquad
 \dim_k\operatorname{coker}\mu_\ell=d+1-b-e.
\]
In particular, $\mu_\ell$ has maximal rank if and only if
$e=\min\{t,d+1-b\}$. If $b\geq d+1$, then $\mu_\ell$ is surjective.
\end{Proposition}

\begin{proof}
For a general $\ell$, the images $\bar\ell_1,\ldots,\bar\ell_b$
are nonzero and pairwise nonproportional. We have
\[
 \operatorname{coker}\mu_\ell\cong B_d/
 \langle\bar\ell_1^d,\ldots,\bar\ell_b^d,\bar f_1,\ldots,\bar f_t\rangle_k.
\]
If $b\leq d$, Remark~\ref{lem:powers} gives $\dim_k J_d=b$ and
$\dim_k\langle\bar\ell_1^d,\ldots,\bar\ell_b^d\rangle_k=b$.
Thus $\dim_k\operatorname{coker}\mu_\ell=d+1-b-e$.
Since $\dim_k A_{d-1}=N$ and $\dim_k A_d=N+d+1-b-t$,
we obtain $\dim_k\ker\mu_\ell=t-e$. The assertion on maximal
rank follows. If $b\geq d+1$, any $d+1$ of the restricted
powers form a basis of $B_d$ by Remark~\ref{lem:powers}, so that
$\mu_\ell$ is surjective.
\end{proof}

With the notation of Proposition~\ref{prop:multiple}, suppose
that $b\leq d$ and set $Q_\ell=\bar\ell_1\cdots\bar\ell_b$.
By \eqref{eq:binary-orthogonal}, the apolar pairing induces
\[
 B_d/\langle\bar\ell_1^d,\ldots,\bar\ell_b^d\rangle_k
 \simeq (Q_\ell B_{d-b})^*.
\]
Thus, for a basis $\{g_1,\ldots,g_{d+1-b}\}$ of $B_{d-b}$,
$e$ is the rank of the matrix
\[
 M_\ell=\big([\bar f_\nu,Q_\ell g_j]_d\big)_{
 1\leq j\leq d+1-b,\,1\leq\nu\leq t}.
\]
Writing $\ell=a_1x+a_2y+z$ and choosing the monomial basis
of $B_{d-b}$ in $x,y$, the entries of $M_\ell$ are polynomials
in $a_1,a_2$. Its rank for general $\ell$ is thus its rank over
$k(a_1,a_2)$.

If $A$ is Artinian and $b+t\geq d+1$, then
$\dim_k A_d\leq\dim_k A_{d-1}$, since
$\dim_k J_d\geq\min\{b,d+1\}$. By the observation in the proof
of Proposition~\ref{prop:WLP}, $A$ has the WLP if and only if
$\mu_\ell$ is surjective for general $\ell$.
In particular, if $J=I$ and $f_1,\ldots,f_t\in\T(Q)$ have
linearly independent classes modulo $I_d$, where $t\geq1$,
then $e=0$ by Lemma~\ref{lem:restriction} and
\eqref{eq:binary-orthogonal}. Hence
\[
 \dim_k\ker\mu_\ell=t,\qquad
 \dim_k\operatorname{coker}\mu_\ell=1.
\]
If $\mathcal A$ is essential, then $R/(I,f_1,\ldots,f_t)$ fails the WLP.

We conclude this section with a geometric interpretation of
$\mathcal L_Q$ (see \cite{MMO,DIV}).

\begin{Proposition}\label{prop:osculation}
Suppose that $\mathcal A$ is essential. Consider the rational map
\[
 \phi_I:\PP(R_1)\dashrightarrow\PP(R_d/I_d),\qquad
 [\ell]\mapsto[\ell^d\bmod I_d].
\]
For a general $[\ell]\in\PP(R_1)$, the osculating space of order
$d-1$ of $\phi_I$ is the hyperplane
\[
 \mathcal H_\ell=\PP((I_d+\ell R_{d-1})/I_d).
\]
Moreover,
\[
 \mathcal L_Q=\bigcap_{[\ell]\in U}\mathcal H_\ell,
\]
where $U$ is any dense open subset of $\PP(R_1)$ on which
$\bar\ell_1^d,\ldots,\bar\ell_d^d$ are linearly independent.
For any point $[f]\in\PP(R_d/I_d)$, the closure of the image
of $\phi_I$ under projection from $[f]$ is a surface. It has
osculating defect of order $d-1$ if and only if $[f]\in\mathcal L_Q$.
In this case, the defect is one.
\end{Proposition}

\begin{proof}
Extend $\ell$ to a basis $\{\ell,u,v\}$ of $R_1$.
The partial derivatives of $(\ell+su+tv)^d$ of order at most
$d-1$, evaluated at $(0,0)$, span $\ell R_{d-1}$.
On $U$, we have $I_d\cap\ell R_{d-1}=0$ by independence of the
restricted powers. Hence $(I_d+\ell R_{d-1})/I_d$ has dimension
$N$, whereas $R_d/I_d$ has dimension $N+1$. This gives $\mathcal H_\ell$.

By Proposition~\ref{prop:WLP} and Lemma~\ref{lem:restriction},
$f\in I_d+\ell R_{d-1}$ for a general $\ell$ if and only if
$f\in\T(Q)$. Since $I_d+\ell R_{d-1}$ has constant dimension
on $U$, the condition $f\in I_d+\ell R_{d-1}$ is closed on $U$.
This gives the asserted intersection.

Let $\pi_f$ denote the projection from $[f]$.
The composition $\pi_f\circ\phi_I$ is defined at a general point,
since the $d$-th powers of linear forms span $R_d$.
The derivatives of its parametrization up to order $d-1$ span
the image of $(I_d+\ell R_{d-1})/I_d$ in the quotient by the
line corresponding to $[f]$. The dimension of this vector space
is $N-1$ if $[f]\in\mathcal H_\ell$ and $N$ otherwise.
Since $d\geq3$, we have $N-1>d$, whereas the derivatives up to
order $d-1$ of a parametrization whose image is a curve or a
point span at most $d$ dimensions at a general point, by the
chain rule. Thus the image has dimension two.
Since the map onto its image is generically finite and $k$ has
characteristic zero, these derivatives compute the
osculating spaces at general points of the image.
Since the number of partial derivatives of order
at most $d-1$, including order zero, is
$\binom{d+1}{2}=N$, the expected projective
dimension is $N-1$.
By the second assertion, $[f]\in\mathcal H_\ell$ for a general
$\ell$ if and only if $[f]\in\mathcal L_Q$, proving the result.
\end{proof}


\section{The algebraic structure of cone ideals}
\label{sec:ideal}

Let $Z=\{[\bb_1],\ldots,[\bb_d]\}$ be the set of points dual to
the lines of $\mathcal A$ and set $\fm=(a_1,a_2,a_3)\subset S$.
Consider the ideal
\[
 \fa_Q=(g_\alpha:|\alpha|=d)\subset S,
\]
where the $g_\alpha$ are as in \eqref{eq:G}.
For $[\uu]\notin Z$, the polynomial $G_Q(\uu,\ab)$ is the
product of the equations of the lines joining $[\uu]$ to the
points of $Z$, counted with multiplicity. Since $k$ is infinite,
these polynomials span $(\fa_Q)_d$. Thus $\fa_Q$ is the cone ideal
of $Z$ in the sense of \cite[Definition 3.1.3]{Cho}.
If the centre is $[\bb_i]\in Z$, one may choose any line through
$[\bb_i]$ for the $i$th factor. The resulting polynomial is a
scalar multiple of a directional derivative of $G_Q$ at
$\uu=\bb_i$, and hence belongs to $(\fa_Q)_d$
(see \cite[Section 3]{FN}).

For each $i$, let $\fp_i=I_2\begin{pmatrix}\bb_i\\\ab\end{pmatrix}$
be the defining ideal of $[\bb_i]$ in $S$ and set
\[
 I_Z=\bigcap_{i=1}^d\fp_i,\qquad J=\prod_{i=1}^d\fp_i.
\]
For $n\geq1$, we have $I_Z^{(n)}=\bigcap_{i=1}^d\fp_i^n$.
We denote the integral closure of an ideal $\fa\subset S$ by
$\overline{\fa}$.

The following theorem determines the integral closure of every power
of the cone ideal and relates $D(Q)$ to its integral closure and
saturation. The saturation statement is due to Cho
\cite[Propositions~2.1.9 and~3.3.2]{Cho}; we give a direct algebraic
proof over $k$.

\begin{Theorem}\label{thm:ideal}
With the above notation, the following hold.
\begin{enumerate}
\item $\fa_Q^{\sat}=I_Z$, where saturation is with respect to $\fm$.
\item For every $n\geq1$, one has
\[
 \overline{\fa_Q^{\,n}}=J^n=I_Z^{(n)}\cap\fm^{nd}.
\]
In particular, $\fa_Q$ is a reduction of $J$ and
$\overline{\Rees_S(\fa_Q)}=\Rees_S(J)$ in their common field of
fractions $\operatorname{Frac}(S)(t)$.
\item $\reg(J^n)=nd$ for every $n\geq1$, and
\[
 D(Q)=\dim_k(J/\fa_Q)_d=\dim_k H^0_{\fm}(S/\fa_Q)_d.
\]
\end{enumerate}
\end{Theorem}

\begin{proof}
(1) Set $F_i=\det\begin{pmatrix}\uu\\\bb_i\\\ab\end{pmatrix}$ and
let $\content_{\uu}$ denote the content with respect to $\uu$.
Since $\content_{\uu}(F_i)=\fp_i$ and
$\content_{\uu}(\prod_i F_i)=\fa_Q$, we have
$\fa_Q\subseteq J\subseteq I_Z$.
If $\mathfrak q\ne\fm$ is a homogeneous prime containing $\fa_Q$,
then $\prod_i F_i$ vanishes modulo $\mathfrak q$. Thus some $F_i$
vanishes modulo $\mathfrak q$, so $\fp_i\subseteq\mathfrak q$ and
hence $\mathfrak q=\fp_i$.

Fix $i$. For a general $\mathbf v\in k^3$, the factors
$F_j(\mathbf v,\ab)$ with $j\ne i$ are units in $S_{\fp_i}$,
since $F_j(\mathbf v,\bb_i)\ne0$. As
$G_Q(\mathbf v,\ab)\in\fa_Q$, we have
$F_i(\mathbf v,\ab)\in(\fa_Q)_{\fp_i}$. These forms span
$(\fp_i)_1$ as $\mathbf v$ varies in a nonempty open subset of $k^3$.
Thus $(\fa_Q)_{\fp_i}=(\fp_i)_{\fp_i}$, so $I_Z/\fa_Q$ has
finite length. Since $I_Z$ is saturated, $\fa_Q^{\sat}=I_Z$.

(2) Applying \cite[Lemma~3.2]{CH} to the product
$J^n=\prod_i\fp_i^n$, with each $\fp_i$ repeated $n$ times,
and using $\fp_i+\fp_j=\fm$ for $i\ne j$, we obtain
\[
 J^n=\left(\bigcap_{i=1}^d\fp_i^n\right)
 \cap\fm^{nd}=I_Z^{(n)}\cap\fm^{nd}.
\]
Powers of ideals generated by independent linear forms
are integrally closed, as are intersections of integrally
closed ideals. Hence $J^n$ is integrally closed.

Let $\nu$ be a valuation of $\operatorname{Frac}(S)$ nonnegative on $S$.
For $0\ne F\in S[\uu]$, set $\nu(F)=\nu(\content_{\uu}(F))$, the
minimum value of its coefficients. Dividing two nonzero polynomials
$F,G$ by coefficients of minimum valuation and reducing modulo the
maximal ideal of the valuation ring gives two nonzero polynomials
whose product is nonzero. Thus $\nu(FG)=\nu(F)+\nu(G)$, and hence
\[
 \nu(\fa_Q)=\sum_{i=1}^d\nu(\fp_i)=\nu(J).
\]
By the valuative criterion, $\overline{\fa_Q^{\,n}}=\overline{J^n}=J^n$
for every $n\geq1$. Thus $\fa_Q$ is a reduction of $J$, and since $S$
is normal,
\[
 \overline{\Rees_S(\fa_Q)}
 =\bigoplus_{n\geq0}\overline{\fa_Q^{\,n}}t^n=\Rees_S(J).
\]

(3) By \cite[Theorem~3.1]{CH}, $J^n$ has a linear resolution, so
$\reg(J^n)=nd$. By (2), $J_d=(I_Z)_d$, and the evaluation property of
the apolar pairing gives $(I_Z)_d=I_d^\perp$. Thus $\dim_k J_d=N+1$.
Since $\dim_k(\fa_Q)_d=\rk A_Q$, by \eqref{eq:defect} we obtain
$D(Q)=\dim_k(J/\fa_Q)_d$. The last equality follows from (1), since
$H^0_{\fm}(S/\fa_Q)=I_Z/\fa_Q$.
\end{proof}

\begin{Corollary}\label{cor:normalWLP}
The following conditions are equivalent.
\begin{enumerate}
\item $D(Q)=0$.
\item $\fa_Q=J$.
\item $\fa_Q$ is integrally closed.
\end{enumerate}
If $\mathcal A$ is essential, these conditions are also equivalent to
$R/(I,f)$ having the WLP for every $f\in R_d\setminus I_d$.
\end{Corollary}

\begin{proof}
Since $\fa_Q$ and $J$ are generated in degree $d$, the equivalences
follow from Theorem~\ref{thm:ideal}(2) and (3). The last assertion
follows from Corollary~\ref{cor:locus}.
\end{proof}

\begin{Remark}
Set $C_Q=J/\fa_Q=\overline{\fa_Q}/\fa_Q$, a finite-length graded
module by Theorem~\ref{thm:ideal}(1). Since $\fa_Q$, $J$ and $C_Q$
are generated in degree $d$, Theorem~\ref{thm:ideal}(3) gives
\[
 D(Q)=\mu(J)-\mu(\fa_Q)=\mu(C_Q),
\]
where $\mu$ denotes the minimal number of homogeneous generators.
\end{Remark}

\begin{Corollary}\label{cor:duality}
There is a natural isomorphism of $k$-vector spaces
$\T(Q)/I_d\cong ((C_Q)_d)^*$.
\end{Corollary}

\begin{proof}
Since $\im B_Q=(\fa_Q)_d$, Lemma~\ref{lem:restriction} gives
$((\fa_Q)_d)^\perp=\T(Q)$. On the other hand, $J_d^\perp=I_d$ by
the proof of Theorem~\ref{thm:ideal}(3). Dualizing
$0\to(\fa_Q)_d\to J_d\to(C_Q)_d\to0$ yields the assertion.
\end{proof}

We next give a determinantal description of the cone ideal.
Set $L=a_1x+a_2y+a_3z$. Multiplication by $L$ induces the homogeneous
$S$-linear map (see \cite[Section 2]{BLN})
\[
 \Phi_Q:R_{d-1}\otimes_k S(-1)\longrightarrow(R/I)_d\otimes_k S.
\]
Choosing bases, we write $\Phi_Q:S(-1)^N\longrightarrow S^{N+1}$.
Since $I_d\cap\ell R_{d-1}=0$ for a general $\ell\in R_1$,
$\Phi_Q$ has rank $N$ and is injective. Set $M_Q=\Coker\Phi_Q$ and
\[
 \Delta_Q=\prod_{1\leq i<j\leq d}
 \det\begin{pmatrix}\bb_i\\\bb_j\\\ab\end{pmatrix}.
\]

\begin{Theorem}\label{thm:minors}
One has $I_N(\Phi_Q)=\Delta_Q\fa_Q$. In particular,
$\fa_Q=I_N(\Phi_Q):(\Delta_Q)$ and the greatest common divisor of the
maximal minors of $\Phi_Q$ is $\Delta_Q$, up to a nonzero scalar.
\end{Theorem}

\begin{proof}
Let $\mathcal B$ be a monomial basis of $R_{d-1}$. For $f\in R_d$,
let $\Psi_f$ be the determinant of the columns
$(L\mathcal B,\ell_1^d,\ldots,\ell_d^d,f)$ in a fixed monomial basis
of $R_d$. Completing $\{\ell_1^d,\ldots,\ell_d^d\}$ to a basis of
$R_d$, we see that the $\Psi_f$, as $f$ varies over a basis of $R_d$,
generate $I_N(\Phi_Q)$.

Over $S_{a_3}$, the elements of $L\mathcal B$ together with
$x^{d-j}y^j$, $0\leq j\leq d$, form a basis of $R_d\otimes_k S_{a_3}$.
Ordering the monomials by the exponent of $z$, the determinant of
the change of basis is $\pm a_3^N$. Hence, up to a fixed sign,
\[
 \Psi_f=a_3^N\det(\bar\ell_1^d,\ldots,\bar\ell_d^d,\bar f),
\]
where the bars denote the substitution in Lemma~\ref{lem:restriction}.
Let $v=v_1x+v_2y+v_3z$, $\mathbf v=(v_1,v_2,v_3)$ and write
$\bar\ell_i=p_ix+q_iy$, $\bar v=px+qy$. By the homogeneous
Vandermonde formula,
\[
 \Psi_{v^d}=\gamma a_3^N\prod_{i<j}(p_iq_j-p_jq_i)
 \prod_{i=1}^d(p_iq-pq_i),\qquad \gamma\in k^\times.
\]
Since
\[
 a_3(p_iq_j-p_jq_i)=\det\begin{pmatrix}\bb_i\\\bb_j\\\ab\end{pmatrix},
 \qquad
 a_3(p_iq-pq_i)=\det\begin{pmatrix}\bb_i\\\mathbf v\\\ab\end{pmatrix},
\]
and $N=\binom d2+d$, we obtain
$\Psi_{v^d}=\gamma'\Delta_Q G_Q(\mathbf v,\ab)
=\gamma'\Delta_Q B_Q(v^d)$ for a fixed $\gamma'\in k^\times$.
Since the $d$th powers of linear forms span $R_d$, the equality
$\Psi_f=\gamma'\Delta_Q B_Q(f)$ holds for every $f\in R_d$.
As $\im B_Q=(\fa_Q)_d$, this gives $I_N(\Phi_Q)=\Delta_Q\fa_Q$.
By Theorem~\ref{thm:ideal}, $\hht\fa_Q=2$, so its generators have
no nonconstant common factor. The remaining assertions follow.
\end{proof}

For each intersection point $p$ of $\mathcal A$, let $r_p$ denote
the number of lines passing through $p$ and let $\lambda_p\in S_1$
be an equation of its dual line. Each pair of lines meeting at $p$
gives a factor proportional to $\lambda_p$. Thus
\begin{equation}\label{eq:delta}
 \Delta_Q=\gamma\prod_p\lambda_p^{\binom{r_p}{2}},
 \qquad \gamma\in k^\times.
\end{equation}
In particular, $\Delta_Q$ is squarefree if and only if no three lines
of $\mathcal A$ are concurrent. Set $c=N-d=\binom d2$.

\begin{Proposition}\label{prop:torsion}
Let $\U_Q$ denote the torsion submodule of $M_Q$. There is an exact
sequence
\[
 0\longrightarrow\U_Q\longrightarrow M_Q\longrightarrow\fa_Q(d)
 \longrightarrow0.
\]
Moreover, $(\U_Q)_0\cong\T(Q)/I_d$, so $\dim_k(\U_Q)_0=D(Q)$,
and $\U_Q$ is a Cohen--Macaulay $S$-module of dimension two with
$\pd_S\U_Q=1$ and $\Delta_Q\U_Q=0$.
\end{Proposition}

\begin{proof}
Since $I_d\subseteq\T(Q)$, the map $B_Q$ induces a surjective
homogeneous $S$-linear map $S^{N+1}\longrightarrow\fa_Q(d)$.
Its composition with $\Phi_Q$ vanishes by Lemma~\ref{lem:restriction},
since every multiple of $L$ restricts to zero modulo $L$.
Thus we obtain a surjection $M_Q\longrightarrow\fa_Q(d)$.
As both modules have rank one and $\fa_Q(d)$ is torsion-free,
its kernel is $\U_Q$. Taking degree-zero components yields
$(\U_Q)_0\cong\T(Q)/I_d$ and hence $\dim_k(\U_Q)_0=D(Q)$.

If $v\in S^{N+1}$ represents an element of $\U_Q$, then
$v=\Phi_Qw$ for some $w\in\operatorname{Frac}(S)^N$. By Cramer's
rule, $hw\in S^N$ for every nonzero maximal minor $h$ of $\Phi_Q$.
Since $S$ is a UFD, Theorem~\ref{thm:minors} gives $\Delta_Qw\in S^N$,
so $\Delta_Qv\in\im\Phi_Q$ and $\Delta_Q\U_Q=0$.
For every height-one prime $\mathfrak q$ containing $\Delta_Q$,
the maximal minors of $(\Phi_Q)_{\mathfrak q}$ are nonunits. Hence
its cokernel over the DVR $S_{\mathfrak q}$ has nonzero torsion.
Thus $(\U_Q)_{\mathfrak q}\ne0$, and since $d\geq2$,
$\dim_S\U_Q=2$.

The minimal presentation of $M_Q$ gives $\pd_SM_Q=1$, hence
$\depth M_Q=2$. Since $\depth\fa_Q\geq1$, the depth lemma gives
$\depth\U_Q\geq2$. Therefore $\U_Q$ is Cohen--Macaulay and
$\pd_S\U_Q=1$ by the Auslander--Buchsbaum formula.
\end{proof}

In particular, if $\mathcal A$ is essential, then
$\mathcal L_Q=\PP((\U_Q)_0)$ under the above identification.

\begin{Corollary}\label{cor:linearU}
The Hilbert series of $\U_Q$ is
\[
 \HS_{\U_Q}(t)=\frac{ct}{(1-t)^2}+\HS_{C_Q(d)}(t).
\]
If $D(Q)=0$, then $\U_Q$ has the minimal graded free resolution
\[
 0\longrightarrow S(-2)^c\longrightarrow S(-1)^c
 \longrightarrow\U_Q\longrightarrow0.
\]
\end{Corollary}

\begin{proof}
By Remark~\ref{lem:powers}, the evaluation property and
Theorem~\ref{thm:ideal}, $\dim_k J_{d+j}=\binom{d+j+2}{2}-d$
for $j\geq0$. On the other hand, the resolution of $M_Q$ gives
$\dim_k(M_Q)_j=\binom{j+2}{2}+N(j+1)$. Their difference is $cj$.
The exact sequence in Proposition~\ref{prop:torsion} and
$0\to\fa_Q\to J\to C_Q\to0$ now give the Hilbert series.

If $D(Q)=0$, then $\fa_Q=J$, which has a linear resolution.
The kernel of the minimal presentation $S^{N+1}\to J(d)$ is
generated in degree one, as is its quotient $\U_Q$ by $\im\Phi_Q$.
Since $\pd_S\U_Q=1$, the Hilbert numerator $ct-ct^2$ gives the
claimed resolution.
\end{proof}

\begin{Proposition}\label{prop:ann}
For each intersection point $p$, let $r_p$ and $\lambda_p$ be as in
\eqref{eq:delta}. Then
\[
 \Ann_S\U_Q=\left(\prod_p\lambda_p^{r_p-1}\right),\qquad
 (\U_Q)_{(\lambda_p)}\cong\bigoplus_{j=1}^{r_p-1}
 S_{(\lambda_p)}/(\lambda_p^j).
\]
Moreover, $e(\U_Q)=c$ and the zeroth Fitting ideal of $\U_Q$ is
$(\Delta_Q)$.
\end{Proposition}

\begin{proof}
Fix $p$ and set $V=S_{(\lambda_p)}$, $\pi=\lambda_p$ and $r=r_p$.
Some coefficient of $L$ is a unit in $V$, so eliminating the
corresponding variable gives
\[
 (M_Q)_{(\pi)}\cong V[s,t]_d/
 \langle\bar\ell_1^d,\ldots,\bar\ell_d^d\rangle_V.
\]
Since $\hht\fp_i=2$, none of the restricted linear forms vanishes
modulo $\pi$ (otherwise all minors of
$\begin{pmatrix}\bb_i\\\ab\end{pmatrix}$ would belong to $(\pi)$).
The residue field of $V$ is infinite. After a change of binary
coordinates, the first coefficient of every $\bar\ell_i$ is a unit.
Up to invertible row and column scalings, the matrix of the restricted
powers is the evaluation matrix of $1,T,\ldots,T^d$ at parameters
$t_1,\ldots,t_d\in V$. By the determinant identity in the proof of
Theorem~\ref{thm:minors}, after reordering we have
\[
 \nu_\pi(t_i-t_j)=\begin{cases}
 1 & \text{if }1\leq i<j\leq r,\\
 0 & \text{otherwise}.
 \end{cases}
\]
Indeed, the determinant of two restricted forms differs by a unit
from the corresponding factor of $\Delta_Q$; it is divisible by
$\pi$ precisely for pairs meeting at $p$.

Replacing the monomial basis by the Newton polynomials
$1,T-t_1,\ldots,\prod_{i=1}^d(T-t_i)$ gives a matrix with zero last
row and an upper triangular $d\times d$ block
$\begin{pmatrix}A&B\\0&C\end{pmatrix}$. Here $C$ is invertible and
$A=\diag(1,\pi,\ldots,\pi^{r-1})U$, with $U$ upper triangular and
invertible over $V$. Indeed, the $j$th Newton polynomial of degree
$j$ has values divisible by $\pi^j$ on the first $r$ parameters,
and its diagonal entry has valuation $j$ for $0\leq j<r$.
Using $C$ to clear $B$, we obtain the Smith factors
$1,\pi,\ldots,\pi^{r-1}$ and $d-r$ additional units (if $r=d$, only
$A$ occurs). This gives the asserted torsion decomposition.

By Proposition~\ref{prop:torsion}, $\pd_S\U_Q=1$
and $\Delta_Q\U_Q=0$. If $\mathfrak q\in\Ass_S\U_Q$,
then the Auslander--Buchsbaum formula over
$S_{\mathfrak q}$ gives
\[
 \hht\mathfrak q
 =\pd_{S_{\mathfrak q}}(\U_Q)_{\mathfrak q}\leq1.
\]
Since $\Delta_Q\U_Q=0$, we have
$\hht\mathfrak q=1$. Together with the above local
description, this shows that the associated primes of
$\U_Q$ are precisely the $(\lambda_p)$. Its annihilator
is therefore the intersection of the contractions of
its local annihilators. Hence
$\Ann_S\U_Q=\bigcap_p(\lambda_p^{r_p-1})
=(\prod_p\lambda_p^{r_p-1})$.
By Corollary~\ref{cor:linearU}, $e(\U_Q)=c$, since $C_Q$ has finite
length. As $\U_Q$ has projective dimension one and rank zero, its
minimal free presentation has a square relation matrix. At each
$(\lambda_p)$ the valuation of its determinant is
$\length_{S_{(\lambda_p)}}(\U_Q)_{(\lambda_p)}
=\sum_{j=1}^{r_p-1}j=\binom{r_p}{2}$, and at every other height-one
prime it is zero. Thus the zeroth Fitting ideal is $(\Delta_Q)$.
\end{proof}

In particular, if no three lines of $\mathcal A$ are concurrent,
then $\Ann_S\U_Q=(\Delta_Q)$.


\section{Saturation and graded free resolutions}
\label{sec:prolongation}

Since $(\fa_Q)_d=V(2,d)$, we have
\[
 D(Q)=N+1-\dim_k V(2,d)=N+1-\rk A_Q.
\]
Thus Bo Ilic's conjecture \eqref{eq:ilic-original} is equivalent to
$D(Q)=\epsilon_d$ for a general configuration. We first recover the
bounds of Fu and Nie \cite[Theorems~2.3 and~3.1]{FN} using apolarity.

\begin{Proposition}\label{prop:bound}
For any arrangement $\mathcal A$, one has
$\rk A_Q\leq N+1$ and $D(Q)\geq\epsilon_d$.
If no three lines of $\mathcal A$ are concurrent
and $d\geq3$, then $Q\notin I_d$.
Moreover, if $d$ is odd, then
\[
 \rk A_Q\leq
 2\left\lfloor\frac{d(d+1)}4\right\rfloor.
\]
\end{Proposition}

\begin{proof}
The first bound follows from $I_d\subseteq\T(Q)$ and $\dim_k I_d=d$.

Suppose that no three lines of $\mathcal A$ are
concurrent and that $Q=\sum_{i=1}^d c_i\ell_i^d$.
Reducing modulo $\ell_j$ gives
\[
 \sum_{i\ne j}c_i\bar\ell_i^d=0.
\]
Since the images of the $\ell_i$, $i\ne j$,
in $R/(\ell_j)$ are nonzero and pairwise
nonproportional, Remark~\ref{lem:powers} gives
$c_i=0$ for every $i\ne j$. Varying $j$, we obtain
a contradiction.

If $d$ is odd and no three lines of $\mathcal A$
are concurrent, then
$I_d+kQ\subseteq\T(Q)$, so $\rk A_Q\leq N$.
Since $A_Q$ is alternating,
\[
 \rk A_Q\leq 2\left\lfloor\frac N2\right\rfloor
 =2\left\lfloor\frac{d(d+1)}4\right\rfloor.
\]
Since arrangements without triple points form a dense open subset,
lower semicontinuity of rank gives the same bound for every arrangement
of odd degree. The inequality $D(Q)\geq\epsilon_d$ follows.
\end{proof}

To prove the conjecture, it suffices to attain the bound of
Proposition~\ref{prop:bound} over an extension of $k$: the corresponding
minor of $A_Q$ is then a nonzero polynomial over $k$.

\begin{Theorem}[Bo Ilic's conjecture]
\label{thm:ilic}\label{cor:ilic}
Let $Z$ be a set of $d\geq2$ general points in
the projective plane over a field $k$ of
characteristic zero. Then
\[
 \dim_k V(2,d)=\binom{d+1}{2}+1-\epsilon_d.
\]
Equivalently, for the dual arrangement,
\[
 D(Q)=\epsilon_d
 \quad\text{and}\quad
 \rk A_Q=N+1-\epsilon_d.
\]
\end{Theorem}

The proof is given in Section~\ref{sec:ilic}. We first study its
consequences. The results below for arbitrary configurations are
independent of Theorem~\ref{thm:ilic}.

For a general arrangement with $d\geq3$,
Corollary~\ref{cor:locus} and Theorem~\ref{thm:ilic}
give
\[
 \mathcal L_Q=
 \begin{cases}
 \emptyset & \text{if }d\text{ is even},\\
 \{[Q]\} & \text{if }d\equiv3\pmod4,\\
 \text{a projective line containing }[Q]
 & \text{if }d\equiv1\pmod4.
 \end{cases}
\]
For odd $d$, the inclusion of $[Q]$ follows from
Lemma~\ref{lem:restriction} and Proposition~\ref{prop:bound}.
Thus the DIV conjecture holds for a general arrangement of odd
degree precisely when $d\equiv3\pmod4$. In fact, if $\mathcal A$
is essential and $d\equiv1\pmod4$, then
$D(Q)\geq2$ by Proposition~\ref{prop:bound}, whereas
$\dim_k((I,Q)_d/I_d)\leq1$. Hence there exists
$f\in\T(Q)\setminus(I,Q)_d$, and Corollary~\ref{cor:locus}
shows that the DIV conjecture fails for every such arrangement.

The equality $D(Q)=\epsilon_d$ determines the degree-$d$ component
of $C_Q$ up to isomorphism. We study its higher graded components
by apolarity.

Set $T=\T(Q)$ and, for $e\geq0$, let
$P_e=\langle\ell_1^e,\ldots,\ell_d^e\rangle_k$.
For $h\geq0$, the $h$th prolongation of $T$ is
\[
 T^{(h)}=\{F\in R_{d+h}:
 \partial^\alpha F\in T\text{ for every }|\alpha|=h\}.
\]

\begin{Lemma}\label{lem:prolong}
For every $h\geq0$, there is a natural isomorphism
of $k$-vector spaces
\[
 ((C_Q)_{d+h})^*\cong T^{(h)}/P_{d+h}.
\]
Moreover, if $F\in R_{d+1}$ has $F_x,F_y,F_z\in P_d$, then
$F\in P_{d+1}$.
\end{Lemma}

\begin{proof}
Since $(\fa_Q)_d=T^\perp$, we have
$(\fa_Q)_{d+h}=S_hT^\perp$.
For $F\in R_{d+h}$, $g\in S_d$ and $|\alpha|=h$,
one has
\[
 \pair{F}{\ab^\alpha g}_{d+h}
 =\frac{d!}{(d+h)!}\pair{\partial^\alpha F}{g}_d.
\]
Thus $((\fa_Q)_{d+h})^\perp=T^{(h)}$.
Since $J_{d+h}=(I_Z)_{d+h}$, the evaluation property
of the apolar pairing gives
$(J_{d+h})^\perp=P_{d+h}$.
Dualizing the degree-$(d+h)$ component of
$0\to\fa_Q\to J\to C_Q\to0$ gives the isomorphism.

For the last assertion, write
$(F_x,F_y,F_z)=\sum_i\ell_i^d(c_i,e_i,h_i)$ with $c_i,e_i,h_i\in k$.
Equality of mixed partial derivatives and the independence of the
$\ell_i^{d-1}$ (Remark~\ref{lem:powers}) give
$(c_i,e_i,h_i)=\lambda_i\bb_i$ for some $\lambda_i\in k$.
By Euler's formula, $(d+1)F=\sum_i\lambda_i\ell_i^{d+1}$.
\end{proof}

\begin{Lemma}\label{lem:twodirections}
Suppose that $d\geq3$ and no three lines of
$\mathcal A$ are concurrent.
For every nonzero class $[f]\in T/P_d$, the map
\[
 \delta\longmapsto[\delta(f)]\in R_{d-1}/P_{d-1},
\]
defined on the space of constant-coefficient derivations, has rank
at least two.
\end{Lemma}

\begin{proof}
Since no three points of $Z$ are collinear, each point is separated
from the others by a product of $\lceil(d-1)/2\rceil\leq d-2$
linear forms (pair the remaining points and use the lines joining
each pair, together with a line through the unpaired point if needed). Hence the $\ell_i^{d-2}$ are linearly independent by
the evaluation property of the apolar pairing.

If the rank is at most one, a linear change of coordinates gives
$f_x=\sum_i c_i\ell_i^{d-1}$ and $f_y=\sum_i e_i\ell_i^{d-1}$,
with $c_i,e_i\in k$.
Since $f_{xy}=f_{yx}$, the above independence gives
\[
 c_ib_{i2}=e_ib_{i1}
 \quad\text{for every }i.
\]
For $\ell_i$ not proportional to $z$, we have
$(c_i,e_i)=d\lambda_i(b_{i1},b_{i2})$ for some $\lambda_i\in k$.
Subtracting the corresponding combination of the $\ell_i^d$, we may
assume $f_x=f_y=0$ if no $\ell_i$ is proportional to $z$, and
$f_x,f_y\in kz^{d-1}$ otherwise.

In the former case, $f=cz^d$ with $c\ne0$.
But $B_Q(z^d)=G_Q((0,0,1),\ab)\ne0$,
contrary to $f\in T$.

In the latter case, modulo $P_d$, we may assume
that $f=z^{d-1}(\alpha x+\beta y)$, where
$(\alpha,\beta)\ne(0,0)$. Then
\[
 dB_Q(f)=
 \left.\frac{\partial}{\partial t}
 G_Q((t\alpha,t\beta,1),\ab)\right|_{t=0}.
\]
Exactly one factor of $G_Q$ vanishes at
$\uu=(0,0,1)$, and its derivative in the indicated
direction is nonzero. Hence $B_Q(f)\ne0$,
again a contradiction.
\end{proof}

\begin{Proposition}\label{prop:deriv}
For a general arrangement of odd degree $d\geq3$,
the partial derivatives $Q_x,Q_y,Q_z$ are linearly
independent modulo $P_{d-1}$.
\end{Proposition}

\begin{proof}
Suppose that
$\delta(Q)=\sum_{i=1}^d c_i\ell_i^{d-1}$,
where $\delta$ is a constant-coefficient derivation and $c_i\in k$.
Set $Q_j=Q/\ell_j$. Reducing modulo $\ell_j$ gives
\[
 \delta(\ell_j)\bar Q_j
 =\sum_{i\ne j}c_i\bar\ell_i^{d-1}.
\]
Since $\bar\ell_i$ divides $\bar Q_j$ for $i\ne j$,
by \eqref{eq:binary-eval} we obtain
\[
 \delta(\ell_j)[\bar Q_j,\bar Q_j]_{d-1}=0.
\]

Write $d=2m+1$.
For each $j$, the nonvanishing of
$[\bar Q_j,\bar Q_j]_{d-1}$ is an open condition.
This open set is nonempty: choosing $\ell_j=z$
and the remaining forms $x+c_i z,y+e_i z$,
$1\leq i\leq m$, with distinct $c_i$ and distinct
$e_i$, we have $\bar Q_j=x^my^m$ and
\[
 [x^my^m,x^my^m]_{2m}
 =\frac{(-1)^m}{\binom{2m}{m}}\ne0.
\]
Thus, for a general arrangement,
$\delta(\ell_j)=0$ for every $j$.
Since a general arrangement with $d\geq3$ is
essential, we obtain $\delta=0$.
\end{proof}

The following theorem proves Cho's conjecture
\cite[Conjecture~5.1.4]{Cho} on the saturation degree
of the cone ideal by determining the graded structure
of $C_Q$ for a general configuration.

\begin{Theorem}\label{thm:cho}
Suppose that no three lines of $\mathcal A$ are
concurrent. If $D(Q)\leq1$, then $\fm C_Q=0$.
If $D(Q)=2$ and there exists a class in $T/P_d$
whose first partial derivatives are linearly
independent modulo $P_{d-1}$, then the same
conclusion holds.

Consequently, for a general set $Z$ of $d\geq2$
points in the plane, we have
\[
 C_Q\cong k(-d)^{\epsilon_d}
\]
and
\[
 \operatorname{satdeg}(\fa_Q)=
 \begin{cases}
 d & \text{if }d\text{ is even},\\
 d+1 & \text{if }d\text{ is odd}.
 \end{cases}
\]
Here $\operatorname{satdeg}(\fa_Q)$ denotes the
least integer $e$ such that
$(\fa_Q)_j=(\fa_Q^{\sat})_j$ for every $j\geq e$.
\end{Theorem}

\begin{proof}
If $d=2$, we may assume that $Q=xy$, in which case
\eqref{eq:G} gives
$\fa_Q=(a_2,a_3)(a_1,a_3)=J$.
The case $D(Q)=0$ is immediate since $C_Q$ is generated in degree $d$.
Thus assume $d\geq3$ and $0<D(Q)\leq2$.

For $F\in T^{(1)}$, consider the map
\[
 \theta_F:\delta\longmapsto[\delta(F)]\in T/P_d,
\]
where $\delta$ varies over the constant-coefficient derivations.
For $\delta\in\ker\theta_F$ and any such derivation $\eta$, we have
\[
 \delta(\eta(F))=\eta(\delta(F))\in P_{d-1}.
\]
Thus every element of $\ker\theta_F$ annihilates
every class in $\im\theta_F$ modulo $P_{d-1}$.

If $\rk\theta_F=1$, choose a nonzero class
$[f]\in\im\theta_F$.
Since $\dim_k\ker\theta_F=2$, the map
$\delta\mapsto[\delta(f)]$ has rank at most one,
contrary to Lemma~\ref{lem:twodirections}.
If $\rk\theta_F=2$, then $D(Q)=2$ and $\theta_F$
is surjective. Thus every class in $T/P_d$ is
annihilated modulo $P_{d-1}$ by a nonzero derivation
in $\ker\theta_F$, contrary to the assumption.
Hence $\theta_F=0$.

By Lemma~\ref{lem:prolong}, $\theta_F=0$ implies $F\in P_{d+1}$.
Thus $T^{(1)}=P_{d+1}$, so $(C_Q)_{d+1}=0$ and $\fm C_Q=0$.

For general $Z$, Theorem~\ref{thm:ilic} gives $D(Q)=\epsilon_d$.
If $d$ is odd, the class of $Q$ is nonzero in $T/P_d$ by
Proposition~\ref{prop:bound}, and its derivatives satisfy the
required independence by Proposition~\ref{prop:deriv}. Hence in all cases
$\fm C_Q=0$, and $C_Q\cong k(-d)^{\epsilon_d}$.

Finally, by Theorem~\ref{thm:ideal},
$\fa_Q^{\sat}=I_Z$ and $J=(I_Z)_{\geq d}$.
Since $(I_Z)_{d-1}\ne0$ and $\fa_Q$ is generated
in degree $d$, we have
$\operatorname{satdeg}(\fa_Q)\geq d$.
The asserted values follow from the description
of $C_Q$.
\end{proof}

In particular, $\fa_Q=J=(I_Z)_{\geq d}$ for a general configuration
of even cardinality.

We next consider the Hilbert function of $C_Q$ for arbitrary configurations.

\begin{Proposition}\label{prop:linear-mult}
Let $\lambda\in S_1$ be a linear form not vanishing
at any point of $Z$. Then the multiplication map
\[
 (I_Z/\fa_Q)_e\stackrel{\cdot\lambda}{\longrightarrow}
 (I_Z/\fa_Q)_{e+1}
\]
is surjective for every $e\geq d-1$.
In particular, the Hilbert function of $C_Q$
is nonincreasing from degree $d$ on.
\end{Proposition}

\begin{proof}
After a linear change of coordinates, we may assume
that $\lambda=a_3$. We have
\[
 G_Q((u_1,u_2,0),(a_1,a_2,0))
 =\gamma(u_2a_1-u_1a_2)^d,
\]
where $\gamma=\prod_i b_{i3}\ne0$.
Since the coefficients of this polynomial with
respect to $u_1,u_2$ span $k[a_1,a_2]_d$, we have
$(S/(\fa_Q,\lambda))_j=0$ for every $j\geq d$.

For $e\geq d-1$ and $f\in(I_Z)_{e+1}$, write
$f=g+\lambda h$, where $g\in(\fa_Q)_{e+1}$
and $h\in S_e$. Since $\fa_Q\subseteq I_Z$
and $I_Z:\lambda=I_Z$, we have $h\in(I_Z)_e$.
This proves the surjectivity.

The last assertion follows from
$J=(I_Z)_{\geq d}$.
\end{proof}

We now determine the graded free resolutions of $\fa_Q$ and $\U_Q$
(see \cite[Example~5.1.2]{Cho} for computational examples).

\begin{Proposition}\label{prop:Jres}
The minimal graded free resolution of $J$ is
\[
 0\longrightarrow S(-d-2)^c
 \longrightarrow S(-d-1)^{d^2}
 \longrightarrow S(-d)^{N+1}
 \longrightarrow J\longrightarrow0.
\]
If $C_Q\ne0$ and $s=\max\{j:(C_Q)_{d+j}\ne0\}$,
then
\[
 \depth\fa_Q=1,\quad \pd_S\fa_Q=2,\quad
 \reg\fa_Q=d+s+1,\quad \reg\U_Q=s+2.
\]
If $C_Q=0$, then $\reg\fa_Q=d$ and $\reg\U_Q=1$.
\end{Proposition}

\begin{proof}
By the Hilbert function of $J$ computed in the
proof of Corollary~\ref{cor:linearU}, we have
\[
 \HS_J(t)=
 \frac{(N+1)t^d-d^2t^{d+1}+ct^{d+2}}{(1-t)^3}.
\]
Since $J$ has a linear resolution by
Theorem~\ref{thm:ideal}, the asserted resolution
follows.

Suppose that $C_Q\ne0$ and set $A=\fa_Q(d)$.
The exact sequence
\[
 0\longrightarrow A\longrightarrow J(d)
 \longrightarrow C_Q(d)\longrightarrow0
\]
induces an injection $C_Q(d)\to H^1_{\fm}(A)$,
since $J(d)$ is torsion-free.
Thus $\depth A=1$ and $\pd_S A=2$.
Moreover,
\[
 s+1\leq\reg A
 \leq\max\{\reg J(d),\reg C_Q(d)+1\}=s+1.
\]
Hence $\reg\fa_Q=d+s+1$.
By Proposition~\ref{prop:torsion}, we have an
exact sequence
\[
 0\longrightarrow\U_Q\longrightarrow M_Q
 \longrightarrow A\longrightarrow0.
\]
Since $\reg M_Q=0$ and $\reg A>0$, we obtain
$\reg\U_Q=\reg A+1=s+2$.

If $C_Q=0$, then $\fa_Q=J$ and the assertions
follow from Theorem~\ref{thm:ideal} and
Corollary~\ref{cor:linearU}.
\end{proof}

Since $\fa_Q^{\sat}=I_Z$, $J=(I_Z)_{\geq d}$ and
$(I_Z)_{d-1}\ne0$, the preceding proposition gives
\[
 \reg\fa_Q=\operatorname{satdeg}(\fa_Q)=\reg\U_Q+d-1.
\]

To determine the graded Betti numbers of $\fa_Q$
and $\U_Q$, set
\[
 \begin{aligned}
 q_Q&=\dim_k(\partial_xT+\partial_yT+\partial_zT)-d,\\
 e_Q&=\dim_k\{h\in R_{d-1}:R_1h\subseteq T\}.
 \end{aligned}
\]
Since the derivatives of the elements of $P_d$
span $P_{d-1}$ and $\dim_kP_{d-1}=d$, we have
$0\leq q_Q\leq\min\{3D(Q),c\}$.

\begin{Theorem}\label{thm:betti}
For every arrangement $\mathcal A$, one has
\[
 \beta_{2,d+2}(\fa_Q)=c-q_Q
 \quad\text{and}\quad
 \beta_{1,1}(\U_Q)=e_Q.
\]
Suppose further that $(C_Q)_{d+1}=0$, and set
$D=D(Q)$, $q=q_Q$ and $e=e_Q$.
Then $\fa_Q$ has the minimal graded free resolution
\[
0\longrightarrow
\begin{array}{c}
 S(-d-2)^{c-q}\\
 \oplus\\
 S(-d-3)^D
\end{array}
\longrightarrow
\begin{array}{c}
 S(-d-1)^{d^2-3D}\\
 \oplus\\
 S(-d-2)^{3D-q}
\end{array}
\longrightarrow
 S(-d)^{N+1-D}
\longrightarrow\fa_Q\longrightarrow0.
\]
Moreover, the minimal graded free resolution of
$\U_Q$ is
\[
0\longrightarrow
\begin{array}{c}
 S(-1)^e\\
 \oplus\\
 S(-2)^{c-q}\\
 \oplus\\
 S(-3)^D
\end{array}
\longrightarrow
\begin{array}{c}
 S^D\\
 \oplus\\
 S(-1)^{c-3D+e}\\
 \oplus\\
 S(-2)^{3D-q}
\end{array}
\longrightarrow\U_Q\longrightarrow0.
\]
\end{Theorem}

\begin{proof}
By the description of the top Koszul homology,
\[
 \beta_{2,d+2}(\fa_Q)
 =\dim_k\Soc(S/\fa_Q)_{d-1}.
\]
Since $\fa_Q$ is generated in degree $d$,
\[
 \Soc(S/\fa_Q)_{d-1}
 =\{h\in S_{d-1}:S_1h\subseteq T^\perp\}.
\]
By the identity
\[
 \pair{f}{a_i h}_d
 =\frac1d\pair{\partial_{x_i}f}{h}_{d-1},
\]
where $(x_1,x_2,x_3)=(x,y,z)$, this space is
$(\partial_xT+\partial_yT+\partial_zT)^\perp$.
Hence $\beta_{2,d+2}(\fa_Q)=c-q_Q$.

Since $\U_Q$ has no nonzero components in negative
degrees, $\beta_{1,1}(\U_Q)$ is the dimension of
the kernel of
\[
 S_1\otimes_k(\U_Q)_0\longrightarrow(\U_Q)_1.
\]
Using $(\U_Q)_0\cong T/P_d$ and the presentation
of $M_Q$, this kernel consists of the triples
$([f_1],[f_2],[f_3])$ such that
\[
 \sum_{i=1}^3a_if_i=Lh\quad\bmod P_d\otimes_k S
\]
for some $h\in R_{d-1}$.
Comparing coefficients gives $[f_i]=[x_ih]$,
and hence $R_1h\subseteq T$.
Conversely, every such $h$ gives an element of
the kernel. Since $\Phi_Q$ is injective, $h$
is uniquely determined. Thus
$\beta_{1,1}(\U_Q)=e_Q$.

Now suppose that $(C_Q)_{d+1}=0$.
Since $C_Q$ is generated in degree $d$, we have
$C_Q\cong k(-d)^D$.
Applying $\Tor^S(-,k)$ to
\[
 0\longrightarrow\fa_Q\longrightarrow J
 \longrightarrow k(-d)^D\longrightarrow0
\]
and using Proposition~\ref{prop:Jres}, we obtain
\[
 \beta_{0,d}(\fa_Q)=N+1-D
 \quad\text{and}\quad
 \beta_{2,d+3}(\fa_Q)=D.
\]
Since $\fa_Q$ is generated in degree $d$, the
degree-$(d+1)$ component of the long exact sequence is
\[
 0\longrightarrow\Tor_1^S(\fa_Q,k)_{d+1}
 \longrightarrow k^{d^2}\longrightarrow k^{3D}
 \longrightarrow0.
\]
Thus $\beta_{1,d+1}(\fa_Q)=d^2-3D$.In degree $d+2$, the same sequence gives
\[
 0\longrightarrow\Tor_2^S(\fa_Q,k)_{d+2}
 \longrightarrow k^c\longrightarrow k^{3D}
 \longrightarrow\Tor_1^S(\fa_Q,k)_{d+2}
 \longrightarrow0.
\]
Since $\beta_{2,d+2}(\fa_Q)=c-q$, we obtain
$\beta_{1,d+2}(\fa_Q)=3D-q$.
By Proposition~\ref{prop:Jres}, $\reg\fa_Q\leq d+1$.
Hence all other graded Betti numbers vanish.

Applying $\Tor^S(-,k)$ to the exact sequence
in Proposition~\ref{prop:torsion}, we obtain
\[
 \Tor_1^S(\U_Q,k)_j
 \cong\Tor_2^S(\fa_Q(d),k)_j
 \quad\text{for }j\ne1,
\]
since $\pd_S M_Q=1$ and $\Tor_1^S(M_Q,k)$ is
concentrated in degree one.
Together with $\beta_{1,1}(\U_Q)=e$, this
determines the first graded Betti numbers of $\U_Q$.

By Corollary~\ref{cor:linearU},
\[
 \HS_{\U_Q}(t)=\frac{ct}{(1-t)^2}+D
 =\frac{D+(c-3D)t+(3D-c)t^2-Dt^3}{(1-t)^3}.
\]
Since $\pd_S\U_Q=1$, the remaining graded Betti
numbers follow from the Hilbert numerator.
\end{proof}

\begin{Proposition}\label{prop:small-e}
Suppose that no three lines of $\mathcal A$ are
concurrent. If $D(Q)\leq1$, then $e_Q=0$.
\end{Proposition}

\begin{proof}
We first show that $\sum_{i=1}^d\ell_i^dR_1$
is a direct sum.
Squaring a separating product of $\lceil(d-1)/2\rceil$ linear forms
(each avoiding $[\bb_i]$) and increasing the degree with a power
of a linear form not vanishing at $[\bb_i]$, we obtain $g_i\in S_d$
vanishing to order at least two at all other points of $Z$, with
$g_i(\bb_i)\ne0$.

Suppose that $\sum_i v_i\ell_i^d=0$, where
$v_i\in R_1$ has coefficient vector $\mathbf v_i$.
For every $\lambda\in S_1$, the apolar pairing gives
\[
 0=\pair{\sum_jv_j\ell_j^d}{g_i\lambda}_{d+1}
 =\frac1{d+1}\partial_{\mathbf v_i}
 (g_i\lambda)(\bb_i).
\]
Taking $\lambda$ vanishing at $\bb_i$, we obtain
$\lambda(\mathbf v_i)=0$.
Thus $\mathbf v_i$ is proportional to $\bb_i$,
and taking $\lambda(\bb_i)\ne0$, Euler's formula
gives $\mathbf v_i=0$.

Now let $h\in R_{d-1}$ with $R_1h\subseteq T$.
Since $\dim_k(T/P_d)\leq1$, there exist linearly
independent forms $u,v\in R_1$ such that
\[
 uh=\sum_i c_i\ell_i^d
 \quad\text{and}\quad
 vh=\sum_i e_i\ell_i^d.
\]
Hence $\sum_i(c_iv-e_iu)\ell_i^d=0$.
By the direct sum assertion, $c_iv=e_iu$ for every
$i$, and therefore $c_i=e_i=0$.
Thus $h=0$.
\end{proof}

We now determine $q_Q$ and $e_Q$ for general
configurations using the cyclic configurations
studied in Subsection~\ref{sec:cyclic}.

\begin{Proposition}\label{prop:genericqe}
For a general configuration of $d\geq2$ points,
one has
\[
 q_Q=3D(Q)\quad\text{and}\quad e_Q=0.
\]
\end{Proposition}

\begin{proof}
If $d$ is even, then $D(Q)=0$ for a general
configuration by Corollary~\ref{even:thm:even}.
Thus $T=P_d$, which gives $q_Q=0$.
Since $(\U_Q)_0=0$, Theorem~\ref{thm:betti}
also gives $e_Q=0$.

Suppose that $d=2m+1$. Extending $k$ if necessary,
consider
\[
 Q_d=\prod_{\zeta^d=1}(x+\zeta y+\zeta^2z).
\]
For this configuration, with $P_n$ denoting its space of $n$th powers,
Corollary~\ref{even:cor:cyclic-kernel} gives
\[
 \T(Q_d)=P_d\oplus E,\qquad
 E=\langle x^iy^{d-2i}z^i:1\leq i\leq m\rangle_k.
\]
Give $x,y,z$ weights $0,1,2$, respectively, taken modulo $d$.
For $n=d-1,d$ and $0\leq r<d$, the component of
$P_n$ of weight $r$ modulo $d$ is generated by
\[
 w_{n,r}=\frac1d\sum_{\zeta^d=1}
 \zeta^{-r}(x+\zeta y+\zeta^2z)^n.
\]
This polynomial contains precisely the degree-$n$
monomials of weight $r$ modulo $d$, each with
nonzero coefficient.
The spaces $\partial_xE$, $\partial_yE$ and
$\partial_zE$ have distinct weights $0$, $d-1$
and $d-2$ modulo $d$, respectively, and each has
dimension $m$.
The coefficients of $x^{d-1},y^{d-1},z^{d-1}$ vanish on the respective
derivative spaces but not on $w_{d-1,0},w_{d-1,d-1},w_{d-1,d-2}$.
Hence $P_{d-1}+\partial_xE+\partial_yE+\partial_zE$ is a direct sum,
and $q_{Q_d}=3m=3D(Q_d)$.

To show that $e_{Q_d}=0$, let $h\in R_{d-1}$
with $R_1h\subseteq\T(Q_d)$.
By the weight decomposition, we may assume that
$h$ has weight $r$ modulo $d$.
If $r\ne0$, then $xh\in kw_{d,r}$.
Since $w_{d,r}$ contains $y^{d-r}z^r$ with nonzero
coefficient, it is not divisible by $x$.
Hence $h=0$.
If $r=0$, then $yh\in kw_{d,1}$.
Since $d$ is odd, there is an integer $j$ with
$0\leq j\leq d$ and $2j\equiv1\pmod d$.
Thus $w_{d,1}$ contains $x^{d-j}z^j$ with nonzero
coefficient, and again $h=0$.

Finally, consider the linear system
\[
 \begin{cases}
 B_Q(f_1)=B_Q(f_2)=B_Q(f_3)=0,\\
 \partial_xf_1+\partial_yf_2+\partial_zf_3
 =\displaystyle\sum_{i=1}^d c_i\ell_i^{d-1},
 \end{cases}
\]
where $f_1,f_2,f_3\in R_d$ and $c_i\in k$.
Since $\ell_1^{d-1},\ldots,\ell_d^{d-1}$ are
linearly independent, its solution space has
dimension
\[
 3d+3D(Q)-q_Q\geq3d,
\]
with equality for the cyclic configuration.
By upper semicontinuity of the dimension of the
solution space, $q_Q=3D(Q)$ for a general
configuration.

Similarly, $e_Q$ is the dimension of the solution
space of
\[
 B_Q(xh)=B_Q(yh)=B_Q(zh)=0,\qquad h\in R_{d-1}.
\]
Since this space is zero for the cyclic
configuration, $e_Q=0$ for a general configuration.
The two assertions hold simultaneously on a
nonempty open subset of the parameter space.
\end{proof}

\begin{Remark}\label{rem:genericqe-cho}
For an arbitrary configuration, the equality
$q_Q=3D(Q)$ implies $\fm C_Q=0$.
Indeed, this equality means that the map
\[
 (T/P_d)^3\longrightarrow R_{d-1}/P_{d-1},
 \qquad
 ([f],[g],[h])\longmapsto[f_x+g_y+h_z]
\]
is injective.
For $F\in T^{(1)}$, the equality $(F_y)_x-(F_x)_y=0$ gives
$F_x,F_y\in P_d$ by injectivity, and similarly $F_z\in P_d$.
By Lemma~\ref{lem:prolong}, $F\in P_{d+1}$, so $(C_Q)_{d+1}=0$
and $\fm C_Q=0$.

Consequently, Proposition~\ref{prop:genericqe}
gives another proof of the vanishing of $\fm C_Q$
for general configurations, independently of the
generic rank formula in odd degree.
\end{Remark}

Combining the preceding results, we obtain the
minimal graded free resolutions of $\fa_Q$ and
$\U_Q$ for general configurations.

\begin{Corollary}\label{cor:genericreg}
For a general configuration, the minimal graded
free resolution of $\fa_Q$ is
\[
 0\longrightarrow
 S(-d-2)^{c-3\epsilon_d}\oplus S(-d-3)^{\epsilon_d}
 \longrightarrow S(-d-1)^{d^2-3\epsilon_d}
 \longrightarrow S(-d)^{N+1-\epsilon_d}
 \longrightarrow\fa_Q\longrightarrow0.
\]
Moreover, the minimal graded free resolution of
$\U_Q$ is
\[
 0\longrightarrow
 S(-2)^{c-3\epsilon_d}\oplus S(-3)^{\epsilon_d}
 \longrightarrow
 S^{\epsilon_d}\oplus S(-1)^{c-3\epsilon_d}
 \longrightarrow\U_Q\longrightarrow0.
\]
In particular,
\[
 \HS_{\U_Q}(t)=\frac{ct}{(1-t)^2}+\epsilon_d.
\]
Furthermore,
\[
 \reg\fa_Q=
 \begin{cases}
 d&\text{if }d\text{ is even},\\
 d+1&\text{if }d\text{ is odd},
 \end{cases}
 \qquad
 \reg\U_Q=
 \begin{cases}
 1&\text{if }d\text{ is even},\\
 2&\text{if }d\text{ is odd}.
 \end{cases}
\]
\end{Corollary}

\begin{proof}
By Theorem~\ref{thm:cho} and Proposition~\ref{prop:genericqe},
$C_Q\cong k(-d)^{\epsilon_d}$, $q_Q=3\epsilon_d$ and $e_Q=0$.
The assertions follow from Theorem~\ref{thm:betti},
Corollary~\ref{cor:linearU} and Proposition~\ref{prop:Jres}.
\end{proof}

In particular, for a general configuration,
the first syzygy module of $\fa_Q$ is generated
in degree $d+1$, even though $\fa_Q$ does not
have a linear resolution in odd degree.


\section{Special configurations}\label{sec:exceptions}

The generic rank formula may fail even when no three
points of $Z$ are collinear. In this section, we study
$\T(Q)/I_d$ and the graded structure of $C_Q$ for
special configurations, with particular attention
to pencils with a transversal.

\subsection{Pencils with a transversal}
\label{sec:pencils}\label{sec:quintic}
\label{sec:pencil-sat}\label{sec:cyclicpencils}\label{sec:phaseB}

Let $\mathcal A$ consist of a pencil of $d-1$ lines
and a transversal, where $d\geq3$. Set $B=k[x,y]$.
After a linear change of coordinates, we may write
\[
 Q=zP,\qquad
 I=(\ell_1^d,\ldots,\ell_{d-1}^d,z^d),
\]
where $P=\ell_1\cdots\ell_{d-1}$ is squarefree in $B$.
Set $W=\langle\ell_1^d,\ldots,\ell_{d-1}^d\rangle_k$
and adopt the convention $B_j=R_j=0$ for $j<0$.

For $v=\alpha x+\beta y\in B_1$, set
$\delta_v=\alpha\partial_y-\beta\partial_x$.
For $H\in B_{r-1}$ and $G\in B_r$, where $r\geq1$,
we have
\begin{equation}\label{eq:penciladjoint}
 [vH,G]_r=\frac1r[H,\delta_v(G)]_{r-1}.
\end{equation}
Indeed, it suffices to consider $H=w^{r-1}$,
where $w=px+qy$. By \eqref{eq:binary-eval},
\[
 \begin{aligned}
 r[vw^{r-1},G]_r
 &=\left.\frac{d}{dt}[(w+tv)^r,G]_r\right|_{t=0}\\
 &=\delta_v(G)(-q,p)\\
 &=[w^{r-1},\delta_v(G)]_{r-1}.
 \end{aligned}
\]
Iterating \eqref{eq:penciladjoint} gives
\[
 [v^sH,G]_d
 =\frac{(d-s)!}{d!}[H,\delta_v^s(G)]_{d-s}
\]
for $H\in B_{d-s}$, $G\in B_d$ and $0\leq s\leq d$.

For $0\leq s\leq d$, set
\[
 E_s(P)=\{H\in B_{d-s}:
 [H,v\delta_v^s(P)]_{d-s}=0
 \text{ for every }v\in B_1\}.
\]

For an invertible binary substitution $g$,
the evaluation property of the binary pairing gives
\[
 [F\circ g,G\circ g]_h
 =(\det g)^h[F,G]_h.
\]
Moreover, by the chain rule,
\[
 \delta_{v\circ g}(P\circ g)
 =(\det g)(\delta_v(P))\circ g.
\]
Thus $E_s(P)$ is covariant under binary linear changes
of coordinates and commutes with extension of scalars.

\begin{Theorem}\label{thm:pencil}
With the above notation, one has
\[
 \T(Q)=\bigoplus_{s=0}^d z^sE_s(P),
 \qquad E_0(P)=W,\quad E_d(P)=k.
\]
In particular,
\[
 D(Q)=\sum_{s=1}^{d-1}\dim_k E_s(P).
\]
Moreover,
\[
 \dim_k E_s(P)\geq\max\{0,d-2s-1\},
\]
with $\dim_k E_1(P)=d-3$ if $d\geq4$. Consequently,
\begin{equation}\label{eq:pencilbound}
 D(Q)\geq
 \begin{cases}
 (m-1)^2 & \text{if }d=2m,\\
 m(m-1) & \text{if }d=2m+1.
 \end{cases}
\end{equation}
If $d\geq4$, there exists $f\in R_d\setminus I_d$
such that $R/(I,f)$ fails the WLP.
If $d$ is odd, then $P\in E_1(P)$.
Moreover, if $d\geq5$ is odd, then $f$ can be
chosen outside $(I,Q)_d$.
\end{Theorem}

\begin{proof}
Write $f=\sum_{s=0}^d z^sH_s$, where
$H_s\in B_{d-s}$. Restricting to the line
$z=v$, where $v=\alpha x+\beta y$, and using
Lemma~\ref{lem:restriction}, we see that $f\in\T(Q)$
if and only if
\[
 \sum_{s=0}^d[v^sH_s,vP]_d=0
\]
identically in $\alpha,\beta$. Since the summands are
homogeneous of distinct degrees in $\alpha,\beta$,
each must vanish identically. By
\eqref{eq:penciladjoint} and $\delta_v(v)=0$,
\[
 [v^sH_s,vP]_d
 =\frac{(d-s)!}{d!}[H_s,v\delta_v^s(P)]_{d-s}.
\]
This proves the direct sum decomposition.

By \eqref{eq:binary-orthogonal},
$E_0(P)=(PB_1)^\perp=W$, and $E_d(P)=k$ since
$\delta_v^d(P)=0$. As $I_d=W\oplus kz^d$, the formula
for $D(Q)$ follows.

The expression $[H,v\delta_v^s(P)]_{d-s}$ is homogeneous
of degree $s+1$ in $\alpha,\beta$, giving at most $s+2$ linear
conditions on $H$. This proves the lower bound.

Suppose that $d\geq4$. Since
\[
 v\delta_v(P)=\alpha^2xP_y
 +\alpha\beta(yP_y-xP_x)-\beta^2yP_x,
\]
it suffices to show that $xP_y$, $yP_y-xP_x$
and $yP_x$ are linearly independent over $k$.
A relation among these forms gives $\delta(P)=0$,
where
\[
 \delta=ax\partial_y+
 b(y\partial_y-x\partial_x)+cy\partial_x
\]
for some $a,b,c\in k$.
Reducing modulo $\ell_i$ gives
$\ell_i\mid\delta(\ell_i)$, since $P$ is squarefree.
Thus the linear map $\delta|_{B_1}$ has at least
three distinct eigenlines and hence is scalar.
Since its trace is zero, we obtain $\delta=0$.
Therefore $\dim_k E_1(P)=d-3$.

Summing the lower bounds for $\dim_k E_s(P)$
gives \eqref{eq:pencilbound}.
In particular, $D(Q)>0$ if $d\geq4$, and the
assertion on the WLP follows from
Proposition~\ref{prop:WLP}.

If $d$ is odd, then $Q=zP\in\T(Q)$, so
$P\in E_1(P)$. Since $I_d=W\oplus kz^d$,
we have $Q\notin I_d$.
If $d\geq5$ is odd, then $D(Q)\geq2$ by
\eqref{eq:pencilbound}, and hence $f$ can be
chosen outside $(I,Q)_d$.
\end{proof}

We next determine $\T(Q)$ for a cyclic pencil.
Assume that $d\geq5$ and that $k$ contains the
$(d-1)$st roots of unity, extending $k$ if necessary.
Let
\[
 I=(z^d,(x+\zeta y)^d:\zeta^{d-1}=1),
 \qquad Q=z\prod_{\zeta^{d-1}=1}(x+\zeta y).
\]

\begin{Theorem}\label{thm:cyclicpencil}
For the cyclic pencil above, one has
\[
 \T(Q)=I_d\oplus kz(x^{d-1}-y^{d-1})
             \oplus zx^2y^2R_{d-5}.
\]
In particular,
\[
 D(Q)=1+\binom{d-3}{2}.
\]
If $d$ is odd, then the second summand is $kQ$.
In this case, for $f\in R_d\setminus(I,Q)_d$,
the algebra $R/(I,f)$ fails the WLP if and only if
\[
 f\in I_d\oplus kQ\oplus zx^2y^2R_{d-5}.
\]
\end{Theorem}

\begin{proof}
For $F=\sum_{j=0}^d F_jx^{d-j}y^j\in B_d$,
set
\[
 \lambda(F)=\frac{F_{d-1}}d-F_0,\qquad
 \mu(F)=F_d-\frac{F_1}d.
\]
Since the powers $(x+\zeta y)^d$ satisfy
$\lambda(F)=\mu(F)=0$ and $\dim_k W=d-1$,
we have $W=\ker\lambda\cap\ker\mu$.

For a general $v=\alpha x+\beta y$, \eqref{eq:binary-orthogonal}
gives $(kvP)^\perp=W+kv^d$. As
\[
 (\lambda(v^d),\mu(v^d))
 =(\beta^{d-1}-\alpha^{d-1})(\alpha,\beta),
\]
it follows that
\[
 [F,vP]_d=0
 \quad\Longleftrightarrow\quad
 \alpha\mu(F)-\beta\lambda(F)=0.
\]
Hence, by the proof of Theorem~\ref{thm:pencil} and
polynomiality, $H_s\in E_s(P)$ if and only if
$\alpha\mu(v^sH_s)-\beta\lambda(v^sH_s)=0$ identically.

For $1\leq s\leq d-1$, set $h=d-s$ and write
$H_s=\sum_{j=0}^h q_jx^{h-j}y^j$.
Expanding the preceding identity gives
\[
 h\alpha^s\beta q_0+h\alpha\beta^s q_h
 -\alpha^{s+1}q_1-\beta^{s+1}q_{h-1}=0.
\]
If $s=1$, comparison of coefficients gives
$q_1=q_{h-1}=0$ and $q_h=-q_0$. Thus
\[
 E_1(P)=k(x^{d-1}-y^{d-1})
          \oplus x^2y^2B_{d-5}.
\]
If $2\leq s\leq d-1$, the four monomials in
$\alpha,\beta$ are distinct, so
$q_0=q_1=q_{h-1}=q_h=0$. Hence
\[
 E_s(P)=x^2y^2B_{d-s-4}.
\]
Summing the spaces $z^sE_s(P)$ gives the decomposition
and the formula for $D(Q)$.

If $d$ is odd, then $P=x^{d-1}-y^{d-1}$.
The last assertion follows from
Proposition~\ref{prop:WLP}.
\end{proof}

We now consider pencils of four lines with a transversal.
For a binary form $P$, write $H_P=P_{xx}P_{yy}-P_{xy}^2$.
For a quartic $P=\sum_{i=0}^4p_ix^{4-i}y^i$, set
\[
 \mathcal I(P)=12p_0p_4-3p_1p_3+p_2^2=6[P,P]_4.
\]

\begin{Theorem}\label{thm:quinticpencil}
With the above notation, suppose that $d=5$.
Then
\[
 \T(Q)=
 \begin{cases}
 I_5\oplus z\langle P,H_P\rangle_k,
 &\text{if }\mathcal I(P)\ne0,\\[3pt]
 I_5\oplus z\langle P,H_P\rangle_k
 \oplus z^2\langle(H_P)_x,(H_P)_y\rangle_k,
 &\text{if }\mathcal I(P)=0.
 \end{cases}
\]
In particular,
\[
 D(Q)=
 \begin{cases}
 2 &\text{if }\mathcal I(P)\ne0,\\
 4 &\text{if }\mathcal I(P)=0.
 \end{cases}
\]
The latter case occurs precisely when the four
directions of the pencil have equianharmonic
cross-ratio.
\end{Theorem}

\begin{proof}
By covariance and extension of scalars, up to scalar
we may assume that
\[
 P=xy(x-y)(x-\lambda y)
 =x^3y-tx^2y^2+\lambda xy^3,
\]
where $\lambda\ne0,1$ and $t=1+\lambda$.
In this case,
$\mathcal I(P)=t^2-3\lambda=\lambda^2-\lambda+1$.

By Theorem~\ref{thm:pencil}, we have
$\dim_k E_1(P)=2$ and $P\in E_1(P)$.
A direct computation gives
\[
 \begin{aligned}
 H_P={}&-9x^4+12tx^3y
 +(18\lambda-12t^2)x^2y^2\\
 &+12\lambda txy^3-9\lambda^2y^4.
 \end{aligned}
\]
Substituting these coefficients into the binary pairing
gives $[H_P,xP_y]_4=[H_P,yP_y-xP_x]_4=[H_P,yP_x]_4=0$.
Thus $H_P\in E_1(P)$.
Since $P(1,0)=0$ and $H_P(1,0)=-9$, we obtain
\[
 E_1(P)=\langle P,H_P\rangle_k.
\]

For $H=\sum_{i=0}^3q_ix^{3-i}y^i\in B_3$,
the coefficient equations of
$[H,v\delta_v^2(P)]_3=0$ are given by the matrix
\[
 M_2=
 \begin{pmatrix}
 0&0&2\lambda&2t\\
 0&0&2t&6\\
 -6\lambda&-2t&0&0\\
 -2t&-2&0&0
 \end{pmatrix}.
\]
Since $\det M_2=16\mathcal I(P)^2$,
we have $E_2(P)=0$ if $\mathcal I(P)\ne0$.

If $\mathcal I(P)=0$, then $t^2=3\lambda$ and
$M_2$ has rank two. Its kernel is given by
$q_1=-tq_0$ and $tq_2+3q_3=0$.
Both $(H_P)_x$ and $(H_P)_y$ satisfy these equations.
Moreover, the determinant of their coefficients
of $x^3$ and $xy^2$ is $-864\lambda t\ne0$.
Consequently,
\[
 E_2(P)=\langle(H_P)_x,(H_P)_y\rangle_k.
\]

Let $H=q_0x^2+q_1xy+q_2y^2\in E_3(P)$.
Comparing coefficients in
$[H,v\delta_v^3(P)]_2=0$ gives
\[
 6\lambda q_2=0,\qquad
 6\lambda q_1+12tq_2=0,\qquad
 -18\lambda q_0+18q_2=0.
\]
Thus $E_3(P)=0$.
If $H\in E_4(P)$, then
\[
 [H,v\delta_v^4(P)]_1
 =4!P(-\beta,\alpha)[H,v]_1=0
\]
for every $v=\alpha x+\beta y$. Since $P\ne0$,
the nondegeneracy of the pairing gives $H=0$.
Hence $E_4(P)=0$.

The identity $H_{P\circ g}=(\det g)^2H_P\circ g$
and covariance of $E_s(P)$ give the descriptions over $k$.
The decomposition follows from Theorem~\ref{thm:pencil},
and $\mathcal I(P)=0$ is precisely the equianharmonic
condition $\lambda^2-\lambda+1=0$.
\end{proof}

\begin{Remark}\label{rem:quinticpencil}
\begin{enumerate}
\item[(i)]
The cross-ratio in Theorem~\ref{thm:quinticpencil}
is that of the four intersection points of the
pencil with a transversal and is independent
of the choice of the transversal
(see also \cite{CGMVZ}).
Over an algebraically closed field, all
equianharmonic pencils with a transversal
are projectively equivalent.
The double cover branched at the four points
has a Legendre model
$E_\lambda:v^2=u(u-1)(u-\lambda)$ over the
algebraic closure, with
\[
 j(E_\lambda)=256\frac{(\lambda^2-\lambda+1)^3}
 {\lambda^2(1-\lambda)^2}.
\]
Thus $D(Q)=4$ if and only if $j(E_\lambda)=0$.

\item[(ii)]
The arrangements in both cases of
Theorem~\ref{thm:quinticpencil} have the same
intersection lattice, consisting of one quadruple
point and four double points. Nevertheless, $D(Q)$ and $\mu(\fa_Q)$ differ in the
two cases; see the table after Theorem~\ref{thm:pencil-sat}.

\item[(iii)]
If $\mathcal I(P)\ne0$, every class in $\T(Q)/I_5$
has a unique representative $z(aP+bH_P)$.
If $\mathcal I(P)=0$, every class has a unique
representative
\[
 z(aP+bH_P+zG),
 \qquad G\in\langle(H_P)_x,(H_P)_y\rangle_k,
\]
where $a,b\in k$. If $G\ne0$, the residual
quartic has multiplicity three at the pencil
centre, with tangent cone defined by $G$.

For example, for $P=x^4+xy^3$, over a splitting
field of $P$, we have $\mathcal I(P)=0$ and
$H_P=72x^3y-9y^4$. In particular,
\[
 z^2x^2y\in\T(Q)\setminus(I,Q)_5.
\]
\end{enumerate}
\end{Remark}

We now determine the graded structure of $C_Q$
for cyclic pencils and the saturation degree of
$\fa_Q$ for arbitrary pencils with a transversal.

\begin{Proposition}\label{prop:cyclicprolong}
For the cyclic pencil of Theorem~\ref{thm:cyclicpencil},
set $T=\T(Q)$ and let $P_e$ be the span of the $e$th powers
of its defining linear forms. For every $j\geq1$, one has
\[
 T^{(j)}=P_{d+j}\oplus zx^{j+2}y^{j+2}R_{d-j-5}.
\]
Consequently,
\[
 \HS_{C_Q}(t)=t^d\left(
 1+\binom{d-3}{2}
 +\sum_{j=1}^{d-5}\binom{d-j-3}{2}t^j
 \right),
\]
where the sum is empty if $d=5$. In particular,
\[
 \dim_k C_Q=1+\binom{d-2}{3},
\]
and
\[
 \operatorname{satdeg}(\fa_Q)=\reg\fa_Q=2d-4
 \quad\text{and}\quad
 \reg\U_Q=d-3.
\]
\end{Proposition}

\begin{proof}
Let $j\geq1$ and write
$F=\sum_{s=0}^{d+j}z^sH_s$, where
$H_s\in B_{d+j-s}$.
By Theorem~\ref{thm:cyclicpencil}, the conditions
defining $T^{(j)}$ can be considered separately
for each summand $z^sH_s$.

For $s=0$, all partial derivatives of $H_0$
of order $j$ must belong to $W=(PB_1)^\perp$.
By \eqref{eq:penciladjoint} and the fact that products
of $j$ linear forms span $B_j$, this is equivalent to
$H_0\in(PB_{j+1})^\perp=\langle\ell_1^{d+j},\ldots,
\ell_{d-1}^{d+j}\rangle_k$.

Suppose that $1\leq s\leq d-1$ and write
\[
 H_s=\sum_{q=0}^h c_qx^{h-q}y^q,
 \qquad h=d+j-s.
\]
By Theorem~\ref{thm:cyclicpencil}, the binary
derivatives of $H_s$ of order $j$ have no monomials
with $x$-exponent or $y$-exponent one.
Comparing the coefficients of $x^{d-s-1}y$ and
$xy^{d-s-1}$ in these derivatives gives
\[
 c_1=\cdots=c_{j+1}
 =c_{h-j-1}=\cdots=c_{h-1}=0.
\]
If $s\geq2$, then $\partial_x^j(H_s)$ and
$\partial_y^j(H_s)$ are divisible by $x^2y^2$,
so $c_0=c_h=0$.

If $s=1$, every binary derivative of order $j$
belongs to
$k(x^{d-1}-y^{d-1})\oplus x^2y^2B_{d-5}$.
The coefficient of $y^{d-1}$ in $\partial_x^j(H_1)$
is zero since $c_{h-j}=0$. Hence its coefficient
of $x^{d-1}$ is also zero, giving $c_0=0$.
Similarly, $c_h=0$.
Therefore,
\[
 x^{j+2}y^{j+2}\mid H_s
 \quad\text{for }1\leq s\leq d-1.
\]

If $d\leq s\leq d+j-1$, differentiating $z^sH_s$
exactly $s-d+1$ times with respect to $z$ shows
that all binary derivatives of $H_s$ of order
$d+j-s-1$ vanish, since $E_{d-1}(P)=0$.
Thus $H_s=0$. The pure power $z^{d+j}$ is allowed.

Conversely, suppose that
$x^{j+2}y^{j+2}\mid H_s$ for $1\leq s\leq d-1$.
Every nonzero derivative of $z^sH_s$ of order $j$
involving $r$ differentiations with respect to $z$
has binary part divisible by $x^{r+2}y^{r+2}$.
If $r<s$, it belongs to $\T(Q)$ by
Theorem~\ref{thm:cyclicpencil}.
If $r=s$, its binary part is divisible by $x^3y^3$
and hence belongs to $W$, by the two equations
defining $W$ in the proof of that theorem.
Thus $z^sH_s\in T^{(j)}$.

Combining these observations, we obtain
\[
 T^{(j)}=P_{d+j}\oplus
 \bigoplus_{s=1}^{d-1}
 z^sx^{j+2}y^{j+2}B_{d-j-s-4}
 =P_{d+j}\oplus zx^{j+2}y^{j+2}R_{d-j-5}.
\]
By Lemma~\ref{lem:prolong}, it follows that
\[
 \dim_k(C_Q)_{d+j}=\dim_kR_{d-j-5}
 \quad\text{for }j\geq1.
\]
Together with Theorem~\ref{thm:cyclicpencil},
this gives the asserted Hilbert series and
\[
 \dim_k C_Q
 =1+\sum_{i=2}^{d-3}\binom i2
 =1+\binom{d-2}{3}.
\]
The last nonzero component is in degree $2d-5$
(in degree $d$ when $d=5$). The regularity and saturation
assertions follow from Proposition~\ref{prop:Jres}.
\end{proof}

The following theorem answers a question of Cho
\cite[Remark~5.4.2]{Cho}, suggested by the computations
in \cite[Trial~5.1.7 and Remark~5.1.8]{Cho}, and
identifies the exceptional configurations in degree five.

\begin{Theorem}\label{thm:pencil-sat}
Let $d\geq5$ and let $Q=zP$ define an arrangement
consisting of a pencil of $d-1$ lines and a
transversal. Then
\[
 \operatorname{satdeg}(\fa_Q)=
 \begin{cases}
 2d-4 & \text{if }d\geq6,\\
 6 & \text{if }d=5\text{ and }\mathcal I(P)\ne0,\\
 7 & \text{if }d=5\text{ and }\mathcal I(P)=0.
 \end{cases}
\]
Moreover, if $d=5$, then
\[
 \HS_{C_Q}(t)=
 \begin{cases}
 2t^5 & \text{if }\mathcal I(P)\ne0,\\
 4t^5+t^6 & \text{if }\mathcal I(P)=0.
 \end{cases}
\]
\end{Theorem}

\begin{proof}
Extending $k$ if necessary, we may assume that
$k$ is algebraically closed.
Write the dual variables as $a,b,w$ and set
$B'=k[a,b]$, $n=d-1$ and $F(a,b)=P(-b,a)$.
Since $Z$ consists of $n$ points on $w=0$ and
the point $[0:0:1]$, we have
\[
 I_Z=(F,w)\cap(a,b)=(F,wa,wb).
\]
Up to a sign, $G_Q(\uu,(a,b,w))$ is
\[
 (u_1b-u_2a)F(u_3a-u_1w,u_3b-u_2w).
\]
Expanding with respect to $w$ gives
\[
 \sum_{s=0}^n\frac{(-1)^s}{s!}w^su_3^{n-s}
 (u_1b-u_2a)(u_1\partial_a+u_2\partial_b)^s(F).
\]
Let $K_s\subset B'_{d-s}$ be the space generated
by the coefficients of
\[
 (u_1b-u_2a)(u_1\partial_a+u_2\partial_b)^s(F)
\]
with respect to $u_1,u_2$, for $0\leq s\leq n$.
Thus $\fa_Q=\sum_{s=0}^n w^sK_sS$.

For $s\geq0$, let $\mathfrak b_s$ be the ideal of
$B'$ generated by $K_0,\ldots,K_{\min\{s,n\}}$.
Since $K_0=\langle aF,bF\rangle_k$ and
$J=(I_Z)_{\geq d}$, comparing the components of
$\fa_Q$ and $I_Z$ of each $w$-degree gives
\begin{equation}\label{eq:pencil-slices}
 (C_Q)_e\cong
 \bigoplus_{s=1}^{e-1}(B'/\mathfrak b_s)_{e-s}
 \quad\text{for }e\geq d.
\end{equation}

For $1\leq s\leq n$, $(K_s)$ has height two: at a common
projective zero of its generators, the factor $u_1b-u_2a$
is a nonzero polynomial in $u_1,u_2$, so all order-$s$
partial derivatives of $F$ vanish there. Euler's formula
then gives $F=F_a=F_b=0$, contradicting squarefreeness.
Thus two general elements of $K_s$ form a
regular sequence of degree $d-s$, giving
\begin{equation}\label{eq:slice-bound}
 (B'/(K_s))_h=0
 \quad\text{for }h\geq2(d-s)-1.
\end{equation}
In particular, $K_n=B'_1$, so the summands in
\eqref{eq:pencil-slices} with $s\geq n$ vanish.

For $s=1$, the space $K_1$ is generated by
\[
 bF_a,\qquad aF_a-bF_b,\qquad aF_b,
\]
which are linearly independent by the argument
in the proof of Theorem~\ref{thm:pencil}.
Euler's formula gives
\[
 \begin{aligned}
 naF&=a(aF_a-bF_b)+2b(aF_b),\\
 nbF&=2a(bF_a)-b(aF_a-bF_b).
 \end{aligned}
\]
Hence $\mathfrak b_1=(K_1)$.

By the Hilbert--Burch theorem, $B'/\mathfrak b_1$
has minimal graded free resolution
\[
 0\longrightarrow
 B'(-n-p)\oplus B'(-n-q)
 \longrightarrow B'(-n)^3
 \longrightarrow B'
 \longrightarrow B'/\mathfrak b_1
 \longrightarrow0,
\]
where $p,q\geq1$ and $p+q=n$.
Since $(a^2,-ab,-b^2)$ is a syzygy with coprime
entries on the three generators, one has
$\{p,q\}=\{2,n-2\}$.
Indeed, if a linear syzygy existed, the other
minimal syzygy would have coefficient degree
$n-1\geq3$, forcing the displayed syzygy to be
a linear multiple of a syzygy of degree one.
Consequently,
\[
 \HS_{B'/\mathfrak b_1}(t)
 =\frac{1-3t^n+t^{n+2}+t^{2n-2}}{(1-t)^2}.
\]
Its last nonzero component occurs in degree
$2n-4$. Thus $(C_Q)_{2d-5}\ne0$, and the summand
corresponding to $s=1$ in
\eqref{eq:pencil-slices} vanishes for $e\geq2d-4$.

For $3\leq s\leq n$ and $e\geq2d-4$, we have
$e-s\geq2(d-s)-1$.
Hence the corresponding summands vanish by
\eqref{eq:slice-bound}.

It remains to consider $s=2$.
Suppose first that $d\geq6$.
We claim that $r=\dim_kK_2\geq3$.
Write
\[
 (u_1b-u_2a)(u_1\partial_a+u_2\partial_b)^2(F)
 =\sum_{i=1}^r g_i(a,b)h_i(u_1,u_2),
\]
where the $g_i$ form a basis of $K_2$ and the
$h_i$ are linearly independent cubics.
Since $(K_2)$ has height two, we have $r\geq2$.
If $r=2$, then $\gcd(g_1,g_2)=1$.
Substituting $(u_1,u_2)=(a,b)$ gives
\[
 g_1(a,b)h_1(a,b)+g_2(a,b)h_2(a,b)=0.
\]
Thus $g_1$ divides $h_2$, contrary to
$\deg g_1=d-2>3=\deg h_2$.

By the Hilbert--Burch theorem, the coefficient
degrees $p_1,\ldots,p_{r-1}$ of the minimal
syzygies of $(K_2)$ are positive and satisfy
$\sum_i p_i=d-2$. Since $r\geq3$, we have
$\max_i\{p_i\}\leq d-3$.
Therefore, the last nonzero component of
$B'/(K_2)$ occurs in degree at most
$(d-2)+(d-3)-2=2d-7$.
As $(K_2)\subseteq\mathfrak b_2$, we obtain
\[
 (B'/\mathfrak b_2)_{e-2}=0
 \quad\text{for }e\geq2d-4.
\]
This proves that
$\operatorname{satdeg}(\fa_Q)=2d-4$ for $d\geq6$.

Finally, suppose that $d=5$.
Under the substitution $(a,b)=(y,-x)$, the
polynomial defining $K_2$ becomes
$-v\delta_v^2(P)$, where $v=u_1x+u_2y$.
By the definition of $E_2(P)$, we have
$\dim_kK_2=4-\dim_kE_2(P)$.
Thus Theorem~\ref{thm:quinticpencil} gives
\[
 \dim_kK_2=
 \begin{cases}
 4 & \text{if }\mathcal I(P)\ne0,\\
 2 & \text{if }\mathcal I(P)=0.
 \end{cases}
\]

If $\mathcal I(P)\ne0$, then $K_2=B'_3$.
Hence $(C_Q)_e=0$ for $e\geq6$ by the preceding
arguments. Since $D(Q)=2$, we obtain
$\HS_{C_Q}(t)=2t^5$ and
$\operatorname{satdeg}(\fa_Q)=6$.

If $\mathcal I(P)=0$, then $(K_2)$ is a complete
intersection of two cubics.
Consequently,
\[
 \dim_k(B'/(K_2))_4=1,\qquad
 (B'/(K_2))_h=0\quad\text{for }h\geq5.
\]
By \eqref{eq:pencil-slices} and the preceding
bounds, we have $\dim_k(C_Q)_6\leq1$ and
$(C_Q)_e=0$ for $e\geq7$.

By Theorem~\ref{thm:quinticpencil}, the partial
derivatives of $z^2H_P$ belong to $\T(Q)$.
Thus $z^2H_P\in T^{(1)}\setminus P_6$.
Lemma~\ref{lem:prolong} gives $(C_Q)_6\ne0$,
so $\dim_k(C_Q)_6=1$.
Since $D(Q)=4$, we obtain
$\HS_{C_Q}(t)=4t^5+t^6$ and
$\operatorname{satdeg}(\fa_Q)=7$.
\end{proof}

By Proposition~\ref{prop:Jres}, for every pencil
with a transversal and $d\geq6$, we have
\[
 \reg\fa_Q=2d-4
 \quad\text{and}\quad
 \reg\U_Q=d-3.
\]
For $d=5$, the corresponding invariants are
\[
 \begin{array}{c|cc}
 &\mathcal I(P)\ne0&\mathcal I(P)=0\\
 \hline
 D(Q)&2&4\\
 \dim\mathcal L_Q&1&3\\
 \mu(\fa_Q)&14&12\\
 \HS_{C_Q}(t)&2t^5&4t^5+t^6\\
 \dim_k C_Q&2&5\\
 \reg\fa_Q&6&7\\
 \reg\U_Q&2&3
 \end{array}
\]
Thus $D(Q)$, $\mu(\fa_Q)$, the Hilbert function of $C_Q$
and $\reg\fa_Q$ are not determined by the intersection
lattice, even for arrangements of five lines.

We conclude the study of pencils with two characterizations.
For the next two propositions we work over an algebraic
closure of $k$. Set $n=d-1$.

\begin{Proposition}\label{prop:cyclic-characterization}
Let $d\geq6$, let $P\in B_n$ be squarefree and
set $Q=zP$. The following conditions are equivalent.
\begin{enumerate}
\item[(i)] $P$ is a sum of two nonzero scalar
multiples of independent $n$th powers of linear forms.
\item[(ii)] There exist independent $a,b\in B_1$
such that $za^2b^2R_{d-5}\subseteq\T(Q)$.
\item[(iii)] The ideal $(P_x,P_y)$ is generated
by the $(n-1)$st powers of two independent
linear forms.
\item[(iv)] The binary Hessian $H_P$ has exactly
two distinct linear factors.
\end{enumerate}
The pair of linear forms in (i)--(iii) is unique up to
scalar multiples and interchange,
and if they are denoted by $a,b$, then $H_P$ is
proportional to $(ab)^{n-2}$.
\end{Proposition}

\begin{proof}
The implication (i)$\Rightarrow$(ii) follows from
Theorem~\ref{thm:cyclicpencil} after a linear
change of coordinates.

Suppose that (ii) holds and choose $x=a$, $y=b$.
Then $x^2y^2B_{n-4}\subseteq E_1(P)$.
Writing $P=\sum_{j=0}^n p_jx^{n-j}y^j$, the
orthogonality of $xP_y$ and $yP_x$ to
$x^2y^2B_{n-4}$ gives
\[
 p_3=\cdots=p_{n-1}=0
 \quad\text{and}\quad
 p_1=\cdots=p_{n-3}=0,
\]
respectively. Since $n\geq5$, we have
$P=p_0x^n+p_ny^n$, where $p_0p_n\ne0$ by
squarefreeness. Thus (ii) implies (i).

Clearly, (i) implies (iii) and (iv).
Conversely, suppose that
$(P_x,P_y)=(x^{n-1},y^{n-1})$.
Writing
\[
 P_x=Ax^{n-1}+B'y^{n-1},\qquad
 P_y=Cx^{n-1}+Dy^{n-1},
\]
the equality $P_{xy}=P_{yx}$ gives $B'=C=0$,
which proves (i).

It remains to prove (iv)$\Rightarrow$(iii).
Set $m=n-1$, $F=P_x$ and $G=P_y$.
Since $P$ is squarefree, $F$ and $G$ are relatively
prime forms of degree $m$.
At a zero of $H_P$, choose a local affine
coordinate $t$ vanishing at that point and,
replacing $F,G$ by a basis of their span,
assume that $F(0)\ne0$.
By Euler's formula, the Hessian in this chart
is, up to a nonzero scalar,
\[
 FG'-F'G=F^2(G/F)',
\]
where $F,G$ now denote the corresponding
dehomogenized polynomials.
If $s$ is the order at zero of
$G-(G(0)/F(0))F$, then $1\leq s\leq m$ and the
Hessian has order $s-1$. Thus every zero of
$H_P$ has multiplicity at most $m-1$.

Since $\deg H_P=2m-2$, its two distinct factors
must both have multiplicity $m-1$.
Choosing coordinates so that these factors are
$x,y$, the preceding argument gives
$x^m,y^m\in\langle F,G\rangle_k$.
Hence $(P_x,P_y)=(x^m,y^m)$.
The Hessian of $p_0a^n+p_nb^n$ is proportional to
$(ab)^{n-2}$, proving uniqueness of the pair.
\end{proof}

We next describe the non-squarefree members of
the pencils appearing in
Theorem~\ref{thm:quinticpencil}.

\begin{Proposition}\label{prop:hessian-members}
Let $P$ be a squarefree binary quartic.
The pencil $\langle P,H_P\rangle_k$ has exactly
three non-squarefree members up to scalar,
each of which is the square of a squarefree
quadratic. Moreover, $H_P$ is not squarefree if
and only if $P$ is equivalent to $x^4-y^4$ up to
scalar.

If $\mathcal I(P)=0$, the pencil
$\langle(H_P)_x,(H_P)_y\rangle_k$ has exactly
four non-squarefree members up to scalar,
each having a double linear factor of $P$ and
a simple linear factor of $H_P$.
\end{Proposition}

\begin{proof}
At a zero of $P$, which we may take to be $[0:1]$,
write $P=x(Ax^3+Bx^2y+Cxy^2+Dy^3)$, where $D\ne0$.
Since $H_P(0,1)=-9D^2$, we have $\gcd(P,H_P)=1$.

Up to a linear change of coordinates and scalar,
we may assume that
\[
 P=x^4+bx^2y^2+y^4,\qquad b^2\ne4.
\]
Indeed, after sending the roots to
$0,\infty,1,\lambda$, the involution
$t\mapsto\lambda/t$ exchanges two pairs of roots.
Diagonalizing this involution and rescaling the
coordinates gives the asserted form.

In these coordinates,
\[
 H_P=24b(x^4+y^4)+(144-12b^2)x^2y^2.
\]
Since $144-36b^2\ne0$, we have
\[
 \langle P,H_P\rangle_k
 =\langle x^4+y^4,x^2y^2\rangle_k.
\]
The discriminant is $16A^2((B')^2-4A^2)^2$ for
$A(x^4+y^4)+B'x^2y^2$. Thus the three members are
\[
 x^2y^2,\qquad (x^2-y^2)^2,\qquad (x^2+y^2)^2.
\]
The Hessian is one of these precisely when
$b=0,6,-6$. The corresponding quartics are
all equivalent to $x^4-y^4$, using the substitution
$(x,y)\mapsto(x+y,x-y)$ and rescaling.

Now suppose that $\mathcal I(P)=0$.
By Theorem~\ref{thm:quinticpencil} and
Remark~\ref{rem:quinticpencil}, we may assume that
$P=x^4+xy^3$. Then
$H_P=72x^3y-9y^4$, and a general member of
$\langle(H_P)_x,(H_P)_y\rangle_k$ has the form
\[
 6Ax^2y+B'(2x^3-y^3).
\]
Its discriminant is $108B'(8A^3-(B')^3)$.
If $B'=0$, the member is proportional to $x^2y$.
Otherwise, setting $t=A/B'$, the discriminant
vanishes if and only if $8t^3=1$, in which case
\[
 2x^3+6tx^2y-y^3=2(x+2ty)^2(x-ty).
\]
In each case, the double factor divides $P$
and the simple factor divides $H_P$.
\end{proof}

By Theorem~\ref{thm:quinticpencil}, the three
quartics above, multiplied by $z$, determine
three distinct points of $\mathcal L_Q$.
In the equianharmonic case, the four distinguished
cubics, multiplied by $z^2$, determine four further
points. The factorization properties concern
these representatives of the classes.

Moreover, for $P=x^4+xy^3$, a direct computation
gives $H_{H_P}=-46656P$. By covariance of the
Hessian, $H_{H_P}$ is proportional to $P$ for
every equianharmonic quartic.

\subsection{Other configurations}\label{sec:five}

For five lines, essentiality alone guarantees the existence
of an additional generator outside $(I,Q)_5$ for which
the WLP fails.

\begin{Proposition}\label{prop:allfive}
Let $\mathcal A$ be an essential arrangement of
five distinct lines. Then $Q\notin I_5$, $D(Q)\geq2$,
and there exists $f\in R_5\setminus(I,Q)_5$ such
that $R/(I,f)$ fails the WLP.

More generally, if $d\equiv1\pmod4$ and
$\mathcal A$ is essential, then there exists
$f\in R_d\setminus(I,Q)_d$ such that
$R/(I,f)$ fails the WLP.
\end{Proposition}

\begin{proof}
Suppose that $Q=\sum_{j=1}^d c_j\ell_j^d$,
where $c_j\in k$. Reducing modulo $\ell_i$ gives
\[
 \sum_{j\ne i}c_j\bar\ell_j^d=0.
\]
Grouping the restricted forms according to their
proportionality classes and applying
Remark~\ref{lem:powers}, we see that $c_j=0$
whenever $L_i\cap L_j$ is a double point.
Interchanging $i$ and $j$ also gives $c_i=0$.

Suppose that $d=5$. If four lines are concurrent,
each meets the fifth line at a double point, so
all the $c_j$ vanish. The same holds if no three
lines are concurrent.

Otherwise, we may assume that $L_1,L_2,L_3$
meet at a triple point. Since $L_4\cap L_5$
belongs to at most one of these three lines,
at least two of them meet both $L_4$ and $L_5$
at double points. Thus at least four of the
$c_j$ vanish. Since $Q$ cannot be a scalar
multiple of the fifth power of a linear form,
we obtain $Q\notin I_5$.

Now suppose that $d\equiv1\pmod4$.
By Proposition~\ref{prop:bound}, $D(Q)\geq2$,
whereas $\dim_k((I,Q)_d/I_d)\leq1$.
Hence there exists
$f\in\T(Q)\setminus(I,Q)_d$.
The assertion follows from
Corollary~\ref{cor:locus}.
\end{proof}

\begin{Remark}
The above proof shows that $Q\notin I_d$ whenever
all but at most one of the lines of $\mathcal A$
contain a double point. In particular, if $d$ is
odd and $\mathcal A$ is essential, then under
this condition $[Q]\in\mathcal L_Q$.
\end{Remark}

The following example gives an explicit additional
generator for an arrangement with two triple points.

\begin{Example}\label{ex:nonpencil}
Consider the arrangement defined by
\[
 Q=xyz(x+y)(x+z),
 \qquad
 I=(x^5,y^5,z^5,(x+y)^5,(x+z)^5).
\]
Set
\[
 f=x(y^2+z^2)((x+y)^2+(x+z)^2).
\]
We show that $f\in\T(Q)\setminus(I,Q)_5$ and that
$\fa_Q$ and $\U_Q$ have the same graded Betti
numbers as for a general arrangement of five lines.

Under the linear change of coordinates
$(x,y,z)\mapsto(x,2y+x,2z+x)$, the forms $Q$ and
$f$, expressed in the new coordinates and up to
nonzero scalars, become
\[
 \begin{aligned}
 Q'&=x(y^2-x^2)(z^2-x^2),\\
 f'&=4x^5-8x^3yz+xy^4+2xy^2z^2+xz^4.
 \end{aligned}
\]
In these coordinates, set
\[
 P_j=\langle x^j,(y+x)^j,(y-x)^j,
 (z+x)^j,(z-x)^j\rangle_k.
\]
Up to a nonzero scalar, the cone polynomial of
$Q'$ is
\[
 \widetilde G=
 Q'(yZ-zY,zX-xZ,xY-yX).
\]
For a monomial $m$ of degree five, let $g_m$
denote its coefficient in $\widetilde G$ with
respect to the first triple of variables.
A direct computation gives
\[
 \begin{aligned}
 g_{x^5}&=g_{x^3yz}=0,\\
 g_{xy^4}&=2XYZ^3,\\
 g_{xy^2z^2}&=6XYZ(Y^2-Z^2),\\
 g_{xz^4}&=-2XY^3Z.
 \end{aligned}
\]
Hence $3g_{xy^4}+g_{xy^2z^2}+3g_{xz^4}=0$, which,
with the two zero coefficients, gives $B_{Q'}(f')=0$
by the normalized apolar pairing.
Moreover, the mixed terms in $y,z$ of $Q'$ and
$f'$ are linearly independent, whereas no element
of $P_5$ has such terms.
Hence the classes of $Q'$ and $f'$ modulo $P_5$
are linearly independent.
Since the condition defining $\T(Q)$ is invariant
under linear changes of coordinates by
Lemma~\ref{lem:restriction}, we obtain
$f\in\T(Q)\setminus(I,Q)_5$.

We next show that $D(Q)=2$.
In the coefficient matrix of $\widetilde G$,
a monomial whose $y,z$ exponents have parity
$(i,j)$ pairs only with monomials of parity
$(1-i,1-j)$ in the second triple.
Indeed, reflecting either coordinate in both
triples changes $\widetilde G$ by its sign.
The matrix is alternating.

In the block pairing $(0,0)$ and $(1,1)$,
the columns $xz^4,xy^2z^2$ and rows
$XYZ^3,XY^3Z$ give the minor
\[
 \begin{vmatrix}
 0&-6\\
 -2&6
 \end{vmatrix}=-12.
\]
In the block pairing $(0,1)$ and $(1,0)$,
the columns $z^5,y^2z^3,y^4z,x^2z^3,x^2y^2z$
and rows $YZ^4,Y^3Z^2,Y^5,X^2YZ^2,X^2Y^3$
give the minor
\[
 \begin{vmatrix}
 0&0&-5&0&3\\
 0&-10&0&1&3\\
 -1&0&0&1&0\\
 0&3&3&0&3\\
 1&1&0&-1&0
 \end{vmatrix}=-24.
\]
Thus $\rk A_Q\geq4+10=14$.
Since $D(Q)\geq2$, we also have $\rk A_Q\leq14$.
Consequently,
\[
 \T(Q)=I_5\oplus\langle Q,f\rangle_k,
 \qquad \mathcal L_Q\cong\PP^1_k.
\]

To determine $q_Q$, consider a linear relation
among the six first derivatives of $Q',f'$
modulo $P_4$.
Comparing the coefficients of $x^2yz$ and
$y^2z^2$ gives zero coefficients for $f'_x$
and $Q'_x$.
Comparing those of $xyz^2$ and $xy^2z$ reduces
the relation to one between
\[
 \begin{aligned}
 f'_y-2Q'_y&=4xy(x^2+y^2)-8x^3z,\\
 f'_z-2Q'_z&=4xz(x^2+z^2)-8x^3y.
 \end{aligned}
\]
Since the parts of $P_4$ of parities $(1,0)$
and $(0,1)$ are generated by $xy(x^2+y^2)$
and $xz(x^2+z^2)$, respectively, these two forms
are linearly independent modulo $P_4$.
Hence $q_Q=6$.

Now let $h\in R_4$ satisfy $R_1h\subseteq\T(Q')$.
The only mixed monomials in $y,z$ occurring in
$\T(Q')$ are $xy^2z^2$ and $x^3yz$.
Since $xh,yh\in\T(Q')$, the form $h$ has no
mixed terms in $y,z$.
The conditions $yh,zh\in\T(Q')$ then give
$h\in\langle x^4,x^3y,x^3z\rangle_k$.

Since the mixed parts of $Q',f'$ are linearly
independent, we have $xh\in P_5$.
Comparing the coefficients of
$y^5,xy^4,z^5,xz^4$ gives $xh\in kx^5$.
Thus $h\in kx^4$, and applying the same argument
to $yh$ gives $h=0$. Therefore $e_Q=0$.

By Remark~\ref{rem:genericqe-cho}, $C_Q\cong k(-5)^2$.
Since $(D(Q),q_Q,e_Q)=(2,6,0)$, Theorem~\ref{thm:betti}
gives exactly the resolutions of Corollary~\ref{cor:genericreg}
for $d=5$.
\end{Example}

The next example shows that the generic rank formula
may fail even in the absence of triple points, and
that an increase in $D(Q)$ need not increase the
saturation degree.

\begin{Example}\label{ex:odd-cyclic}
Let $d=2m+1\geq7$ and suppose that $k$ contains
the $d$th roots of unity. Set
\[
 Q_d=\prod_{\zeta^d=1}(x+\zeta y+\zeta^2z).
\]
The dual points lie on the smooth conic
$a_1a_3-a_2^2=0$.
Hence no three of them are collinear.

By Corollary~\ref{even:thm:even}, we have
\[
 D(Q_d)=m,\qquad
 \mathcal L_{Q_d}\cong\PP^{m-1}_k.
\]
Since $m>\epsilon_d$ for every odd $d\geq7$,
the generic rank formula fails for these
configurations. In particular, they give
counterexamples to \eqref{eq:DIV-intro} even
when $d\equiv3\pmod4$.

In the proof of Proposition~\ref{prop:genericqe},
we showed that $q_{Q_d}=3m$ and $e_{Q_d}=0$.
By Remark~\ref{rem:genericqe-cho}, we obtain
$C_{Q_d}\cong k(-d)^m$.
Consequently,
\[
 \operatorname{satdeg}(\fa_{Q_d})
 =\reg\fa_{Q_d}=d+1,\qquad
 \reg\U_{Q_d}=2.
\]
Thus the saturation degree and regularity are
the same as for a general configuration.

By Theorem~\ref{thm:betti}, the minimal graded
free resolutions of $\fa_{Q_d}$ and $\U_{Q_d}$
are obtained from those in
Corollary~\ref{cor:genericreg} by replacing
$\epsilon_d$ with $m$.
\end{Example}

We next consider general points on a fixed smooth conic.

\begin{Proposition}\label{prop:conic-sat}
Let $Z$ be a general set of $d\geq2$ points on a
fixed smooth conic, working over an algebraic
closure of $k$ if necessary. If $d$ is even, then
$D(Q)=0$. If $d=2m+1$, then
\[
 \epsilon_d\leq D(Q)\leq m,
\]
with $D(Q)=\epsilon_d$ for $d=3,5$. In all cases,
\[
 C_Q\cong k(-d)^{D(Q)},\qquad
 q_Q=3D(Q),\qquad e_Q=0.
\]
In particular,
\[
 \reg\fa_Q=\operatorname{satdeg}(\fa_Q)=
 \begin{cases}
 d & \text{if }d\text{ is even},\\
 d+1 & \text{if }d\text{ is odd}.
 \end{cases}
\]
The minimal graded free resolutions of $\fa_Q$
and $\U_Q$ are those of
Corollary~\ref{cor:genericreg} with $\epsilon_d$
replaced by $D(Q)$.
\end{Proposition}

\begin{proof}
After extending scalars to an algebraic closure and changing
coordinates, we may assume that the conic is defined by
$a_1a_3-a_2^2=0$. The configuration space of
$d$ distinct ordered points on this conic is
irreducible and contains the cyclic configuration
of Corollary~\ref{even:thm:even}.
By lower semicontinuity of rank, the latter
corollary and Proposition~\ref{prop:bound}
give the asserted bounds for $D(Q)$.

For even $d$, $D(Q)=0$ gives $q_Q=e_Q=0$.
For odd $d$, the polynomial systems in the proof of
Proposition~\ref{prop:genericqe} show that $q_Q=3D(Q)$
and $e_Q=0$ hold on an open set containing the cyclic
configuration. Its intersection with the conic configuration
space is therefore nonempty and open.

By Remark~\ref{rem:genericqe-cho}, $\fm C_Q=0$,
and hence $C_Q\cong k(-d)^{D(Q)}$.
The remaining assertions follow from
Proposition~\ref{prop:Jres} and
Theorem~\ref{thm:betti}.
\end{proof}

The preceding argument does not determine $D(Q)$ for a
general conic configuration in odd degree $d\geq7$.

We conclude with the case of collinear dual points.

\begin{Example}\label{ex:collinear}
Suppose that the $d\geq2$ dual points are collinear.
By \cite[Theorem~4.1.8]{Cho}, we have
\[
 \operatorname{satdeg}(\fa_Q)=2d-2.
\]
The formula holds over any field of characteristic
zero by base change, since the coefficients are
defined over a finitely generated subfield of $k$
which embeds into $\mathbb C$.

Since $J=(I_Z)_{\geq d}$, we have
$C_Q=(I_Z/\fa_Q)_{\geq d}$.
Thus $C_Q=0$ if $d=2$, whereas for $d\geq3$,
its last nonzero component occurs in degree $2d-3$.
In particular, $C_Q$ is not concentrated in
degree $d$ if $d\geq4$.

By Proposition~\ref{prop:Jres}, we also have
\[
 \reg\fa_Q=2d-2,\qquad \reg\U_Q=d-1.
\]
The corresponding arrangements are not essential.
\end{Example}

\subsection{Pencils with fewer generators}
\label{sec:fewer-pencils}

We now let the exponent $d$ exceed the number $r+1$
of lines. Let $2\leq r\leq d-2$ and
$P=\ell_1\cdots\ell_r\in B_r$, where the $\ell_i$
are pairwise nonproportional binary linear forms.
Set
\[
 Q=zP,\qquad I=(\ell_1^d,\ldots,\ell_r^d,z^d).
\]
In this subsection, set $c=d-r$ and
$W=\langle\ell_1^d,\ldots,\ell_r^d\rangle_k$.
Let $\T_{d,r}(P)$ be the space of forms $f\in R_d$
such that $f(x,y,v)\in W+kv^d$ for a general
$v\in B_1$. For $0\leq s\leq d$, set
\[
 E_s^{(r)}(P)=\{H\in B_{d-s}:
 [H,v\delta_v^s(PG)]_{d-s}=0
 \text{ for all }v\in B_1,\ G\in B_{c-1}\}.
\]

\begin{Proposition}\label{prop:fewer-pencils}
With the above notation, one has
\[
 \T_{d,r}(P)=\bigoplus_{s=0}^d z^sE_s^{(r)}(P),
 \qquad E_0^{(r)}(P)=W,\quad E_d^{(r)}(P)=k.
\]
In particular,
\[
 \dim_k(\T_{d,r}(P)/I_d)
 =\sum_{s=1}^{d-1}\dim_k E_s^{(r)}(P).
\]
For $f\in R_d\setminus I_d$, multiplication by a
general linear form from degree $d-1$ to degree $d$
in $R/(I,f)$ fails to have maximal rank if and only
if $f\in\T_{d,r}(P)$. In this case, its kernel and
cokernel have dimensions $1$ and $c$, respectively.

For $0\leq s\leq d$, one has
\[
 \dim_k E_s^{(r)}(P)
 \geq\max\{0,d-s+1-c(s+2)\}.
\]
Moreover, with respect to the binary apolar pairing,
\[
 E_1^{(r)}(P)=((P_x,P_y)_{d-1})^\perp
 \cong ((B/(P_x,P_y))_{d-1})^*.
\]
In particular,
$\dim_k E_1^{(r)}(P)=\max\{0,r-c-2\}$.
\end{Proposition}

\begin{proof}
For a general $v\in B_1$, \eqref{eq:binary-orthogonal}
gives $(W+kv^d)^\perp=vPB_{c-1}$.
Writing $f=\sum_{s=0}^d z^sH_s$ and comparing
degrees in the coefficients of $v$, we see that
$f\in\T_{d,r}(P)$ if and only if
\[
 [v^sH_s,vPG]_d=0
\]
for every $s$, $v\in B_1$ and $G\in B_{c-1}$.
By iterating \eqref{eq:penciladjoint} and using
$\delta_v(v)=0$, we obtain the asserted direct
sum decomposition. Since $B_1B_{c-1}=B_c$ and
$\deg(PG)=d-1$, we have
$E_0^{(r)}(P)=(PB_c)^\perp=W$ and
$E_d^{(r)}(P)=k$.
The assertions on multiplication follow from
Proposition~\ref{prop:multiple} with $b=r+1$
and $t=1$.

As $\dim_kB_{c-1}=c$, the same coefficient count as in
Theorem~\ref{thm:pencil} gives at most $c(s+2)$ linear
conditions, proving the lower bound.

Let $U$ be the space spanned by the forms
$v\delta_v(PG)$, where $v\in B_1$ and $G\in B_{c-1}$.
Expanding in the coefficients of $v$, we see that
$U$ is spanned by the forms
\[
 x\partial_y(PG),\quad y\partial_x(PG),\quad
 (x\partial_x-y\partial_y)(PG),
\]
where $G\in B_{c-1}$.
By the product rule and Euler's formula,
$U\subseteq B_cP_x+B_cP_y$.

For $F\in PB_{c-2}$, we have
\[
 \begin{aligned}
 (x\partial_x-y\partial_y)(xF)
 +2x\partial_y(yF)&=(d+1)xF,\\
 2y\partial_x(xF)
 -(x\partial_x-y\partial_y)(yF)&=(d+1)yF.
 \end{aligned}
\]
Hence $PB_{c-1}\subseteq U$.
Applying the product rule again gives
\[
 xGP_y,\quad yGP_x,\quad G(xP_x-yP_y)\in U
\]
for every $G\in B_{c-1}$.
Since $G(xP_x+yP_y)=rPG\in U$, we also have
$xGP_x,yGP_y\in U$. Therefore,
\[
 U=B_cP_x+B_cP_y=(P_x,P_y)_{d-1}.
\]
As $E_1^{(r)}(P)=U^\perp$, this gives the asserted
identification. Since $P$ is squarefree, $P_x,P_y$
form a regular sequence of degree $r-1$.
The last assertion follows from
\[
 \HS_{B/(P_x,P_y)}(t)=\frac{(1-t^{r-1})^2}{(1-t)^2}.
\]
\end{proof}

For instance, if $d=9$ and $r=6$, the coefficient
bound gives zero, whereas $\dim_k E_1^{(6)}(P)=1$.
Thus every pencil of six lines with a transversal
admits an additional generator $zH$ of degree nine
for which the multiplication map has kernel of
dimension one and cokernel of dimension three.

Here $\fa_Q$ and $C_Q=(I_Z)_{\geq r+1}/\fa_Q$ refer to
the cone ideal of the $r+1$ dual points, independently of
the exponent $d$.

\begin{Corollary}\label{cor:fewer-cone}
There is a natural injection
\[
 ((C_Q)_d)^*\hookrightarrow\T_{d,r}(P)/I_d.
\]
In particular,
$\dim_k(\T_{d,r}(P)/I_d)\geq\dim_k(C_Q)_d$.
\end{Corollary}

\begin{proof}
Identify $S$ with $k[\uu]$ for the pairing.
For $v=\alpha x+\beta y$, set
$\ab=(-\alpha,-\beta,1)$ and
\[
 \widehat G_v(\uu)
 =G(-u_2-\beta u_3,u_1+\alpha u_3),
 \qquad G\in B_{c-1}.
\]
As in the proof of Lemma~\ref{lem:restriction},
evaluation on $d$th powers of linear forms gives
\[
 [f(x,y,v),vPG]_d
 =\pair{f}{G_Q(\uu,\ab)\widehat G_v(\uu)}_d.
\]
By interchanging the variables in $G_Q$, we have
$G_Q(\uu,\ab)\in(\fa_Q)_{r+1}$.
Since $\deg\widehat G_v=c-1$, the second entry
of the pairing belongs to $(\fa_Q)_d$.
Thus $((\fa_Q)_d)^\perp\subseteq\T_{d,r}(P)$.
As $d\geq r+1$ and $((I_Z)_d)^\perp=I_d$,
duality gives
\[
 ((C_Q)_d)^*\cong ((\fa_Q)_d)^\perp/I_d,
\]
which proves the assertion.
\end{proof}

\section{Proof of Bo Ilic's conjecture}\label{sec:ilic}

By Proposition~\ref{prop:bound}, to prove
Theorem~\ref{thm:ilic}, it suffices to exhibit, for each
$d$, a configuration with $D(Q)=\epsilon_d$.
We use Jacobi polynomials to determine the rank
and kernel of $A_{Q_d}$ for a cyclic configuration.
For odd $d\geq7$, we deform this configuration
and use the second-order term of the Schur complement
to attain the required rank.

\subsection{Jacobi polynomials}\label{sec:blocks}
For two triples $(x,y,z)$ and $(X,Y,Z)$, set
\[
 A=yZ-zY,\qquad B=zX-xZ,\qquad C=xY-yX,\qquad W=AC.
\]
Let $\mathsf R_n=\mathsf R_n(B,W)$ and
$\mathsf U_n=\mathsf U_n(B,W)$ be the power sum
and the complete symmetric polynomial of degree $n$
in the roots $\alpha,\beta$ of $T^2+BT+W$.
Both satisfy the recurrence
\[
 F_n=-BF_{n-1}-WF_{n-2}
\]
for $n\geq2$, with initial values
$\mathsf R_0=2$, $\mathsf U_0=1$ and
$\mathsf R_1=\mathsf U_1=-B$.
In particular,
$\mathsf R_n=\mathsf U_n-W\mathsf U_{n-2}$ for $n\geq2$.
We use the formal generating functions
\begin{equation}\label{jac:eq:gen}
 \sum_{n\geq1}\frac{\mathsf R_n}{n}\tau^n
 =-\log(1+B\tau+W\tau^2),
 \qquad
 \sum_{n\geq0}\mathsf U_n\tau^n
 =\frac{1}{1+B\tau+W\tau^2}.
\end{equation}
The polynomials $\mathsf R_n=\mathsf P_n(-B,W)$
are the Dickson polynomials (see \cite{LMT}).

Give the variables of each triple weights $0,1,2$,
respectively. Since $B$ and $W$ have total weights
$2$ and $4$, respectively, the coefficient matrices
of $\mathsf R_n$ and $\mathsf U_n$ pair weight $h$
with weight $2n-h$. For $0\leq h\leq n$, set
$e=n-h$ and $b=\lfloor h/2\rfloor$.
Under the substitution
\begin{equation}\label{jac:eq:chart}
 (x,y,z)=(1,\xi,t\xi^2),\qquad
 (X,Y,Z)=(s\eta^2,\eta,1),\qquad v=\xi\eta,
\end{equation}
we have
\[
 A=\xi(1-tv),\qquad B=tsv^2-1,\qquad
 C=\eta(1-sv),\qquad W=v(1-tv)(1-sv).
\]
Thus the blocks pairing weight $h$ with weight
$2n-h$ are represented by the polynomials
\[
 H_{n,h}(t,s)=[v^h]\mathsf R_n,\qquad
 J_{n,h}(t,s)=[v^h]\mathsf U_n.
\]
Both have degree at most $b$ in each variable.
Here $t^i$ represents $x^{e+i}y^{h-2i}z^i$,
and $s^i$ represents $X^iY^{h-2i}Z^{e+i}$.

Let $P_j^{(a,e)}(2t-1)$ denote the shifted Jacobi
polynomial, with $P_j^{(a,e)}(1)=\binom{j+a}{j}$
(see \cite[Sections~18.3, 18.5 and 18.8]{DLMF}).
For nonnegative integers $a,e$, the Rodrigues
formula is
\begin{equation}\label{jac:eq:rod}
 t^e(1-t)^a P_j^{(a,e)}(2t-1)
 =\frac{(-1)^j}{j!}\frac{d^j}{dt^j}
 \big(t^{e+j}(1-t)^{a+j}\big).
\end{equation}
Set
\[
 \Psi_j^e(t)=P_j^{(0,e)}(2t-1),\qquad
 \Phi_0^e=1,\qquad
 \Phi_j^e(t)=(t-1)P_{j-1}^{(1,e)}(2t-1)
 \quad(j\geq1).
\]

\begin{Lemma}\label{jac:lem:diag}
There exist rational numbers $c_j,s_j$ such that
\begin{equation}\label{jac:eq:diagonal}
 \begin{aligned}
 H_{n,h}(t,s)&=\sum_{j=0}^b
 c_j\Phi_j^e(t)\Phi_j^e(s),\\
 J_{n,h}(t,s)&=\sum_{j=0}^b
 s_j\Psi_j^e(t)\Psi_j^e(s).
 \end{aligned}
\end{equation}
\end{Lemma}

\begin{proof}
Differentiating the generating functions in
\eqref{jac:eq:gen} gives
$\mathcal L_0\mathsf R_n=\mathcal L_1\mathsf U_n=0$,
where
\[
 \mathcal L_\lambda=
 \partial_B^2+B\partial_B\partial_W+
 W\partial_W^2+(1+\lambda)\partial_W.
\]
Set $q=xz-y^2$, $\widetilde q=XZ-Y^2$,
$\Theta=qY^2-\widetilde qy^2$ and
\[
 E=x\partial_x+z\partial_z,\qquad
 \widetilde E=X\partial_X+Z\partial_Z.
\]
For a polynomial $F(B,W)$, the chain rule gives
\[
 \begin{aligned}
 (q\partial_x\partial_z-
 \widetilde q\partial_X\partial_Z)F
 &=-\Theta\mathcal L_0F,\\
 (E-\widetilde E)F&=-2\Theta F_W.
 \end{aligned}
\]
Indeed, the coefficients of $F_{BB}$, $F_{BW}$,
$F_{WW}$, $F_W$ and $F_B$ in the first identity
are $-\Theta$, $-B\Theta$, $-W\Theta$, $-\Theta$
and $0$, respectively.

Consequently, if $\mathcal L_\lambda F=0$, then
\[
 \left(q\partial_x\partial_z+\frac{\lambda}{2}E\right)F
 =
 \left(\widetilde q\partial_X\partial_Z+
 \frac{\lambda}{2}\widetilde E\right)F.
\]
Under the substitution \eqref{jac:eq:chart},
the action of these operators on the corresponding
weight spaces is given by
\[
 \mathcal D_\lambda=
 t(t-1)\partial_t^2+
 ((e+1+\lambda)t-(e+1))\partial_t+
 \lambda e/2
\]
in the variable $t$, and by the same operator
in the variable $s$. This follows by applying
the first operator to $x^{e+i}y^{h-2i}z^i$.

The Jacobi differential equation for
$P=P_j^{(a,e)}(2t-1)$ is
\[
 t(1-t)P''+
 (e+1-(a+e+2)t)P'+j(j+a+e+1)P=0.
\]
It follows that
\[
 \begin{aligned}
 \mathcal D_0\Phi_j^e&=j(e+j)\Phi_j^e,\\
 \mathcal D_1\Psi_j^e
 &=\big(j(e+j+1)+e/2\big)\Psi_j^e.
 \end{aligned}
\]
Since $\deg\Phi_j^e=\deg\Psi_j^e=j$,
each family, for $0\leq j\leq b$, forms a basis
of the polynomials of degree at most $b$.
Moreover, the corresponding eigenvalues are
pairwise distinct. Expanding $H_{n,h}$ and
$J_{n,h}$ in the respective product bases,
the equality of the two operator actions
forces all coefficients with distinct indices
to vanish. This proves \eqref{jac:eq:diagonal}.
\end{proof}

The leading coefficients of $\Psi_j^e$ and $\Phi_j^e$
are, respectively,
$l_j^e=\binom{2j+e}{j}$ and
$b_j^e=\binom{2j+e-1}{j-1}$, the latter for $j\geq1$.
Set
\begin{equation}\label{jac:eq:norms}
 \begin{aligned}
 u_j^e&=\int_0^1t^e(\Psi_j^e)^2\,dt
 =\frac1{2j+e+1},\\
 v_j^e&=\int_0^1t^e(1-t)
 (P_{j-1}^{(1,e)}(2t-1))^2\,dt
 =\frac{j}{(2j+e)(j+e)},
 \end{aligned}
\end{equation}
where $j\geq0$ and $j\geq1$, respectively.
The integrals used here and below are taken over
the reals and have rational values.

By Rodrigues' formula and integration by parts,
\begin{equation}\label{jac:eq:moment}
 \int_0^1t^{e+p}(1-t)^aP_l^{(a,e)}(2t-1)\,dt
 =\binom pl\int_0^1t^{e+p}(1-t)^{a+l}\,dt.
\end{equation}
In particular, the integral vanishes for $p<l$.
The leading coefficients follow from
\eqref{jac:eq:rod}, while \eqref{jac:eq:norms}
follows from \eqref{jac:eq:moment} and the identity
\[
 \int_0^1t^a(1-t)^b\,dt=\frac{a!b!}{(a+b+1)!}.
\]

We also have, for $j\geq1$,
\begin{equation}\label{jac:eq:connection}
 \Phi_j^e=\alpha_j^e(\Psi_j^e-\Psi_{j-1}^e),
 \qquad \alpha_j^e=\frac{j}{2j+e},
 \qquad (\Phi_j^e)'(1)=j.
\end{equation}
Indeed, $(\Psi_j^e-\Psi_{j-1}^e)/(t-1)$ is
orthogonal to polynomials of degree less than
$j-1$ with respect to the weight $t^e(1-t)$.
Comparison of leading coefficients gives the
first identity, and the last follows from
$P_{j-1}^{(1,e)}(1)=j$.
Moreover, by \eqref{jac:eq:rod},
\[
 \Psi_j^e(0)=(-1)^j\binom{e+j}{j},
 \qquad
 \Phi_j^e(0)=(-1)^j\binom{e+j-1}{j-1},
\]
where the second equality holds for $j\geq1$.

\begin{Lemma}\label{jac:lem:moments}
Write
\[
 F^R(t)=(-1)^hH_{n,h}(t,0)=\sum_p f_p^Rt^p,
 \qquad
 F^U(t)=(-1)^hJ_{n,h}(t,0)=\sum_p f_p^Ut^p.
\]
Then
\begin{equation}\label{jac:eq:momentcoeff}
 \begin{aligned}
 (-1)^{h+j}s_ju_j^e
 &=\frac1{\binom{e+j}{j}}
 \sum_{p\geq j}
 \frac{f_p^U p!(p+e)!}{(p-j)!(p+e+j+1)!},\\
 (-1)^{h+j}c_jv_j^e
 &=\frac1{j\binom{e+j}{j}}
 \sum_{p\geq j}
 \frac{f_p^R p!(p+e)!}{(p-j)!(p+e+j)!},
 \quad j\geq1.
 \end{aligned}
\end{equation}
Moreover, $c_0=(-1)^hF^R(1)$ and
\begin{equation}\label{jac:eq:special}
 \begin{aligned}
 F^U(t)&=\sum_l\binom{n-l}{l}
 \binom l{h-l}t^{h-l},\\
 F^R(t)&=\sum_l\frac n{n-l}\binom{n-l}{l}
 \binom l{h-l}t^{h-l},
 \end{aligned}
\end{equation}
where $n\geq1$ and
$\lceil h/2\rceil\leq l\leq
\min\{h,\lfloor n/2\rfloor\}$.
In particular, all the $c_j$ are nonzero unless
$h=n$ is odd, in which case $H_{n,n}=0$.
\end{Lemma}

\begin{proof}
Taking the $\Psi_j^e$ moment of $F^U$ and using
\eqref{jac:eq:diagonal}, \eqref{jac:eq:moment}
and the value of $\Psi_j^e$ at zero gives the
first equality in \eqref{jac:eq:momentcoeff}.

For the second, consider
\[
 \frac{F^R(t)-F^R(1)}{t-1}
 =\sum_{p\geq1}f_p^R\sum_{a=0}^{p-1}t^a.
\]
By \eqref{jac:eq:moment}, its moment with respect
to $P_{j-1}^{(1,e)}(2t-1)$ is computed using
the identity
\[
 X_{a+1}-X_a
 =\frac{j(e+j)a!(a+e)!}
 {(a+1-j)!(a+e+j+1)!},
\]
where
\[
 X_a=\frac{a!(a+e)!}{(a-j)!(a+e+j)!}
 \quad(a\geq j),\qquad X_{j-1}=0.
\]
Summing over $j-1\leq a\leq p-1$ gives
\[
 \int_0^1t^e(1-t)
 \frac{t^p-1}{t-1}P_{j-1}^{(1,e)}(2t-1)\,dt
 =\frac{X_p}{e+j}
\]
for $p\geq j$, and zero for $p<j$.
Combining this with the value of $\Phi_j^e$ at
zero and \eqref{jac:eq:diagonal} gives the second
equality in \eqref{jac:eq:momentcoeff}.
Setting $t=1$ gives $c_0=(-1)^hF^R(1)$.

By \eqref{jac:eq:gen}, for $n\geq1$ we have
\[
 \begin{aligned}
 \mathsf U_n
 &=\sum_l(-1)^l\binom{n-l}{l}
 W^l(-B)^{n-2l},\\
 \mathsf R_n
 &=\sum_l(-1)^l\frac n{n-l}\binom{n-l}{l}
 W^l(-B)^{n-2l},
 \end{aligned}
\]
where $0\leq l\leq\lfloor n/2\rfloor$.
Setting $s=0$ in \eqref{jac:eq:chart} gives
$B=-1$ and $W=v(1-tv)$. Taking the coefficient
of $v^h$ proves \eqref{jac:eq:special}.

Both $F^U$ and $F^R$ have nonnegative coefficients
and degree $b=\lfloor h/2\rfloor$, except when
$h=n$ is odd, in which case the sums are empty.
In the former case, \eqref{jac:eq:momentcoeff}
and the formula for $c_0$ give
$(-1)^{h+j}c_j>0$ for every $0\leq j\leq b$.
In the latter case, all the $c_j$ vanish.
\end{proof}


\subsection{Cyclic configurations and the even-degree case}
\label{sec:cyclic}

Extending $k$ if necessary, assume that it contains
the $d$th roots of unity. Set
\[
 \ell_a=x+ay+a^2z,\qquad
 Q_d=\prod_{a^d=1}\ell_a,\qquad
 Z_d=\{[1:a:a^2]:a^d=1\}.
\]
Since these points lie on the smooth conic
$a_1a_3-a_2^2=0$, no three of them are collinear.
Set $m=\lfloor d/2\rfloor$.

With $A,B,C$ as above, the polynomial defining
$A_{Q_d}$ is $Q_d(A,B,C)=(-1)^dG_{Q_d}$.
We have
\begin{equation}\label{even:eq:cyclic-matrix-polynomial}
 G_0=\prod_{a^d=1}(A+aB+a^2C)
 =A^d+C^d-\mathsf R_d(B,AC).
\end{equation}
Indeed, if $\rho,\sigma$ are the roots of
$A+BT+CT^2$, then the product is
$C^d(\rho^d-1)(\sigma^d-1)$.
Since $C\rho,C\sigma$ are the roots of
$T^2+BT+AC$, we obtain
\eqref{even:eq:cyclic-matrix-polynomial}.
In particular,
$Q_d=x^d+z^d-\mathsf P_d(-y,xz)$.

\begin{Lemma}\label{jac:lem:cyclicrank}
The coefficient matrix of $G_0$ has rank
\[
 \begin{cases}
 \binom{d+2}{2}-d &\text{if }d\text{ is even},\\
 \binom{d+2}{2}-d-m &\text{if }d=2m+1.
 \end{cases}
\]
\end{Lemma}

\begin{proof}
By Lemmas~\ref{jac:lem:diag} and
\ref{jac:lem:moments}, all the weight blocks of
$\mathsf R_d$ are nonsingular, except for the
zero block of weight $d$ and size $m+1$ in odd
degree. Thus its coefficient matrix has rank
$\binom{d+2}{2}$ if $d$ is even and
$\binom{d+2}{2}-(m+1)$ if $d$ is odd.

Set $q=xz-y^2$ and $L=k[x,y]_d+k[y,z]_d$.
The distinct monomials of $L$ restrict to
$1,t,\ldots,t^{2d}$ on $\nu(t)=(1,t,t^2)$.
Since the kernel of restriction on $R_d$ is
$qR_{d-2}$, we have
\[
 R_d=L\oplus qR_{d-2}.
\]
On the other hand,
\[
 G_0((x,y,z),\nu(t))
 =(-1)^d(t^d-1)((z-ty)^d-(y-tx)^d)\in L[t].
\]
Indeed, each factor $A+aB+a^2C$, after restriction,
is equal to
$(a-t)((z-ty)-a(y-tx))$.
Since restriction induces an isomorphism on $L$
and vanishes on $qR_{d-2}$, the component of
$G_0$ in $qR_{d-2}\otimes_k L$ is zero.
By symmetry or alternation, the other mixed
component is also zero.

As $A^d+C^d\in L\otimes_k L$, the same holds
for $\mathsf R_d$. Moreover, by
\eqref{even:eq:cyclic-matrix-polynomial}, their
components in $qR_{d-2}\otimes_k qR_{d-2}$
differ only by sign.

Restricting both sets of variables to the conic,
we obtain, up to sign,
\[
 \begin{aligned}
 G_0(\nu(s),\nu(t))
 &=(s^d-1)(t^d-1)(s-t)^d,\\
 \mathsf R_d(\nu(s),\nu(t))
 &=(s^d+t^d)(s-t)^d.
 \end{aligned}
\]
The coefficient matrix of the first polynomial
has rank $d+1$, since multiplication by nonzero
polynomials in $s$ and $t$ preserves the rank of
the coefficient matrix of $(s-t)^d$.
The coefficient matrix of the second polynomial
is antidiagonal. All its antidiagonal entries
are nonzero except the middle entry when $d$
is odd. Thus its rank is $2d+1$ if $d$ is even
and $2d$ if $d$ is odd.

Replacing the rank of the $L\otimes_k L$ block
of $\mathsf R_d$ by $d+1$ gives the asserted
ranks of $G_0$.
\end{proof}

\begin{Corollary}\label{even:thm:even}
\label{even:cor:cyclic-kernel}
For every $d\geq2$, the cyclic configuration satisfies
\[
 D(Q_d)=
 \begin{cases}
 0 &\text{if }d\text{ is even},\\
 (d-1)/2 &\text{if }d\text{ is odd}.
 \end{cases}
\]
In particular, the conjectured rank formula holds
for a general configuration in even degree.
If $d=2m+1$ and
$P_d=\langle\ell_a^d:a^d=1\rangle_k$, then
\[
 \T(Q_d)=P_d\oplus
 \langle x^iy^{d-2i}z^i:1\leq i\leq m\rangle_k.
\]
\end{Corollary}

\begin{proof}
The formula for $D(Q_d)$ follows from
Lemma~\ref{jac:lem:cyclicrank} and
$D(Q_d)=N+1-\rk A_{Q_d}$.

Suppose that $d$ is odd.
Recall from Section~\ref{sec:pair} that, in the
normalized coefficient space, a form
$f=\sum_\gamma f_\gamma x^\gamma$ corresponds
to the vector $(f_\gamma/\binom d\gamma)_\gamma$,
and $\T(Q_d)$ corresponds to $\ker A_{Q_d}$.
The weight-$d$ block of $\mathsf R_d$ vanishes.
Since neither $A^d$ nor $C^d$ contains a monomial
involving both $x$ and $z$, we obtain
\[
 E=\langle x^iy^{d-2i}z^i:1\leq i\leq m\rangle_k
 \subseteq\T(Q_d).
\]

In the normalized coefficient space, the vector
$p(a)$ corresponding to $\ell_a^d$ has entry
$a^h$ at every coordinate of weight $h$.
Thus the vectors
\begin{equation}\label{even:eq:fourier}
 p_j=\frac1d\sum_{a^d=1}a^{-j}p(a),
 \qquad 0\leq j<d,
\end{equation}
have entry one at every coordinate of weight
congruent to $j$ modulo $d$ and zero elsewhere.
By Fourier inversion, they form a basis of the
space corresponding to $P_d$.
A vector in $P_d\cap E$ must therefore be a
multiple of $p_0$. Since the $x^d$ coordinate
of $p_0$ is nonzero, we have $P_d\cap E=0$.
As $\dim_k\T(Q_d)=d+m$, the direct sum follows.

If $d$ is even, Lemma~\ref{jac:lem:cyclicrank}
shows that the cyclic configuration attains the
bound of Proposition~\ref{prop:bound}.
By lower semicontinuity of rank, the same holds
for a general configuration.
\end{proof}

The cyclic configuration also attains the conjectured
value of $D(Q)$ for $d=3,5$.
It remains to consider odd degrees $d\geq7$.

\subsection{Second-order deformations}\label{sec:odd}

Let $d=2m+1\geq7$, $r=m-1$ and $w=2r=d-3$.
Consider the family
\begin{equation}\label{odd:eq:family}
 Q_d(\varepsilon)=\prod_{a^d=1}
 ((1+\varepsilon a^3)x+
 (a+\varepsilon a^{-2})y+a^2z)
\end{equation}
over $k[[\varepsilon]]$, and set
\[
 G_\varepsilon=\prod_{a^d=1}
 ((1+\varepsilon a^3)A+
 (a+\varepsilon a^{-2})B+a^2C).
\]
Since $d$ is odd, $G_\varepsilon$ is alternating
under interchange of the two triples.

Let $E$ be the subspace of the normalized coefficient
space corresponding to the complement of $P_d$
in $\T(Q_d)$ given in
Corollary~\ref{even:cor:cyclic-kernel}.
In the chart \eqref{jac:eq:chart}, $E$ is spanned
by the functionals dual to $\Phi_i^0$,
$1\leq i\leq m$, extended by zero on the other
weight spaces. Indeed, these functionals span
the annihilator of $\Phi_0^0=1$ in the dual
of the weight-$d$ space.

We first note that the restriction to $E\times E$
of the bilinear form defined by $G_\varepsilon$
is identically zero.
More generally, the block pairing weight $d$
with weight $d$ of any homogeneous polynomial
of odd degree $d$ in $A,B,C$ vanishes.
Indeed, its terms of total weight $2d$ are
of the form $A^jB^{d-2j}C^j$.
Interchanging the first and third coordinates
in both triples sends $(A,B,C)$ to $(-C,-B,-A)$
and changes the sign of each such term, while
fixing every monomial of weight $d$ in each
triple.

\begin{Lemma}\label{jac:lem:derivative}
One has
\[
 G_\varepsilon=G_0+d\varepsilon(F_++F_-)
 +O(\varepsilon^2),
\]
where
\begin{equation}\label{jac:eq:variation}
 \begin{aligned}
 F_+&=A^3\mathsf U_w-ABC^{d-2},\\
 F_-&=BC^3\mathsf U_{d-4}
      +BA^{d-3}\mathsf U_2.
 \end{aligned}
\end{equation}
\end{Lemma}

\begin{proof}
Set $L_a=A+aB+a^2C$.
For $0\leq h\leq d-2$, we claim that
\[
 \sum_{a^d=1}a^{-h}
 \prod_{\substack{b^d=1\\b\ne a}}L_b
 =d(A^{d-h-1}\mathsf U_h+
 C^{h+1}\mathsf U_{d-h-2}).
\]
Let $\rho,\sigma$ be the roots of $A+BT+CT^2$.
Using
\[
 \sum_{a^d=1}\frac{a^{-h}}{a-\rho}
 =\frac{d\rho^{d-h-1}}{1-\rho^d},
\]
partial fractions of $1/L_a$ and multiplication
by $G_0$ give
\[
 \frac{dC^{d-1}}{\rho-\sigma}
 \left(
 (\rho\sigma)^{d-h-1}
 (\rho^{h+1}-\sigma^{h+1})
 +\rho^{d-h-1}-\sigma^{d-h-1}
 \right).
\]
Since $C\rho,C\sigma$ are the roots of
$T^2+BT+AC$, this gives the claimed identity.

The coefficient of $\varepsilon$ in $G_\varepsilon$
is
\[
 \sum_{a^d=1}(a^3A+a^{-2}B)
 \prod_{\substack{b^d=1\\b\ne a}}L_b.
\]
Applying the identity for $h=d-3$ and $h=2$,
and using $\mathsf U_1=-B$, we obtain
\eqref{jac:eq:variation}.
\end{proof}

We next choose a nonsingular complement of the
radical of the form defined by $G_0$.
For each weight $h\leq d$, we use the monomial
basis
\[
 x^{d-h+i}y^{h-2i}z^i,\qquad
 0\leq i\leq\lfloor h/2\rfloor,
\]
and its reflected basis for weight $2d-h$.
In the corresponding charts, we use the
functionals dual to $\Phi_i^{d-h}$.
Since $\Phi_0^{d-h}=1$ and $\Phi_i^{d-h}(1)=0$
for $i\geq1$, the index-zero functional is
evaluation at one, while all the other
functionals annihilate constants.

The terms of $F_+$ have total weights $d+3$
and $2d+3$, while those of $F_-$ have total
weights $3d-3$ and $2d-3$.
Thus $F_+$ pairs $E$ only with weights $3$ and
$d+3$, and $F_-$ pairs $E$ only with weights
$2d-3$ and $w=d-3$.

In residue $3$ modulo $d$, choose both
functionals of weight $3$ and the positive-index
functionals $1,\ldots,r$ of weight $d+3$.
In residue $-3$, choose their reflected bases.
On these two subspaces the matrix of $G_0$ is
\begin{equation}\label{jac:eq:D}
 \begin{pmatrix}0&D\\-D&0\end{pmatrix},
 \qquad
 D=\diag\left(\binom d3,-dw,c_1,\ldots,c_r\right),
\end{equation}
where $c_1,\ldots,c_r$ are the coefficients of
$H_{d,w}$ in \eqref{jac:eq:diagonal}.

Indeed, the block of weight $3$ is $-H_{d,3}$,
whose coefficients are
$c_0=-\binom d3$ and $c_1=dw$ by
Lemma~\ref{jac:lem:moments}.
The block of weight $d+3$ is the transpose
with opposite sign of $-H_{d,w}$.
Since $A^d$ and $C^d$ contain no monomial
involving both $x,z$ or both $X,Z$, they
contribute only to pairs of index-zero
functionals. Hence they give no further
entries in \eqref{jac:eq:D}.

By Lemma~\ref{jac:lem:moments}, all entries
of $D$ are nonzero.
Moreover, by \eqref{even:eq:fourier} and
Corollary~\ref{even:cor:cyclic-kernel}, the
radical in each of the two residues has
dimension one. Thus the chosen subspaces
give a complement of the radical in this
residue pair.
Since the cyclic form pairs only opposite
residues modulo $d$, we extend this complement
to a nonsingular complement $J$ by choosing
complements in the remaining residue pairs.

Let $P,Q'$ denote the matrices obtained by
restricting $F_+,F_-$ to $E$ in the first
argument and to the two respective subspaces
of \eqref{jac:eq:D} in the second argument.
Set $T_*=Q'-2P$.

\begin{Lemma}\label{odd:lem:schur}
For the alternating matrix
\begin{equation}\label{jac:eq:schur}
 S=PD^{-1}T_*^{\mathsf T}
 -T_*D^{-1}P^{\mathsf T},
\end{equation}
one has
\[
 \rk A_{Q_d(\varepsilon)}
 \geq\binom{d+2}{2}-d-m+\rk S
\]
over $k((\varepsilon))$.
\end{Lemma}

\begin{proof}
Restrict the alternating form defined by
$G_\varepsilon$ to $J\oplus E$.
Its $J$-block is invertible over $k[[\varepsilon]]$,
since its constant term is invertible.
The $E$-block is identically zero, and the
block pairing $E$ with $J$ has zero constant
term and first coefficient $d(P,Q')$ on the
selected residue pair, and zero on the remaining
summands.

The inverse of the constant block
\eqref{jac:eq:D} is
\[
 \begin{pmatrix}
 0&-D^{-1}\\ D^{-1}&0
 \end{pmatrix}.
\]
Hence the Schur complement of the $J$-block is
\[
 -d^2\varepsilon^2
 (PD^{-1}(Q')^{\mathsf T}
 -Q'D^{-1}P^{\mathsf T})
 +O(\varepsilon^3)
 =-d^2\varepsilon^2 S+O(\varepsilon^3).
\]
Every nonzero minor of $S$ therefore gives a
nonzero minor of the Schur complement.
Since $\dim_k J=\binom{d+2}{2}-d-m$, we obtain
the desired inequality.
\end{proof}

We now compute the blocks of $P$ and $T_*$,
identifying the two bases in \eqref{jac:eq:D}
by reflection. Reflection fixes $E$ and sends
$F_-$ to
\[
 -BA^3\mathsf U_{d-4}-BC^w\mathsf U_2.
\]
Using
$-B\mathsf U_{w-1}-2\mathsf U_w=-\mathsf R_w$
and $\mathsf U_2=B^2-AC$, we obtain the
polynomials representing $P$ and $T_*$:
\[
 A^3\mathsf U_w-ABC^{d-2}
 \quad\text{and}\quad
 -A^3\mathsf R_w-B^3C^w+3ABC^{d-2},
\]
respectively.

Separate the columns of weight $3$, indexed
by $0,1$, from those of weight $d+3$, indexed
by $1,\ldots,r$.
Write $P_{ij},T_{ij}$ for the entries of the
latter blocks of $P,T_*$.
In the chart \eqref{jac:eq:chart}, they are
the coefficients in the
$\Phi_i^0\otimes\Phi_j^3$ bases of
\begin{equation}\label{jac:eq:mainkernels}
 \begin{aligned}
 p(t,s)&=[v^w](1-tv)^3\mathsf U_w,\\
 t_0(t,s)&=-[v^w](1-tv)^3\mathsf R_w.
 \end{aligned}
\end{equation}
Indeed, the factor $\xi^3$ in $A^3$ raises
the first weight from $w$ to $d$, leaving
the second weight equal to $d+3$.

For the blocks of column weight $3$, use the
substitution
\[
 (x,y,z)=(1,\xi,t\xi^2),\qquad
 (X,Y,Z)=(1,\eta,s\eta^2).
\]
Then
\[
 A=\xi\eta(s\eta-t\xi),\qquad
 B=t\xi^2-s\eta^2,\qquad C=\eta-\xi.
\]
Taking the coefficient of $\xi^d\eta^3$ in
$-ABC^{d-2}$ and in $-B^3C^w$ gives,
respectively,
\[
 -wst-\binom{w+1}{2}t^2
 \quad\text{and}\quad
 \binom w3t^3-3wt^2s.
\]
Thus the polynomials representing these blocks
in the $\Phi_i^0\otimes\Phi_j^w$ bases are
\begin{equation}\label{jac:eq:lowkernels}
 \begin{aligned}
 p_b&=-wst-\binom{w+1}{2}t^2,\\
 t_b&=\binom w3t^3-3wt^2s-3p_b.
 \end{aligned}
\end{equation}

\subsection{Nonvanishing and the odd-degree case}\label{sec:nonvanishing}

We show that the matrix $S$ in \eqref{jac:eq:schur}
satisfies $S_{il}=0$ for $|i-l|>2$ and $S_{i,i+2}\ne0$.

Let $\widehat p_{ij}$ denote the coefficients of $p$ in the
$\Psi_i^0\otimes\Psi_j^3$ basis. We allow index zero for
$\widehat p_{ij}$, whereas $P_{ij},T_{ij}$ have positive
indices. Entries outside their ranges are zero.

\begin{Lemma}\label{jac:lem:support}
The coefficients satisfy
\begin{equation}\label{jac:eq:support}
 \begin{gathered}
 \widehat p_{ij}=T_{ij}=0\quad\text{outside }j\leq i\leq j+3,\\
 P_{ij}=2jc_j/d\quad(i\leq j),\qquad P_{ij}=0\quad(i\geq j+3),\qquad
 \sum_j j T_{ij}=0\quad(i\geq4).
 \end{gathered}
\end{equation}
Moreover, whenever the indicated positive indices are in range,
\begin{equation}\label{jac:eq:exceptions}
 P_{i,i-1}-2(i-1)c_{i-1}/d=-2\widehat p_{i-1,i-1}/\alpha_{i-1}^3,\qquad
 P_{i+2,i}=-2\widehat p_{i+2,i-1}/\alpha_i^3,
\end{equation}
where the second formula also holds for $i=1$.
\end{Lemma}
\begin{proof}
Expanding $(1-tv)^3$ in \eqref{jac:eq:mainkernels}, we obtain
the summands $t^aJ_{w,w-a}$ and $t^aH_{w,w-a}$, up to scalar,
for $0\leq a\leq3$. By \eqref{jac:eq:diagonal}, a term of
diagonal index $l$ in the first summand is proportional to
$t^a\Psi_l^a(t)\Psi_l^a(s)$.
Its expansion in the $\Psi_i^0\otimes\Psi_j^3$ basis satisfies
$l\leq i\leq l+a$ and $l-(3-a)\leq j\leq l$.
The upper bounds follow by degree, and the lower bounds by
orthogonality: the row moment vanishes for $i<l$, and the column
moment vanishes for $j+3-a<l$.
For the second summand the same argument applies to positive
indices, after dividing the positive-index terms by
$(t-1)(s-1)$ and inserting the factors $1-t$ and $1-s$
in the corresponding orthogonality relations. The constant diagonal term has no
positive column index. This proves the first assertion of
\eqref{jac:eq:support}.

By \eqref{jac:eq:connection}, $\Psi_i^e=1+\sum_{l=1}^i\Phi_l^e/\alpha_l^e$.
Thus for positive indices
\begin{equation}\label{jac:eq:tails}
 P_{ij}=\frac2{\alpha_j^3}\sum_{a\geq i,\ b\geq j}\widehat p_{ab}.
\end{equation}
We use the identities
\begin{equation}\label{jac:eq:ends}
 \begin{aligned}
 p(1,s)&=d^{-1}\partial_t H_{d,w}(1,s)+\binom{w+2}{2},\\
 p(t,1)&=1+wt+\binom{w+1}{2}t^2,\\
 \partial_s t_0(t,1)&=-w(1-t)\left(1+(w-2)t+\binom{w-1}{2}t^2\right).
 \end{aligned}
\end{equation}
For the first, at $t=1$ the roots are $a=1-v$ and $b=v(1-sv)$.
Differentiating the generating function for $\mathsf R_d$ gives
$\partial_t\mathsf R_d=dv^2((1-sv)\mathsf U_{d-2}-s\mathsf U_{d-1})$.
Use $\mathsf U_j=(a^{j+1}-b^{j+1})/(a-b)$; modulo $v^{w+1}$ the
numerator of the difference between $(1-v)^3\mathsf U_w$ and
$d^{-1}\partial_t\mathsf R_d$ is $a^{w+2}(a^2-v^2(1-s))$.
The last factor equals $a-b$, so the difference is
$a^{w+2}$ modulo $v^{w+1}$. Taking the coefficient of
$v^w$ proves the first identity.
For the second identity, specialize $s=1$; the roots are now
$1-v,v(1-tv)$. Since the second root to the power $w+1$ does not
contribute, we get
\[
 p(t,1)=[v^w]\frac{(1-tv)^3(1-v)^{w+1}}{1-2v+tv^2}.
\]
The formal residue substitution $v=h/(1+h)$ gives
\[
 [h^w]\frac{(1+(1-t)h)^3}{(1+h)^3(1-(1-t)h^2)}.
\]
Its even part is
$((1-(1-t)h^2)^2+3t^2h^2)/(1-h^2)^3$. Extracting the coefficient
of $h^w$, with $w$ even, gives the claimed quadratic polynomial.
For the third, differentiate $\mathsf R_w$ in $s$ at $s=1$; the derivative is
$wv^2((1-tv)\mathsf U_{w-2}-t\mathsf U_{w-1})$. With the same two roots,
modulo $v^{w-1}$ the expression in parentheses equals
$(1-t)\mathsf U_{w-2}$, since $(1-tv)-t(1-v)=1-t$.
The second identity with $w-2$ now gives the third.

If $i\leq j$, every nonzero summand with $b\geq j$ in \eqref{jac:eq:tails} satisfies $a\geq i$.
The first identity in \eqref{jac:eq:ends} and $(\Phi_j^3)'(1)=j$
give $P_{ij}=2jc_j/d$.
If $i\geq j+3$, every nonzero summand with $a\geq i$ satisfies $b\geq j$, and $p(t,1)$ has no
$\Psi_a^0$ coefficient of index $a\geq3$. This gives $P_{ij}=0$.
Since $\partial_s t_0(t,1)$ has degree three, the last
identity in \eqref{jac:eq:ends}, together with
$(\Phi_j^3)'(1)=j$, gives $\sum_j jT_{ij}=0$ for $i\geq4$.
For the entry $(i,i-1)$, the sum in \eqref{jac:eq:tails}
omits only the term of index $(i-1,i-1)$ from the column
tail. For the entry $(i+2,i)$, it omits only the term of
index $(i+2,i-1)$ from the row tail, whose sum is zero by
the second identity in \eqref{jac:eq:ends}. This gives
\eqref{jac:eq:exceptions}.
\end{proof}

\begin{Proposition}\label{odd:prop:band}
The matrix $S$ of \eqref{jac:eq:schur} satisfies
$S_{il}=0$ for $|i-l|>2$. For $2\leq i\leq r-1$,
\begin{equation}\label{jac:eq:twoentries}
 S_{i,i+2}=-\frac{2\widehat p_{i-1,i-1}T_{i+2,i-1}}{\alpha_{i-1}^3c_{i-1}}
 +\frac{2\widehat p_{i+2,i-1}T_{ii}}{\alpha_i^3c_i}.
\end{equation}
\end{Proposition}
\begin{proof}
For $l\geq i+3$, the contribution of the columns of weight $3$ vanishes by the degrees in
\eqref{jac:eq:lowkernels}. The first sum over the columns of weight $d+3$ is
$\sum_j P_{ij}T_{lj}/c_j=(2/d)\sum_j j T_{lj}=0$ by
\eqref{jac:eq:support}, since any contributing index satisfies $j\geq l-3\geq i$.
In the other sum, $T_{ij}$ can be nonzero only for $j\leq i$, hence
$P_{lj}=0$. Alternation gives the assertion for $i\geq l+3$.
For $l=i+2$ with $i\geq2$, the first sum differs from the same zero
full sum only at $j=i-1$; its correction is the first term of
\eqref{jac:eq:twoentries} by \eqref{jac:eq:exceptions}.
The second sum contains only $j=i$, giving the second term by
\eqref{jac:eq:exceptions}. The contribution of the columns of weight $3$ again vanishes.
\end{proof}

It remains to determine the coefficients in
\eqref{jac:eq:twoentries} and those needed for $S_{1,3}$.

\begin{Lemma}\label{jac:lem:coefficients}
Set $L=(r+1)(r+2)$, $F_j=(r!)^2/((r-j)!(r+j+1)!)$ and
$E(j)=4r^2+14r+6-3j^2-9j$. Then, for $1\leq j\leq r$,
\begin{equation}\label{jac:eq:coeffdiag}
 \begin{aligned}
 (-1)^j\widehat p_{jj}&=F_j\frac{L(-jr+2r^2+4r+3)}{(j+1)(2j+3)(j+r+2)},\\
 (-1)^{j+1}T_{jj}&=F_j\frac{L(-2jr+3j+4r^2+4r+3)}{(2j+1)j(j+1)},\\
 (-1)^jc_j&=F_j\frac{(2j+3)dE(j)(r+1)^2(r+2)}
 {j^2(j+1)(j+2)(r+j+2)(r+j+3)}.
 \end{aligned}
\end{equation}
Moreover, for $3\leq p\leq r+1$ (and $p\geq4$ in the second formula),
\begin{equation}\label{jac:eq:coeffextreme}
 \begin{aligned}
 (-1)^{p+1}\widehat p_{p,p-3}&=F_{p-1}\frac{L(pr+2r^2+5r+3)}{(r+p+1)p(2p-1)},\\
 (-1)^pT_{p,p-3}&=F_{p-1}\frac{L(2pr-3p+4r^2+4r+3)}{(2p-1)(p-1)(p-3)}.
 \end{aligned}
\end{equation}
\end{Lemma}
\begin{proof}
For $0\leq a\leq3$, at degree $w$ and weight $w-a$ the polynomials in
\eqref{jac:eq:special} are
\[
 \begin{aligned}
 F^U&=\sum_{b=0}^{\lfloor a/2\rfloor}\binom{r+b}{2b}\binom{r-b}{a-2b}t^{r-a+b},\\
 F^R&=\sum_{b=0}^{\lfloor a/2\rfloor}\frac{2r}{r+b}
 \binom{r+b}{2b}\binom{r-b}{a-2b}t^{r-a+b}.
 \end{aligned}
\]
Terms with negative exponent have coefficient zero and are omitted.
At degree $d$ and weight $w$ the formula gives
$F^R=d(r+1)(r+2)t^r/6+dr(r+1)t^{r-1}/2$.
Substitution in \eqref{jac:eq:momentcoeff}, with $e=3$, yields the
formula for $c_j$ in \eqref{jac:eq:coeffdiag}.

For the other four coefficients, write the kernels
\eqref{jac:eq:mainkernels} as sums of the four terms of degree $a$ in
$(1-tv)^3$. The support argument of Lemma~\ref{jac:lem:support}
shows that only index $j$ of the diagonal kernel of weight $w-a$
contributes to the diagonal entry $(j,j)$, and only index $p-a$ to
$(p,p-3)$. In the following sums we omit terms whose diagonal index
lies outside the corresponding block; a negative factorial in a
denominator gives a zero term. The table gives the products of the two
connection coefficients, excluding the diagonal coefficient itself:
\[
 \begin{array}{c|cc}
 & (j,j)&(p,p-3)\\[2pt]\hline
 \mathsf U_w &\dfrac{l_j^0 u_j^a}{l_j^3 u_j^0}&
 \dfrac{l_{p-3}^3 u_{p-a}^a}{l_p^0 u_{p-3}^3}\\[6pt]
 \mathsf R_w &\dfrac{b_j^0 v_j^a}{b_j^3 v_j^0}&
 \dfrac{b_{p-3}^3 v_{p-a}^a}{b_p^0 v_{p-3}^3}
 \end{array}
\]
For example, in the first entry the coefficient of $\Psi_j^0$ in
$t^a\Psi_j^a$ is $l_j^0 u_j^a/(l_j^a u_j^0)$ by orthogonality, and
that of $\Psi_j^3$ in $\Psi_j^a$ is $l_j^a/l_j^3$ by leading terms.
For the extreme entry use the leading coefficient on the row side
and on the column side the moment of $s^{3-a}\Psi_{p-3}^3$ against
$\Psi_{p-a}^a$. The same reasoning after canceling $t-1,s-1$ proves
the entries in the second row.

 To evaluate these products, set
\[
 [X]_a=X(X-1)\cdots(X-a+1),\qquad
 (Y)_a=Y(Y+1)\cdots(Y+a-1),
\]
with $[X]_0=(Y)_0=1$. Then
\begin{equation}\label{jac:eq:finite}
 \begin{aligned}
 \mathcal A(X,Y)&=\sum_{a=0}^3\binom3a\frac{[X]_a}{(Y)_a}
 =\frac{(X+Y)_3}{(Y)_3},\\
 \mathcal B(X,Y)&=\sum_{a=2}^3\binom3a\frac{a(a-1)[X]_{a-1}}{(Y)_a}
 =\frac{6X(X+Y+1)}{(Y)_3}.
 \end{aligned}
\end{equation}
The first identity follows on multiplying by $(Y)_3$ and expanding;
the second has just two terms. Their alternating versions are obtained
by setting $Y=-p$, since $(-p)_a=(-1)^a[p]_a$.

Substitute the above specializations into
\eqref{jac:eq:momentcoeff} and multiply by the corresponding
connection coefficients and $(-1)^a\binom3a$. For diagonal coefficients put $X=r-j,Y=j+1$. The expressions
for $(-1)^j\widehat p_{jj}$ and $(-1)^{j+1}T_{jj}$ are respectively
\[
 \begin{aligned}
 &\frac{l_j^0}{l_j^3}(2j+1)F_j
 \left(\mathcal A(X,Y)+\frac{(r+1)^2}{2(r+j+2)}\mathcal B(X,Y)\right),\\
 &\frac{b_j^0}{b_j^3}\frac{(r+j+1)F_j}{v_j^0}
 \left(\frac2j\mathcal A(X,Y)+\frac{r(r+1)}{j(r+j+1)}\mathcal B(X,Y)\right).
 \end{aligned}
\]
For the extreme coefficients the expressions for
$(-1)^{p+1}\widehat p_{p,p-3}$ and $(-1)^pT_{p,p-3}$ are respectively
\[
 \begin{aligned}
 &\frac{l_{p-3}^3}{l_p^0}\frac{(2p-2)F_{p-1}}{r+p+1}
 \left(-(r-p+1)\mathcal A(X,-p)-\frac{(r+1)^2}{2}\mathcal B(X,-p)\right),\\
 &-\frac{b_{p-3}^3}{b_p^0}\frac{F_{p-1}}{p v_{p-3}^3}
 \left(2(r-p+1)\mathcal A(X',1-p)+r(r+1)\mathcal B(X',1-p)\right),
 \end{aligned}
\]
where $X=r+p+1$ and $X'=r+p$. Indeed in the moment sums only $b=0,1$
can contribute; after the factorial ratios are canceled the first term
has factor $[X]_a$ and the second factor $a(a-1)[X]_{a-1}$ (with $X'$
for the last expression, using $(p-a)[p]_a=p[p-1]_a$).
The convention above also covers the extreme entry $p=r+1$, where the
$b=0$ term vanishes. Using \eqref{jac:eq:norms} and \eqref{jac:eq:finite}
in the four expressions gives exactly \eqref{jac:eq:coeffdiag}
and \eqref{jac:eq:coeffextreme}.
\end{proof}

\begin{Proposition}\label{odd:prop:nonzero}
Every second-superdiagonal entry $S_{i,i+2}$, $1\leq i\leq m-2$, is nonzero.
\end{Proposition}
\begin{proof}
For $2\leq i\leq r-1$, insert \eqref{jac:eq:coeffdiag} and
\eqref{jac:eq:coeffextreme} into \eqref{jac:eq:twoentries}. Canceling the
common factor gives
\[
 \frac{(-1)^i S_{i,i+2}}{F_{i+1}}
 =\frac{2(r+2)(r+i+2)}{(2i+1)(2i+3)d}
 \left(\frac{X_1}{E(i)}-\frac{X_2}{E(i-1)}\right),
\]
where
\[
 \begin{aligned}
 X_1&=(ir+2r^2+7r+3)(-2ir+3i+4r^2+4r+3),\\
 X_2&=(-ir+2r^2+5r+3)(2ir-3i+4r^2+8r-3).
 \end{aligned}
\]
Since $2\leq i\leq r-1$, both factors of $X_2$ are positive and
\[
 X_1-X_2=6(i+1)(4r+3)>0,\qquad
 E(i-1)-E(i)=6(i+1)>0.
\]
Moreover, $E(i)\geq E(r)=(r+2)(r+3)>0$.
It follows that $X_1/E(i)>X_2/E(i-1)$, as required.

For $i=1$, by \eqref{jac:eq:ends} and \eqref{jac:eq:support} the first sum over the columns of weight $d+3$
in $S_{1,3}$ is $(2/d)\sum_j jT_{3j}=w\binom{w-1}{2}/(5d)$,
since the leading coefficient of $\Phi_3^0$ is $10$.
The second sum is $-T_{11}P_{31}/c_1$, with
$P_{31}=-2\widehat p_{30}/\alpha_1^3$ by \eqref{jac:eq:exceptions}.
For the columns of weight $3$, the polynomial $p_b$ has degree two in the row variable,
and the row of index three of $t_b$ has just the column-zero entry
$\binom w3/10$. The coefficient of $\Phi_1^0$ in $p_b(t,1)$ is
$-w(2w+5)/3$, so the contribution of the columns of weight $3$ is
$-w(2w+5)\binom w3/(30\binom d3)$. Therefore, using
\eqref{jac:eq:coeffdiag} and \eqref{jac:eq:coeffextreme},
\[
 \begin{aligned}
 S_{1,3}={}&\frac{w\binom{w-1}{2}}{5d}
 -\frac{2r(r-1)(2r^2+r+3)(2r^2+8r+3)}{15(r+1)(2r+3)(2r^2+7r-3)}\\
 &-\frac{w(2w+5)\binom w3}{30\binom d3}\\
 ={}&-\frac{8r^2(r-1)(r+2)}{5(r+1)(2r+1)(2r^2+7r-3)}.
 \end{aligned}
\]
This is negative for $r\geq2$, including $r=2$.
Since all these entries are rational numbers, their
nonvanishing holds over any field of characteristic zero.
\end{proof}

\begin{proof}[Proof of Theorem~\ref{thm:ilic}]
By Section~\ref{sec:prolongation}, we have
$D(Q)=N+1-\rk A_Q$ and $\dim_k V(2,d)=\rk A_Q$.
By Proposition~\ref{prop:bound}, it suffices to find a
configuration with $D(Q)=\epsilon_d$ for each $d$.
For even $d$ and for $d=3,5$, this follows from
Corollary~\ref{even:thm:even}, after adjoining the
$d$th roots of unity to $k$.

Suppose that $d=2m+1\geq7$, and consider the family
\eqref{odd:eq:family} over $K((\varepsilon))$, where
$K$ contains the $d$th roots of unity.
Its points are distinct and no three are collinear,
since the corresponding determinants have nonzero
constant terms.
By Propositions~\ref{odd:prop:band} and
\ref{odd:prop:nonzero}, the submatrix of $S$ with rows
$1,\ldots,m-2$ and columns $3,\ldots,m$ is lower triangular,
with determinant $\prod_{i=1}^{m-2}S_{i,i+2}\ne0$.
Thus $\rk S\geq m-2$. Since $S$ is alternating,
$\rk S\geq m-1$ if $m$ is odd. Hence
$\rk S\geq m-\epsilon_d$, and Lemma~\ref{odd:lem:schur} gives
\[
 \rk A_{Q_d(\varepsilon)}
 \geq N+1-m+\rk S\geq N+1-\epsilon_d.
\]
The opposite inequality follows from
Proposition~\ref{prop:bound}.

In each case, the existence of such a configuration over
an extension of $k$ shows that some minor of order
$N+1-\epsilon_d$ is a nonzero polynomial over $k$ in the
point coordinates. We may work in the affine chart in
which each point has first coordinate one, since the
first coordinates in \eqref{odd:eq:family} are units.
The nonvanishing of this minor defines a nonempty open
subset of the configurations of distinct points with no
three collinear. Since $k$ is infinite, this open subset
has $k$-rational points. Consequently, for a general
configuration,
\[
 D(Q)=\epsilon_d,\qquad
 \dim_k V(2,d)=\rk A_Q=\binom{d+1}{2}+1-\epsilon_d,
\]
as asserted in \eqref{eq:ilic-original}.
\end{proof}

\section{The special fiber of cone ideals}\label{sec:surface-cones}

We keep the notation of Sections~\ref{sec:pair} and~\ref{sec:ideal}
and assume that $Z$ is not collinear, so $d\geq3$. Set
\[
 A=\mathcal F(\fa_Q)=\bigoplus_{n\geq0}(\fa_Q^n)_{nd},
 \qquad B=\mathcal F(J)=\bigoplus_{n\geq0}(J^n)_{nd},
\]
where $\mathcal F(\mathfrak b)=\Rees_S(\mathfrak b)\otimes_S S/\fm$
denotes the special fiber of an ideal $\mathfrak b$ generated in degree $d$.
Both algebras are standard graded over $k$, with the indicated
components in degree $n$.
The inclusion $\fa_Q\subseteq J$ gives $A\subseteq B$.
Let $Y=\operatorname{Bl}_Z\PP^2$, let $H$ denote the pullback of the
class of a line, and let $E_i$ be the exceptional curve over $[\bb_i]$.
Set $E=\sum_{i=1}^d E_i$ and $\mathcal D=dH-E$.

By Theorem~\ref{thm:ideal}, $J^n=\overline{\fa_Q^{\,n}}$ for every
$n\geq1$. The following theorem shows that $\fa_Q^n=J^n$ for all
sufficiently large $n$ and relates $D(Q)$ to the normality and the
Cohen--Macaulay property of the special fiber.

\begin{Theorem}\label{thm:cone-fiber}
With the above notation, the following hold.
\begin{enumerate}
\item The rational map
\[
 \gamma_Q:\PP^2\dashrightarrow\PP((\fa_Q)_d),\qquad
 [\uu]\longmapsto[G_Q(\uu,\ab)]
\]
extends to a closed immersion of $Y$, with image $\operatorname{Proj} A$
and hyperplane class $\mathcal D$.
\item The inclusion $A\subseteq B$ is finite, $B$ is the integral closure
of $A$ in its field of fractions, and $B/A$ has finite length. In particular,
\[
 \fa_Q^n=J^n=\overline{\fa_Q^{\,n}}\qquad(n\gg0).
\]
\item For every $n\geq0$, one has
\[
 \dim_k B_n=\binom{nd+2}{2}-d\binom{n+1}{2}
 =\frac{d(d-1)}2n^2+dn+1.
\]
This is also the Hilbert polynomial of $A$. Thus the surface of cones
is smooth, rational and nondegenerate, of degree $d(d-1)$ and
sectional genus $(d-1)(d-2)/2$.
\item The algebra $B$ is Cohen--Macaulay. Writing $A_+=\bigoplus_{n>0}A_n$,
one has
\[
 H^1_{A_+}(A)\cong B/A,\qquad H^2_{A_+}(A)=0,
 \qquad \dim_k H^1_{A_+}(A)_1=D(Q).
\]
In particular, the following conditions are equivalent:
\[
 D(Q)=0\quad\Longleftrightarrow\quad A\text{ is normal}
 \quad\Longleftrightarrow\quad A\text{ is Cohen--Macaulay}.
\]
If $D(Q)>0$, the depth of $A$ at $A_+$ is one.
\end{enumerate}
\end{Theorem}

\begin{proof}
(1) By Theorem~\ref{thm:ideal}, the ideal sheaves of $\fa_Q$ and $J$
coincide with that of $Z$. Hence both $(\fa_Q)_d$ and $J_d$ generate
$\mathcal O_Y(\mathcal D)$. Since
$G_Q(\ab,\uu)=(-1)^dG_Q(\uu,\ab)$, the coefficients of $G_Q$ in $\ab$
generate $\fa_Q$ in the variables $\uu$. Thus $\gamma_Q$ extends to a
morphism on $Y$, with pullback of the hyperplane bundle equal to
$\mathcal O_Y(\mathcal D)$. Its image is $\operatorname{Proj} A$, since
$A$ is the subalgebra generated by the coefficients of the parametrization.

We verify that this morphism is a closed immersion over an algebraic
closure of $k$. First, it separates points by unique factorization.
For a centre outside $Z$, the cone has at least two nonproportional
linear factors, whose common zero determines the centre. Over $[\bb_i]$,
it is the product of the fixed $d-1$ factors corresponding to the lines
joining $[\bb_i]$ to the other points and one varying factor through
$[\bb_i]$. Since $Z$ is not collinear, at least two fixed factors are
nonproportional. Their common zero determines the centre, and cancellation
of the fixed product determines the varying factor, hence the
point of $E_i$.

To verify injectivity of the differential, suppose that $L_j,M_j$ are
linear forms with $L_j\ne0$. The first-order variation of $\prod_j L_j$
in the direction $(M_j)_j$ is a scalar multiple of $\prod_j L_j$ if and
only if $\sum_j M_j/L_j$ is constant. Group the proportional $L_j$ and
rescale each pair $(L_j,M_j)$ by the same scalar so that the denominators
in each group coincide. Clearing the distinct denominators and reducing
modulo each of them shows that the sum of the variations in each group
is divisible by its common denominator.

For a centre outside $Z$, choose coordinates so that $\uu=(0,0,1)$
and write $\bb_j=(p_j,q_j,r_j)$. At a nearby centre $(h,k',1)$, the
corresponding factor is
\[
 (k'r_j-q_j)a_1+(p_j-hr_j)a_2+(hq_j-k'p_j)a_3.
\]
Let $(h_1,k_1)$ be a tangent vector in the kernel of the differential.
In a group with common form $pa_2-qa_1$, rescale the pairs $(p_j,q_j)$
to $(p,q)$. If the group has size $s$, the coefficient of $a_3$ in the
sum of its variations is $s(h_1q-k_1p)$. Divisibility by $pa_2-qa_1$
and characteristic zero give $h_1q-k_1p=0$. Since there are two distinct
directions, $h_1=k_1=0$.

Over $[\bb_i]=(0,0,1)$, use the blowup chart $\uu=(t,ts,1)$, with
the point in question at $t=s=0$ after a change of coordinates. After
cancelling the factor $t$, the varying factor is $sa_1-a_2$ and the
other factors are given by the preceding formula with $h=t$ and $k'=ts$.
At $t=s=0$ there is a group of fixed factors with common form
$pa_2-qa_1$ and $q\ne0$. For a tangent vector $(t_1,s_1)$, the coefficient
of $a_3$ in the sum of its variations is the size of this group times
$qt_1$. Hence $t_1=0$. Now only $sa_1-a_2$ varies, and
$-s_1a_1/a_2$ is constant only if $s_1=0$. This proves injectivity of
the differential.

The morphism is proper with finite geometric fibers, hence finite.
At a closed point of its image over the algebraic closure, let
$C\subseteq C'$ be the induced finite extension of local rings. There
is a unique point above it, with the same residue field. Injectivity
of the differential gives
$\mathfrak m_{C'}=\mathfrak m_C C'+\mathfrak m_{C'}^2$.
By Nakayama's lemma, $\mathfrak m_{C'}=\mathfrak m_C C'$, so
$C'=C+\mathfrak m_C C'$. Applying Nakayama's lemma to $C'/C$ gives
$C'=C$. Hence the map of structure sheaves is surjective at every
closed point of the image. Since the morphism is finite, it is a closed
immersion. The assertion descends to $k$ by faithful flatness. Since the complete system
$J_d=(I_Z)_d$ contains $(\fa_Q)_d$, it also embeds $Y$.

(2) Since $\fa_Q$ is a reduction of $J$, for all large $n$ we have
$J^{n+1}=\fa_Q J^n$. Taking components of degree $(n+1)d$ gives
$B_{n+1}=A_1B_n$, so $B$ is finite over $A$.
Give $\Rees_S(J)$ the auxiliary grading in which $ft^n$ has degree
$j-nd$ for $f\in (J^n)_j$. This grading is nonnegative and its
degree-zero subring is $B$. By Theorem~\ref{thm:ideal}, $\Rees_S(J)$
is normal. Thus an element of $\operatorname{Frac}(B)$ integral over
$B$ belongs to $\Rees_S(J)$. Multiplication by a nonzero denominator
in $B$ shows that its auxiliary components of positive degree vanish.
Consequently $B$ is normal.

The finite map $\operatorname{Proj} B\to\operatorname{Proj} A$ is an
isomorphism by (1), since both schemes are identified with $Y$ and
the map agrees with projection from the complete linear system to the
subsystem of cone polynomials. Hence the sheaf associated to $B/A$
on $\operatorname{Proj} A$ is zero. As $B/A$ is a finite graded module,
it has finite length and $A_n=B_n$ for $n\gg0$. Both $\fa_Q^n$ and $J^n$
are generated in degree $nd$, so $\fa_Q^n=J^n$ for $n\gg0$.
Moreover, multiplying any homogeneous element of $B$ by a sufficiently
large power of a nonzero element of $A_1$ gives an element of $A$.
Thus $A$ and $B$ have the same fraction field, and $B$ is the integral
closure of $A$.

(3) By Theorem~\ref{thm:ideal}, $J^n=I_Z^{(n)}\cap\fm^{nd}$ and
$\reg(J^n)=nd$ for $n\geq1$. Therefore the Hilbert function of
$S/J^n$ in degree $nd$ equals the Hilbert polynomial of
$S/I_Z^{(n)}$, namely $d\binom{n+1}{2}$, the length of the corresponding
fat points. Subtracting from $\dim_k S_{nd}$ gives the asserted formula,
which also holds for $n=0$. By (2), it is the Hilbert polynomial of $A$.
The degree and sectional genus follow from this polynomial, while
smoothness and rationality follow from (1). Nondegeneracy follows
from the definition of $A_1$.

(4) Let $\pi:Y\to\PP^2$ be the blowup. For $j\geq0$, we have
$\pi_*\mathcal O_Y(-jE)=\widetilde{I_Z^{(j)}}$ (where $I_Z^{(0)}=S$)
and $R^1\pi_*\mathcal O_Y(-jE)=0$. The first equality follows from
the local description of the blowup at a reduced point. The second
follows by descending induction from relative Serre vanishing, using
the exact sequence
\[
 0\longrightarrow\mathcal O_Y(-(j+1)E)
 \longrightarrow\mathcal O_Y(-jE)
 \longrightarrow\mathcal O_E(j)\longrightarrow0.
\]
Since $\widetilde{I_Z^{(j)}}=\widetilde{J^j}$ and $\reg(J^j)=jd$
for $j\geq1$, the projection formula gives
\[
 H^1(Y,\mathcal O_Y(lH-jE))=0\qquad(l\geq jd,\ j\geq0).
\]
For $j=0$, this follows from the cohomology of $\PP^2$.
In particular, $H^1(Y,\mathcal O_Y(n\mathcal D))=0$ for $n\geq0$.
For $m\geq1$, since $K_Y=-3H+E$, we have
\[
 K_Y+m\mathcal D=(md-3)H-(m-1)E.
\]
As $md-3\geq(m-1)d$, Serre duality and the preceding vanishing give
$H^1(Y,\mathcal O_Y(-m\mathcal D))=0$. Since $\operatorname{Proj} B=Y$
and $\mathcal O_Y(1)=\mathcal O_Y(\mathcal D)$, we obtain
$H^2_{B_+}(B)=0$. Normality of the three-dimensional domain $B$
gives $H^0_{B_+}(B)=H^1_{B_+}(B)=0$, so $B$ is Cohen--Macaulay.

By finiteness, $\sqrt{A_+B}=B_+$. Applying local cohomology with
support in $A_+$ to $0\to A\to B\to B/A\to0$ and using the finite
length of $B/A$ gives
$H^1_{A_+}(A)\cong B/A$ and $H^2_{A_+}(A)=0$.
The degree-one component of $B/A$ is $(J/\fa_Q)_d$, of dimension
$D(Q)$. As $A$ and $B$ are standard graded, $A=B$ if and only if
$A_1=B_1$, equivalently $D(Q)=0$. By (2), this is equivalent to
normality of $A$. If $D(Q)>0$, then $H^1_{A_+}(A)\ne0$, whereas
$H^0_{A_+}(A)=0$ since $A$ is a domain. Thus $A$ has depth one.
If $D(Q)=0$, then $A=B$ is Cohen--Macaulay.
\end{proof}

\begin{Corollary}\label{cor:cone-fiber-general}
For a general set $Z$ of $d\geq3$ points, the surface of cones is
embedded in $\PP^{N-\epsilon_d}$ by a subsystem of the complete linear
system of $\mathcal D$ of codimension $\epsilon_d$. Its homogeneous coordinate ring $A$ is normal
and Cohen--Macaulay for even $d$ and has depth one
for odd $d$. In either case its normalization has Hilbert series
\[
 \HS_B(t)=\frac{1+(N-2)t+\binom{d-1}{2}t^2}{(1-t)^3}.
\]
\end{Corollary}

\begin{proof}
By Theorem~\ref{thm:ilic}, $D(Q)=\epsilon_d$ for a general
configuration. The first assertions follow from
Theorem~\ref{thm:cone-fiber}, and the series follows by summing
its Hilbert function in (3).
\end{proof}

We conclude with a geometric interpretation of the surface of cones.
Put $V=R_d/I_d$ and $K=\T(Q)/I_d$. By the apolar pairing, $V^*$ is
identified with $J_d$. The complete system $J_d$ embeds $Y$ in
$\PP(V)$ as the closure $X_Q$ of the image of $\phi_I$ in
Proposition~\ref{prop:osculation}. The map $B_Q$ induces an isomorphism
$V/K\simeq(\fa_Q)_d$. Hence the surface of cones is the image of $X_Q$
under projection from $\PP(K)$, followed by this isomorphism
(with no projection if $K=0$).

\begin{Proposition}\label{prop:cone-osc-duality}
Let $W\subset V$ be a subspace of dimension $t\geq1$ such that
projection from $\PP(W)$ has two-dimensional image on $X_Q$.
The projected surface has a generic osculating defect of order $d-1$
if and only if $W\subseteq K$. In that case, the defect is one and
the projection induces a closed immersion of $Y$.
Moreover, the surface of cones in $\PP(V/K)$ is projectively equivalent
to the closure of its general osculating hyperplanes of order $d-1$.
\end{Proposition}

\begin{proof}
By Proposition~\ref{prop:osculation}, the general osculating hyperplane
of order $d-1$ of $X_Q$ is $\PP(\widehat H_\ell)$, where
$\widehat H_\ell=(I_d+\ell R_{d-1})/I_d$ has dimension $N$, and the
intersection of the general $\widehat H_\ell$ is $K$.
Since the projection has two-dimensional image and the characteristic
is zero, it is generically finite and separable, and its jets compute
the osculating spaces of the image at general points. The vector space
corresponding to the projected osculating space has dimension
$N-\dim_k(W\cap\widehat H_\ell)$. For general $\ell$, the intersection
has dimension $t$ if $W\subseteq K$ and $t-1$ otherwise. The expected
projective dimension is $N-t$. This gives the defect assertion.
If $W\subseteq K$, the linear system $W^\perp\subseteq J_d$ contains
$(\fa_Q)_d$, which embeds $Y$ by Theorem~\ref{thm:cone-fiber}.
Thus $W^\perp$ also embeds $Y$.

Consider the bilinear form on $R_d$ given by
\[
 \beta_Q(f,g)=\pair{f}{B_Q(g)}_d.
\]
By Lemma~\ref{lem:restriction}, it is symmetric or alternating
according as $d$ is even or odd. Its radical is $\T(Q)$, by
nondegeneracy of the apolar pairing, so it induces a nondegenerate
form on $V/K$. By the same lemma, for general $\ell$ the kernel
on $V$ of the functional $f\mapsto\beta_Q(f,\ell^d)$ is
$\widehat H_\ell$. Hence $\widehat H_\ell/K$ is the orthogonal
hyperplane to the corresponding point of the surface of cones.
It is the osculating hyperplane of order $d-1$ at that point.
The projective isomorphism induced by $\beta_Q$ from $\PP(V/K)$ to
its dual therefore proves the last assertion. Note that the duality
here is of order $d-1$, not the ordinary projective duality.
\end{proof}

For a general configuration, the locus $\PP(K)$ of centres of
point projections with osculating defect is empty for even $d$,
a point for $d\equiv3\pmod4$ and a line for $d\equiv1\pmod4$.
Every nonempty linear subspace of this locus gives an embedding.
The same holds for the corresponding loci in Section~\ref{sec:exceptions}.

For $d=3$, after a change of coordinates, $Q=xyz$ and the cone
polynomials span the system generated by
$x^2y,xy^2,x^2z,xz^2,y^2z,yz^2$ in the coordinates of the parameter
plane. Thus the surface of cones is the classical Togliatti surface,
an example of higher-order self-duality; see \cite{DP}.

\begin{Remark}\label{rem:cone-curves}
We conclude with some observations on curves on the
surface of cones. Work over an algebraic closure of $k$.
Under the embedding of Theorem~\ref{thm:cone-fiber},
the exceptional curves $E_i$, the strict transform of
a line containing exactly $r$ points of $Z$, and the
strict transform of a smooth conic containing $Z$
are rational normal curves in their respective linear
spans, of degrees $1$, $d-r$ and $d$, respectively.

Indeed, for the exceptional curves this follows from
the local description in the proof of
Theorem~\ref{thm:cone-fiber}. For a line $M=V(\lambda)$ containing exactly $r$
points of $Z$, let $b(u)$ be a linear parametrization
of $M$ and write $[u,v]=u_0v_1-u_1v_0$.
If $b(u_i)\in Z\cap M$, then, up to a nonzero scalar,
\[
 \det(b(u),b(u_i),\ab)=[u,u_i]\lambda(\ab).
\]
After removing the base factors and the common
factor $\lambda(\ab)^r$, restriction to $\ab=b(v)$
gives, up to a nonzero scalar, $[u,v]^{d-r}$.
Its coefficients span the space of binary forms
of degree $d-r$. Hence the induced map on the
strict transform of $M$ is given by the complete
linear system of degree $d-r$.
For a smooth conic containing $Z$, using the
parametrization $b(u)=(u_0^2,u_0u_1,u_1^2)$, we have,
up to a nonzero scalar,
\[
 G_Q(b(u),b(v))=P(u)P(v)[u,v]^d,
\]
where $P(u)=\prod_{i=1}^d[u,u_i]$ and
$[u,v]=u_0v_1-u_1v_0$. Removing the fixed factors
gives the complete binary system of degree $d$.

More generally, the strict transform of an integral
plane curve of degree $e$, with multiplicities $m_i$
at the points of $Z$, has degree
$de-\sum_{i=1}^d m_i$ under this embedding.
If $e\geq2$, then $m_i\leq e-1$, since a plane
curve of degree $e$ having multiplicity $e$ at
a point is a union of lines over an algebraically
closed field. Hence its image has degree
\[
 de-\sum_{i=1}^d m_i\geq d.
\] Consequently, the lines on
the surface of cones are precisely the images of
the exceptional curves and the strict transforms
of lines containing $d-1$ points of $Z$. Its
integral conics correspond precisely to lines
containing $d-2$ points of $Z$.
\end{Remark}

\Needspace{10\baselineskip}
\section*{Use of AI tools}
ChatGPT (OpenAI) was used to assist with some steps
in the proof of Bo Ilic's conjecture and the related
calculations in Section~\ref{sec:ilic}.
The authors take full responsibility for the proof
and calculations.


\end{document}